\documentclass[reqno,11pt]{amsart}

\usepackage[margin=1in]{geometry}
\usepackage{amsmath,amssymb,amsthm,amsfonts,mathrsfs}
\usepackage{color}

\newcommand{\rev}[1]{{\color{red}\hypersetup{linkcolor=red,citecolor=red}#1}}
\usepackage{cite}
\usepackage{enumitem}
\usepackage[colorlinks=true,linkcolor=blue,citecolor=blue,urlcolor=blue]{hyperref}
\usepackage{tikz}
\usetikzlibrary{arrows.meta,positioning}
\usetikzlibrary{arrows,calc}
\newtheorem {theorem}{Theorem}[section]
\newtheorem {lemma}[theorem]{{\bf Lemma}}
\newtheorem {corollary}[theorem]{{\bf Corollary}}
\newtheorem {proposition}[theorem]{{\bf Proposition}}
\theoremstyle{remark}
\newtheorem {remark}{{\bf Remark}}[section]

\theoremstyle{plain} \numberwithin {equation}{section}
\def\nn{\nonumber}

\newcommand{\ii}{\mathrm{i}}

\newcommand{\pa}{\partial}

\newcommand{\R}{\mathbb{R}}
\newcommand{\T}{\mathbb{T}}
\newcommand{\dd}{\,\mathrm{d}}

\newcommand{\la}{\langle}
\newcommand{\ra}{\rangle}

\begin{document}

\title[Linear dynamics of Compressible MHD near Couette Flow]{Linear dynamics of Compressible MHD near Couette Flow: Inviscid Damping and Enhanced Dissipation in 2D and 3D}

\author[T. Liang]{Tao Liang}
\address[Tao Liang]{\newline School of Mathematics,
	South China University of Technology,
	Guangzhou, 510640, China}
\email{taolmath@163.com}

\author[J. H. Wu]{Jiahong Wu}
\address[J. H. Wu]{\newline Department of Mathematics, University of Notre
	Dame, Notre Dame, IN 46556, USA}
\email{jwu29@nd.edu}

\author[X. P. Zhai]{Xiaoping Zhai}
\address[Xiaoping Zhai]{\newline School of Mathematics and Statistics, Guangdong University of Technology,
	Guangzhou, 510520, China}
\email{pingxiaozhai@163.com (Corresponding author)}

\date{\today}

\begin{abstract}
We study the isentropic compressible MHD equations linearized around the Couette flow with a uniform streamwise magnetic field on $\mathbb{T}\times\mathbb{R}$ and $\mathbb{T}\times\mathbb{R}\times\mathbb{T}$.

For the ideal system, by deriving a symmetric second-order wave system for tailored displacement variables, we prove componentwise inviscid damping estimates and algebraic growth bounds for the nonzero streamwise modes in both 2D and 3D for each fixed nonzero background field. The streamwise compressible velocity and the vertical magnetic field decay at rate $\langle t\rangle^{-1/2}$, while the vertical solenoidal velocity decays at rate $\langle t\rangle^{-1}$ in both 2D and 3D. The density, streamwise magnetic field, and vertical velocity satisfy $O(\langle t\rangle^{1/2})$ upper bounds, whereas a specific linear combination of the density and streamwise magnetic field, the remaining solenoidal velocity components, and the 3D spanwise magnetic field remain uniformly bounded in $L^2$.

For the dissipative system with small diffusivity $\nu>0$, we prove enhanced dissipation for the nonzero streamwise modes at the exponential rate $O(\nu^{1/3})$, up to an explicit algebraic prefactor in $\nu$, together with uniform and algebraic bounds for the zero streamwise modes capturing both velocity lift-up and magnetic coupling. Our proofs combine time-dependent Fourier multipliers, good unknowns, and hypocoercive energy estimates to quantify the interaction among shear-induced phase mixing, magnetosonic--Alfv\'en wave propagation, and dissipation.

To the best of our knowledge, these results provide the first quantitative bounds for componentwise inviscid damping, algebraic amplification, and enhanced dissipation for compressible MHD flows in the presence of shear.\\

\vspace{2mm}

\vspace{2mm}
\end{abstract}

\maketitle

\tableofcontents

\section{Introduction and Main Results}\label{sec:intro-main}

The compressible magnetohydrodynamic (MHD) system is a fundamental model in fluid mechanics, astrophysics, and plasma physics, governing the macroscopic interaction between electrically conducting compressible fluids and magnetic fields. In this paper, we consider the $d$-dimensional ($d=2,3$) isentropic compressible MHD equations on the spatial domain $\Omega_d$, where $\Omega_2=\mathbb{T}_x\times\mathbb{R}_y$ and $\Omega_3=\mathbb{T}_x\times\mathbb{R}_y\times\mathbb{T}_z$ with $\mathbb{T}=\mathbb{R}/(2\pi\mathbb{Z})$:
\begin{align}\label{eq_original-system}
\begin{cases}
\partial_t \varrho+\operatorname{div}(\varrho \boldsymbol{u})=0,\\[2mm]
\partial_t(\varrho \boldsymbol{u})
+\operatorname{div}(\varrho \boldsymbol{u}\otimes \boldsymbol{u})
+\nabla P(\varrho)
=\mu\Delta \boldsymbol{u}+(\mu+\mu')\nabla\operatorname{div}\boldsymbol{u}
+\boldsymbol{B}\cdot\nabla \boldsymbol{B}-\dfrac{1}{2}\nabla |\boldsymbol{B}|^2,\\[2mm]
\partial_t \boldsymbol{B}+\boldsymbol{u}\cdot\nabla \boldsymbol{B}-\boldsymbol{B}\cdot\nabla \boldsymbol{u}
+\boldsymbol{B}\operatorname{div}\boldsymbol{u}
=\nu\Delta \boldsymbol{B},\\[2mm]
\operatorname{div}\boldsymbol{B}=0,\\[2mm]
(\varrho,\boldsymbol{u},\boldsymbol{B})|_{t=0}=(\varrho_{\mathrm{in}},\boldsymbol{u}_{\mathrm{in}},\boldsymbol{B}_{\mathrm{in}}).
\end{cases}
\end{align}
Here $\varrho\in\mathbb{R}_+$, $\boldsymbol{u}\in\mathbb{R}^d$, and $\boldsymbol{B}\in\mathbb{R}^d$ denote the fluid density, velocity field, and magnetic field, respectively. The pressure law $P(\varrho)$ is assumed to be smooth and strictly increasing:
\begin{align*}
P'(\varrho)>0,\qquad \varrho>0.
\end{align*}
The parameters $\mu,\mu'\geq 0$ represent the shear and bulk viscosities, and $\nu\geq 0$ is the magnetic diffusivity (resistivity). Throughout this work, we normalize the sound speed at unit density by setting $P'(1)=1$. We shall investigate both the ideal regime ($\mu=\mu'=\nu=0$) and the fully dissipative regime, for which we adopt the standard normalization
\begin{align*}
\mu'=0,\qquad \nu=\mu>0,\qquad P'(1)=1.
\end{align*}

A stationary  equilibrium of \eqref{eq_original-system} is given by the homogeneous Couette shear flow immersed in a uniform streamwise magnetic field:
\begin{align*}
(\varrho_s,\boldsymbol{u}_s,\boldsymbol{B}_s)=(1,ye_1,\beta e_1),
\end{align*}
where $e_1=(1,0)^{\top}$ in two dimensions and $e_1=(1,0,0)^{\top}$ in three dimensions, and $\beta\in\mathbb{R}$ measures the strength of the background magnetic field.
The primary goal of the present paper is to establish a rigorous and quantitative  description of the long-time dynamics of the linearized system in two and three dimensions, with  emphasis on inviscid damping, algebraic transient growth, and enhanced dissipation.

\subsection{Background and recent developments}

 The mathematical study of incompressible shear flow stability began in the nineteenth century with normal-mode and spectral analysis. In particular, Rayleigh~\cite{Rayleigh1880} proved the inflection-point theorem, giving a necessary condition for inviscid spectral instability. Since plane Couette flow is linear and inflection-free, Kelvin~\cite{Kelvin1887} and Orr~\cite{Orr1907a,Orr1907b} bypassed modal analysis to solve the initial-value problem directly in shear coordinates. Case~\cite{Case1960} later re-examined this problem via the continuous spectrum and  derived the algebraic decay of velocity perturbations.

\vskip .1in
\noindent{\bf Stability of incompressible Euler and Navier--Stokes equations near Couette flow.}
In the incompressible regime, the stability analysis of Couette flow and general monotone shear flows has witnessed remarkable progress over the past decade.  Although Arnold's classical energy--Casimir method~\cite{Arnold1965} yields Lyapunov stability for a class of planar steady Euler flows, it degenerates for Couette flow due to its constant background vorticity. In a breakthrough work, Bedrossian and Masmoudi~\cite{BM2015} proved the nonlinear inviscid damping and asymptotic stability of the 2D Couette flow on $\mathbb{T}\times\mathbb{R}$ for perturbations in Gevrey-$s$ classes with $s<2$. Subsequently, this theory has been extended to finite channels and general monotone shear flows by Ionescu and Jia~\cite{IJ2019,IJ2023} and Masmoudi and Zhao~\cite{MZ2024}, as well as to the 2D inhomogeneous incompressible Euler equations in recent works by Chen, Wei, Zhang, and Zhang~\cite{CWZZ2025} and Zhao~\cite{Zhao2025}.

When viscosity is present ($\mu>0$), a central theme is to determine the transition threshold, a concept popularized by Trefethen et al.~\cite{T} and formulated mathematically by Bedrossian, Germain, and Masmoudi \cite{BGM2017,BGM2019}: given a normed space $X$, one seeks the critical exponent $\gamma=\gamma(X)$ such that
\begin{align*}
\|\boldsymbol{u}_{\mathrm{in}}\|_{X}\ll \mu^{\gamma}
\quad\Longrightarrow\quad \text{asymptotic stability},
\qquad
\|\boldsymbol{u}_{\mathrm{in}}\|_{X}\gg \mu^{\gamma}
\quad\Longrightarrow\quad \text{instability}.
\end{align*}
For the 2D Navier--Stokes equations on $\mathbb{T}\times\mathbb{R}$, Bedrossian, Masmoudi, and Vicol \cite{BMV2016} established nonlinear stability and enhanced dissipation for $\mu$-independent perturbations in Gevrey classes of index strictly less than $2$. In Sobolev spaces, Bedrossian, Vicol, and Wang \cite{BVW2018} obtained the threshold $\gamma\leq 1/2$, which was extended to the critical space $H_x^{\log}L_y^2$ by Masmoudi and Zhao \cite{MZ2020} and subsequently improved to the sharp Sobolev threshold $\gamma=1/3$ in \cite{MZ2022} (see also Wei and Zhang~\cite{WZ2023} on $\mathbb{T}\times\mathbb{R}$). For the corresponding problem in a finite channel, see Chen, Li, Wei, and Zhang~\cite{CLWZ2020}. More recently, Li, Masmoudi, and Zhao \cite{LMZ2025} bridged the gap between Sobolev and Gevrey regularities by establishing stability in Gevrey-$\frac{1}{s}$ ($0<s\leq  {1}/{2}$) for perturbations of size $O(\mu^{\frac{1-2s}{3(1-s)}})$.  For the 3D Navier--Stokes equations, where the lift-up effect triggers an additional algebraic growth mechanism,  the Sobolev threshold $\gamma=3/2$ was first established by Bedrossian, Germain, and Masmoudi~\cite{BGM2017}, and subsequently improved to $\gamma=1$ by Wei and Zhang~\cite{WZ2021} on $\mathbb{T}\times\mathbb{R}\times\mathbb{T}$ and by Chen, Wei, and Zhang~\cite{CLWZ2024} in a finite channel.

\vskip .1in
\noindent{\bf Stability of incompressible MHD near Couette flow.}
In an electrically conducting fluid, a uniform background magnetic field couples the  velocity and magnetic perturbations via Alfv\'en waves. In three dimensions, Liss \cite{L20} first established the Sobolev stability threshold $\gamma=1$ when $\mu=\nu$ and the magnetic field satisfies a Diophantine condition. This result was subsequently extended to rationally aligned magnetic fields and unequal dissipation parameters by Wang, Xu, and Zhang \cite{wangxuzhang}, Rao, Zhang, and Zi \cite{raoyulin}, and Knobel \cite{K25}.

In two dimensions, the stability threshold depends on the strength of the magnetic field and the ratio between viscosity and resistivity; see Dolce \cite{D24}, Chen and Zi \cite{chenting}, Jin, Ren, and Wei \cite{JRW24}, Knobel \cite{K24}, and Wang and Zhang \cite{Wang2024arxiv}. When one of the dissipative mechanisms is degenerate or absent,  new phenomena appear. In particular, Zhao and Zi \cite{zhaozi} proved nonlinear asymptotic stability for the Euler--MHD system in Gevrey spaces under a strong magnetic field; Knobel and Zillinger \cite{KZ23} studied horizontal magnetic dissipation; and Dolce, Knobel, and Zillinger \cite{Dolcek} demonstrated large norm inflation of the current density in the viscous, non-resistive regime, whereas Liang, Wu, and Zhai \cite{LWZ2026} investigated linear growth and nonlinear stability under vertical dissipation.

\vskip .1in
\noindent{\bf Stability of compressible flows near Couette flow.}
In compressible fluids, the interplay between shear-induced mixing and acoustic wave propagation generates new growth and damping mechanisms (see, e.g., Glatzel \cite{Glatzel1988}, Hanifi, Schmid, and Henningson \cite{Hanifi2016}, and Chagelishvili et al.~\cite{Chagelishvili1996}, as well as the classical gravitational shear analyses of Goldreich and Lynden-Bell \cite{Goldreich1965,LyndenBell1965}). Rigorous mathematical results for the compressible Navier--Stokes equations near plane Couette flow were  obtained at  small Reynolds and Mach numbers by Kagei \cite{Kagei2011}, Li and Zhang \cite{LiZhang2016}, and Chen and Ju \cite{ChenJu2018,ChenJu2019}.

In the high-Reynolds-number regime, Antonelli, Dolce, and Marcati \cite{AntonelliDolceMarcati2021} studied the linearized isentropic compressible Euler and Navier--Stokes equations on $\T\times\R$.  They proved that in the inviscid limit, while the solenoidal velocity components undergo inviscid damping at rates $\langle t\rangle^{-1/2}$ and $\langle t\rangle^{-3/2}$, the density and the irrotational velocity exhibit a transient growth of order $\langle t\rangle^{1/2}$ due to acoustic wave amplification; in the viscous case, they established enhanced dissipation at rate $\nu^{1/3}$ for the nonzero streamwise modes (see also Zhai \cite{zhaijde,zhaiejde} for non-isentropic flows, Li, Zhang, and Zhao \cite{LiZhangZhao2026} for general monotone shear flows, and  Zeng, Zhang, and Zi \cite{ZengZiZhang2024} for the 3D linear stability). At the nonlinear level, Huang, Li, and Xu \cite{HuangLiXu2025} established the first Sobolev stability threshold of size $O(\mu^{11/3})$ in 2D, which was recently improved to $O(\mu)$ by Li, Wang, and Zhang \cite{LiWangZhang2025}, while Li, Wang, Xu, and Zhang \cite{LiWangXuZhang2026} obtained nonlinear stability in 3D for perturbations of size $O(\mu^{3/2})$.

\vskip .1in
\noindent{\bf Notations.}
Before stating our main theorems, we fix some standard notations used throughout the paper. For a function $f$ defined on $\Omega_d$ ($d=2,3$), we decompose it into its streamwise average (zero mode) and its oscillatory part (nonzero streamwise modes):
\begin{align*}
f_0(y,\cdot) = \frac{1}{2\pi}\int_{\mathbb{T}} f(x,y,\cdot)\,\dd x,
\qquad
f_{\neq} = f - f_0.
\end{align*}
For a vector field $\boldsymbol{v}$ on $\Omega_d$, we denote its Hodge (Helmholtz--Leray) decomposition into irrotational (compressible) and solenoidal (incompressible) parts by
\begin{align*}
\boldsymbol{v} = \mathbb{Q}\boldsymbol{v} + \mathbb{P}\boldsymbol{v},
\qquad
\mathbb{Q} = \nabla\Delta^{-1}\operatorname{div},
\qquad
\mathbb{P} = \mathbb{I} - \mathbb{Q}.
\end{align*}
For a state vector $\mathcal{U}=(n,\boldsymbol{v},\boldsymbol{b})$ with initial data $\mathcal{U}_{\mathrm{in}}=(n_{\mathrm{in}},\boldsymbol{v}_{\mathrm{in}},\boldsymbol{b}_{\mathrm{in}})=(n,\boldsymbol{v},\boldsymbol{b})|_{t=0}$, we write
\begin{align*}
\|\mathcal{U}\|_{H^s} = \|n\|_{H^s(\Omega_d)} + \|\boldsymbol{v}\|_{H^s(\Omega_d)} + \|\boldsymbol{b}\|_{H^s(\Omega_d)},
\end{align*}
and set $\langle a\rangle = (1+|a|^2)^{1/2}$.
The notation $A\lesssim_\beta B$ (or $A\leq C_\beta B$) means that there exists a positive constant $C_\beta$, depending only on $\beta$, such that $A\leq C_\beta B$; similarly, $A\sim_\beta B$ signifies that $c_\beta B\leq A\leq C_\beta B$. For notational brevity, constants appearing in the $H^m$ estimates are still denoted by $C_\beta$, although they may also depend on $m$. In the ideal setting, $\beta\neq 0$ is fixed, and no uniformity is claimed in the limit $\beta\to 0$.

\subsection{Main result I: Linear inviscid damping for 2D ideal compressible MHD}

We begin with the two-dimensional ideal isentropic compressible MHD system ($\mu=\mu'=\nu=0$) on $\mathbb{T}\times\mathbb{R}$:
\begin{equation}\label{geg}
\left\{
\begin{aligned}
&\partial_t\varrho+\operatorname{div}(\varrho \boldsymbol{u})=0,\\
&\varrho(\partial_t\boldsymbol{u}+\boldsymbol{u}\cdot\nabla \boldsymbol{u})+\nabla P(\varrho)
+\frac12\nabla|\boldsymbol{B}|^2-\boldsymbol{B}\cdot\nabla \boldsymbol{B}=0,\\
&\partial_t\boldsymbol{B}+\boldsymbol{u}\cdot\nabla \boldsymbol{B}-\boldsymbol{B}\cdot\nabla \boldsymbol{u}+\boldsymbol{B}\operatorname{div}\boldsymbol{u}=0,  \\
&\operatorname{div}\boldsymbol{B}=0.
\end{aligned}
\right.
\end{equation}
Introducing the perturbations around the equilibrium $(\varrho_s,\boldsymbol{u}_s,\boldsymbol{B}_s)$,
\begin{align*}
n = \varrho - \varrho_s = \varrho - 1, \qquad \boldsymbol{v} = \boldsymbol{u} - \boldsymbol{u}_s = \boldsymbol{u} - ye_1, \qquad \boldsymbol{b} = \boldsymbol{B} - \boldsymbol{B}_s = \boldsymbol{B} - \beta e_1,
\end{align*}
substituting this decomposition into \eqref{geg}, and omitting nonlinear interactions yield the linearized compressible MHD system around Couette flow.

\begin{equation}\label{eq:linearized}
\left\{
\begin{aligned}
 &\partial_tn+y\partial_xn+\operatorname{div}\boldsymbol{v}=0,\\
 &\partial_t\boldsymbol{v}+y\partial_x\boldsymbol{v}+v^2e_1+\nabla n
   +\beta\nabla b^1-\beta\partial_x\boldsymbol{b}=0,\\
 &\partial_t\boldsymbol{b}+y\partial_x\boldsymbol{b}-b^2e_1-\beta\partial_x\boldsymbol{v}
   +\beta e_1\operatorname{div}\boldsymbol{v}=0,\\
 &\operatorname{div}\boldsymbol{b}=0,\\
&(n,\boldsymbol{v},\boldsymbol{b})|_{t=0}=\mathcal{U}_{\mathrm{in}}:=(n_{\mathrm{in}},\boldsymbol{v}_{\mathrm{in}},\boldsymbol{b}_{\mathrm{in}}).
\end{aligned}
\right.
\end{equation}

Our first main theorem characterizes the inviscid damping and transient growth for \eqref{eq:linearized}.

\begin{theorem}\label{dingli1}
Fix $\beta\neq 0$, and let $(n,\boldsymbol{v},\boldsymbol{b})$ be a solution to \eqref{eq:linearized} on $\mathbb{T}\times\mathbb{R}$ with initial data $\mathcal{U}_{\mathrm{in}}=(n_{\mathrm{in}},\boldsymbol{v}_{\mathrm{in}},\boldsymbol{b}_{\mathrm{in}}) \in H^1$  satisfying $\operatorname{div}\boldsymbol{b}_{\mathrm{in}}=0$. Then there exists a constant $C_\beta>0$, depending only on $\beta$, such that for all $t\geq 0$,
\begin{align}
 \|(\mathbb{Q}\boldsymbol{v})^1_{\neq}(t)\|_{L^2} + \|b^2_{\neq}(t)\|_{L^2}
 &\le C_\beta\langle t\rangle^{-1/2} \|\mathcal U_{\mathrm{in},\neq}\|_{H^{1/2}},
 \label{eq:main-half}\\
 \|(\mathbb{P}\boldsymbol{v})^2_{\neq}(t)\|_{L^2}
 &\le C_\beta\langle t\rangle^{-1} \|\mathcal U_{\mathrm{in},\neq}\|_{H^1},
 \label{eq:main-one}\\
 \|(\mathbb{P}\boldsymbol{v})^1_{\neq}(t)\|_{L^2} + \|v^1_{\neq}(t)\|_{L^2} + \|n_{\neq}(t)-\beta^{-1}b^1_{\neq}(t)\|_{L^2}
 &\le C_\beta\|\mathcal U_{\mathrm{in},\neq}\|_{L^2}.
 \label{eq:main-bdd}
\end{align}
Moreover, the density, horizontal magnetic field, and vertical velocity components satisfy the growth bounds
\begin{align}
 \|n_{\neq}(t)\|_{L^2} + \|b^1_{\neq}(t)\|_{L^2} + \|(\mathbb{Q}\boldsymbol{v})^2_{\neq}(t)\|_{L^2} + \|v^2_{\neq}(t)\|_{L^2}
 &\le C_\beta\langle t\rangle^{1/2} \|\mathcal U_{\mathrm{in},\neq}\|_{H^{1/2}}.
 \label{eq:main-growth}
\end{align}
\end{theorem}

\smallskip
\begin{remark}
For the zero streamwise mode ($k=0$), the shear transport vanishes and the system reduces to a constant-coefficient 1D magnetosonic wave system in $y$ coupled with the lift-up equation $\partial_t v_0^1 + v_0^2 = 0$. Consequently, for any $m\geq 0$ and $t\geq 0$, one readily has $b_0^2(t)\equiv 0$ and
\begin{align*}
 \|n_0(t)\|_{H^m}^2+\|v_0^2(t)\|_{H^m}^2+\|b_0^1(t)\|_{H^m}^2
&= \|n_0(0)\|_{H^m}^2+\|v_0^2(0)\|_{H^m}^2+\|b_0^1(0)\|_{H^m}^2,\\
\|v_0^1(t)\|_{H^m}&\le \|v_0^1(0)\|_{H^m} + C_\beta(1+t) \|\left(n_0,v_0^2,b_0^1\right)(0)\|_{H^m}.
\end{align*}
\end{remark}

Theorem~\ref{dingli1} highlights several striking physical and mathematical differences between compressible MHD and both incompressible MHD and compressible Euler flows near Couette flow:

\begin{remark}
For the 2D incompressible ideal MHD system near Couette flow, Liang, Wu, and Zhai~\cite{LWZ2026} showed that the vorticity and current density grow linearly in time, whereas the horizontal components $(v^1_{\neq},b^1_{\neq})$ remain uniformly bounded and the vertical components $(v^2_{\neq},b^2_{\neq})$ decay at the rate $\langle t\rangle^{-1}$. In the present compressible setting, Theorem~\ref{dingli1} gives an $O(\langle t\rangle^{-1/2})$ upper bound for $b^2_{\neq}$ and $(\mathbb{Q}\boldsymbol{v})^1_{\neq}$ and an $O(\langle t\rangle^{-1})$ upper bound for $(\mathbb{P}\boldsymbol{v})^2_{\neq}$. The bounds for $n_{\neq}$, $b^1_{\neq}$, and $(\mathbb{Q}\boldsymbol{v})^2_{\neq}$ allow growth of order $\langle t\rangle^{1/2}$.
\end{remark}

\begin{remark}
For the 2D isentropic compressible Euler equations ($\beta=0$), Antonelli, Dolce, and Marcati~\cite{AntonelliDolceMarcati2021} established $\langle t\rangle^{1/2}$ growth for the density and irrotational velocity, alongside inviscid damping at rates $\langle t\rangle^{-1/2}$ and $\langle t\rangle^{-3/2}$ for $(\mathbb{P}\boldsymbol{v})^1_{\neq}$ and $(\mathbb{P}\boldsymbol{v})^2_{\neq}$, respectively.  For compressible MHD ($\beta\neq 0$), Theorem~\ref{dingli1} gives a uniform bound for $(\mathbb{P}\boldsymbol{v})^1_{\neq}$ and an $O(\langle t\rangle^{-1})$ bound for $(\mathbb{P}\boldsymbol{v})^2_{\neq}$. 
\end{remark}

\subsection{Main result II: Enhanced dissipation for 2D viscous and resistive MHD}

We next consider the fully dissipative two-dimensional compressible MHD system \eqref{eq_original-system} on $\mathbb{T}\times\mathbb{R}$ with $\mu=\nu>0$ and $\mu'=0$. Around the Couette equilibrium $(1,(y,0)^{\top},\beta e_1)$, the linear perturbation system for $(n,\boldsymbol{v},\boldsymbol{b})$ takes the form
\begin{equation}\label{2dfull}
\left\{
\begin{aligned}
 &\partial_tn+y\partial_xn+\operatorname{div}\boldsymbol{v}=0,\\
 &\partial_t\boldsymbol{v}+y\partial_x\boldsymbol{v}- \nu\Delta \boldsymbol{v}
- \nu\nabla\operatorname{div} \boldsymbol{v}+v^2e_1+\nabla n
   +\beta\nabla b^1-\beta\partial_x\boldsymbol{b}=0,\\
 &\partial_t\boldsymbol{b}+y\partial_x\boldsymbol{b}- \nu\Delta \boldsymbol{b}-b^2e_1-\beta\partial_x\boldsymbol{v}
   +\beta e_1\operatorname{div}\boldsymbol{v}=0,\\
 &\operatorname{div}\boldsymbol{b}=0,\\
&(n,\boldsymbol{v},\boldsymbol{b})|_{t=0}=\mathcal{U}_{\mathrm{in}}:=(n_{\mathrm{in}},\boldsymbol{v}_{\mathrm{in}},\boldsymbol{b}_{\mathrm{in}}).
\end{aligned}
\right.
\end{equation}
To decouple the compressible, vortical, and magnetic effects at the linear level, we introduce the velocity divergence, vorticity, and current density:
\begin{align*}
d = \operatorname{div} \boldsymbol{v},
\qquad
\omega = \operatorname{curl} \boldsymbol{v} = \partial_x v^2 - \partial_y v^1,
\qquad
j = \operatorname{curl} \boldsymbol{b} = \partial_x b^2 - \partial_y b^1.
\end{align*}
Via the two-dimensional Hodge decomposition with $\nabla^\perp = (-\partial_y, \partial_x)$, the velocity field $\boldsymbol{v}$ and its vertical component $v^2$ are recovered by
\begin{align*}
\boldsymbol{v} = \nabla\Delta^{-1} d + \nabla^\perp\Delta^{-1}\omega,
\qquad
v^2 = \partial_y\Delta^{-1} d + \partial_x\Delta^{-1}\omega.
\end{align*}

To eliminate the background shear advection $y\partial_x$, we pass to the moving shear coordinates
\begin{align*}
X = x - ty, \qquad Y = y,
\end{align*}
and define the sheared unknowns
\begin{alignat*}{3}
&N(t,X,Y) = n(t, X+tY, Y), \quad
&&\boldsymbol{V}(t,X,Y) = \boldsymbol{v}(t, X+tY, Y), \quad
&&\boldsymbol{H}(t,X,Y) = \boldsymbol{b}(t, X+tY, Y), \\
&D(t,X,Y) = d(t, X+tY, Y), \quad
&&\Omega(t,X,Y) = \omega(t, X+tY, Y), \quad
&&J(t,X,Y) = j(t, X+tY, Y),
\end{alignat*}
along with the time-dependent differential operators
\begin{align*}
\nabla_L = \bigl(\partial_X,\, \partial_Y - t\partial_X\bigr),
\qquad
\Delta_L = \partial_X^2 + (\partial_Y - t\partial_X)^2.
\end{align*}
We see that the linearized system for $(N, D, \Omega, J)$ in shear coordinates reads
\begin{align}
\left\{
\begin{aligned}
&\partial_t N + D = 0, \\
&\partial_t D
+ 2\partial_X(\partial_Y - t\partial_X)\Delta_L^{-1} D
+ 2\partial_X^2\Delta_L^{-1}\Omega
+ \Delta_L N
- 2\nu\Delta_L D
- \beta(\partial_Y - t\partial_X) J = 0, \\
&\partial_t\Omega - D - \nu\Delta_L\Omega - \beta\partial_X J = 0, \\
&\partial_t J
+ 2\partial_X(\partial_Y - t\partial_X)\Delta_L^{-1} J
- \beta\bigl((\partial_Y - t\partial_X) D + \partial_X\Omega\bigr)
- \nu\Delta_L J = 0.
\end{aligned}
\right.
\end{align}

Now, we state the second main result of this paper.
\begin{theorem}\label{dingli2}
Fix $\beta\in \R$, and let $(n,\boldsymbol{v},\boldsymbol{b})$ be a solution to \eqref{2dfull} on $\mathbb{T}\times\mathbb{R}$ with initial data $(n_{\mathrm{in}},\boldsymbol{v}_{\mathrm{in}},\boldsymbol{b}_{\mathrm{in}}) \in H^m(m\ge0)$  satisfying $\operatorname{div}\boldsymbol{b}_{\mathrm{in}}=0$.

Define the structural parameters
\begin{align*}
\delta_\beta=\frac{1}{64(1+\beta^2)},
\qquad
\Gamma_\beta
=
\frac13\left[
\frac{1+\sqrt{1+\beta^2}}2
+
\max\left\{
1,\frac{\sqrt{1+\beta^2}-1}{2}
\right\}
\right],
\end{align*}
and assume that the diffusivity $\nu$ lies in the  regime
\begin{align*}
0<\nu\leq \delta_\beta^{3/2}=\left[\frac{1}{64(1+\beta^2)}\right]^{3/2}.
\end{align*}
Then there exists a constant $C_\beta>0$, independent of $\nu$ and $t$, such that for all $t\geq 0$:

\textup{(i)}
The sheared perturbation variables $(N_{\neq},\boldsymbol{V}_{\neq},\boldsymbol{H}_{\neq})$ satisfy
\begin{align*}
\|(N_{\neq},\boldsymbol{V}_{\neq},\boldsymbol{H}_{\neq})(t)\|_{H^m}
\leq
C_\beta\nu^{-\Gamma_\beta}
\exp\left[
-\frac{\delta_\beta}{4(1+\delta_\beta)}
\nu^{{1}/{3}}t
\right]
\|\mathcal{U}_{\mathrm{in}}\|_{H^m}.
\end{align*}

\textup{(ii)}
If in addition $|\partial_y|^{-1}(n_{\mathrm{in}},\boldsymbol{v}_{\mathrm{in}},\boldsymbol{b}_{\mathrm{in}})_0\in H^m(\R)$, then the zero streamwise modes satisfy
\begin{align*}
\|(n_0,v_0^2,b_0^1)(t)\|_{H^m}
&\leq
C_\beta\|(n_{\mathrm{in}},v^2_{\mathrm{in}},b_{\mathrm{in}}^1)_0\|_{H^m},
\nonumber\\
\|v_0^1(t)\|_{H^m}
&\leq\|v_0^1(0)\|_{H^m}+
C_\beta \||\partial_y|^{-1}(n_{\mathrm{in}},\boldsymbol{v}_{\mathrm{in}},\boldsymbol{b}_{\mathrm{in}})_0\|_{H^m}.
\end{align*}
\end{theorem}

\begin{remark}
 Theorem~\ref{dingli2} shows that for any fixed $\beta\in \R$ (including the decoupled case $\beta=0$), the nonzero streamwise modes exhibit an exponential decay rate of order $\nu^{1/3}$ without any loss of derivatives in shear coordinates. The prefactor $\nu^{-\Gamma_\beta}$ is an upper bound produced by the multiplier argument.  Moreover, for the zero mode $v_0^1$, exploiting the oscillatory structure $v_0^2 = -\partial_t\partial_y^{-1}n_0$ via integration by parts in Duhamel's formula eliminates the linear-in-$t$ lift-up growth at the expense of one negative vertical derivative on the initial data.
\end{remark}

\subsection{Main result III: Linear inviscid damping for 3D ideal compressible MHD}

We now turn to the three-dimensional setting on $\Omega_3=\mathbb{T}_x\times\mathbb{R}_y\times\mathbb{T}_z$. Consider the 3D Couette equilibrium
\begin{align}\label{lin1}
(\varrho_s,\boldsymbol{u}_s,\boldsymbol{B}_s)
=
(1,ye_1,\beta e_1),
\qquad
e_1=(1,0,0)^{\top},
\qquad
\beta\neq0.
\end{align}
Linearizing the 3D ideal compressible MHD system ($\mu=\mu'=\nu=0$) around \eqref{lin1} for the perturbations $(n,\boldsymbol{v},\boldsymbol{b})=(\varrho-1,\boldsymbol{u}-\boldsymbol{u}_s,\boldsymbol{B}-\boldsymbol{B}_s)$ yields
\begin{align}\label{lin3}
\left\{
\begin{aligned}
&\partial_t n+y\partial_x n+\operatorname{div}\boldsymbol{v}=0,\\
&\partial_t \boldsymbol{v}+y\partial_x\boldsymbol{v}+v^2e_1+\nabla n
-\beta\partial_x\boldsymbol{b}+\beta\nabla b^1=0,\\
&\partial_t \boldsymbol{b}+y\partial_x\boldsymbol{b}-b^2e_1
-\beta\partial_x\boldsymbol{v}+\beta e_1\operatorname{div}\boldsymbol{v}=0,\\
&\operatorname{div}\boldsymbol{b}=0,\\
&(n,\boldsymbol{v},\boldsymbol{b})|_{t=0}=\mathcal{U}_{\mathrm{in}}:=(n_{\mathrm{in}},\boldsymbol{v}_{\mathrm{in}},\boldsymbol{b}_{\mathrm{in}}).
\end{aligned}
\right.
\end{align}

Our third main theorem establishes linear inviscid damping and  growth upper bounds for system \eqref{lin3}.

\begin{theorem}\label{dingli3}
Fix $\beta \neq 0$, and let $(n,\boldsymbol{v},\boldsymbol{b})$ be a solution to the linearized three-dimensional ideal MHD system \eqref{lin3} on $\mathbb{T}\times\mathbb{R}\times\mathbb{T}$ with initial data $\mathcal{U}_{\mathrm{in}} = (n_{\mathrm{in}}, \boldsymbol{v}_{\mathrm{in}}, \boldsymbol{b}_{\mathrm{in}}) \in H^1$  satisfying $\operatorname{div} \boldsymbol{b}_{\mathrm{in}} = 0$. Then there exists a constant $C_\beta > 0$, depending only on $\beta$, such that for all $t \geq 0$,
\begin{align*}
\|(\mathbb{Q}\boldsymbol{v})_{\neq}^1(t)\|_{L^2} + \|(\mathbb{Q}\boldsymbol{v})_{\neq}^3(t)\|_{L^2} + \|b_{\neq}^2(t)\|_{L^2}
&\leq C_\beta \langle t \rangle^{-1/2} \|\mathcal{U}_{\mathrm{in}, \neq}\|_{H^{1/2}}, \\
\|(\mathbb{P}\boldsymbol{v})_{\neq}^2(t)\|_{L^2}
&\leq C_\beta \langle t \rangle^{-1} \|\mathcal{U}_{\mathrm{in}, \neq}\|_{H^1}, \\
\|(\mathbb{P}\boldsymbol{v})_{\neq}^1(t)\|_{L^2} + \|(\mathbb{P}\boldsymbol{v})_{\neq}^3(t)\|_{L^2} + \|b_{\neq}^3(t)\|_{L^2} + \| n_{\neq}(t) - \beta^{-1}b_{\neq}^1(t)\|_{L^2}
&\leq C_\beta \|\mathcal{U}_{\mathrm{in}, \neq}\|_{L^2}.
\end{align*}
Moreover, the remaining compressible and vertical components satisfy the growth estimate
\begin{align*}
\|n_{\neq}(t)\|_{L^2} + \|b_{\neq}^1(t)\|_{L^2} + \|(\mathbb{Q}\boldsymbol{v})_{\neq}^2(t)\|_{L^2} + \|v_{\neq}^2(t)\|_{L^2}
&\leq C_\beta \langle t \rangle^{1/2} \|\mathcal{U}_{\mathrm{in}, \neq}\|_{H^{1/2}}.
\end{align*}
\end{theorem}

\subsection{Main result IV: Enhanced dissipation for 3D viscous and resistive MHD}

Finally, we consider the three-dimensional viscous and resistive compressible MHD system on $\Omega_3=\mathbb{T}_x\times\mathbb{R}_y\times\mathbb{T}_z$. Linearizing \eqref{eq_original-system} around the 3D Couette state $(\varrho_s,\boldsymbol{u}_s,\boldsymbol{B}_s)=(1,ye_1,\beta e_1)$ with $\mu=\nu>0$ and $\mu'=0$ gives
\begin{equation}\label{3dfull}
\left\{
\begin{aligned}
&\partial_t n+y\partial_x n+\operatorname{div}\boldsymbol{v}=0,\\
&\partial_t \boldsymbol{v}+y\partial_x \boldsymbol{v}
+\begin{pmatrix}v^2\\0\\0\end{pmatrix}
+\nabla n-\nu\Delta \boldsymbol{v}-\nu\nabla\operatorname{div}\boldsymbol{v}
-\beta\partial_x \boldsymbol{b}+\beta\nabla b^1=0,\\
&\partial_t \boldsymbol{b}+y\partial_x \boldsymbol{b}
-\begin{pmatrix}b^2\\0\\0\end{pmatrix}
-\beta\partial_x\boldsymbol{v}+\beta e_1\operatorname{div}\boldsymbol{v}
-\nu\Delta \boldsymbol{b}=0,\\
&\operatorname{div}\boldsymbol{b}=0,\\
&(n,\boldsymbol{v},\boldsymbol{b})|_{t=0}=\mathcal{U}_{\mathrm{in}}:=(n_{\mathrm{in}},\boldsymbol{v}_{\mathrm{in}},\boldsymbol{b}_{\mathrm{in}}).
\end{aligned}
\right.
\end{equation}

We first introduce the 3D moving shear coordinates
\begin{align*}
X=x-ty,\qquad Y=y,\qquad Z=z,
\end{align*}
set $d=\operatorname{div}\boldsymbol{v}$, and define the sheared unknowns
\begin{align*}
(N,\boldsymbol{V},D,\boldsymbol{H})(t,X,Y,Z)
=
(n,\boldsymbol{v},d,\boldsymbol{b})(t,X+tY,Y,Z).
\end{align*}
Under this change of coordinates, the spatial derivatives transform according to
\begin{align*}
\partial_x=\partial_X,\qquad
\partial_y=\partial_Y^L
:=\partial_Y-t\partial_X,\qquad
\partial_z=\partial_Z,
\end{align*}
and the corresponding sheared differential operators are given by
\begin{align*}
\nabla_L
=
(\partial_X,\partial_Y^L,\partial_Z),
\qquad
\operatorname{div}_L\boldsymbol{V}
=
\nabla_L\cdot \boldsymbol{V} = D,
\qquad
\Delta_L
=
\partial_X^2+(\partial_Y^L)^{\,2}+\partial_Z^2.
\end{align*}
We denote the Fourier dual variables of $(X,Y,Z)$ by $(k,\eta,\ell)\in\mathbb{Z}\times\mathbb{R}\times\mathbb{Z}$. In these coordinates, the linearized 3D dissipative system \eqref{3dfull} takes the form
\begin{align}\label{eq:3d-linearized-shear}
\begin{cases}
\partial_tN+D=0,\\[2mm]
\partial_t\boldsymbol{V}
+\begin{pmatrix}V^2\\0\\0\end{pmatrix}
+\nabla_LN
-\nu\Delta_L\boldsymbol{V}
-\nu\nabla_LD
-\beta\partial_X\boldsymbol{H}
+\beta\nabla_LH^1=0,\\[4mm]
\partial_t\boldsymbol{H}
-\begin{pmatrix}H^2\\0\\0\end{pmatrix}
-\beta\partial_X\boldsymbol{V}
+\beta e_1D
-\nu\Delta_L\boldsymbol{H}=0,\\[2mm]
\operatorname{div}_L\boldsymbol{H}=0.
\end{cases}
\end{align}

For the above three dimensional dissipative system \eqref{3dfull}, we have  the following theorem.

\begin{theorem}\label{dingli4}
Fix $\beta\in \R$, and let $(n,\boldsymbol{v},\boldsymbol{b})$ be a solution to \eqref{3dfull} on $\mathbb{T}\times\mathbb{R}\times\mathbb{T}$ with initial data $(n_{\mathrm{in}},\boldsymbol{v}_{\mathrm{in}},\boldsymbol{b}_{\mathrm{in}}) \in H^{m+1}(m\ge0)$  satisfying $\operatorname{div}\boldsymbol{b}_{\mathrm{in}}=0$.

Define the structural parameters
$$ \widetilde\Gamma_\beta=\frac{32+4|\beta|}{3(1-\widetilde{\delta}_\beta)},\qquad \widetilde{\delta}_\beta=\frac{1}{\max\{512,\,2048\beta^2\}},\qquad c_\beta = \frac{\widetilde{\delta}_\beta}{4(1+\widetilde{\delta}_\beta)}$$
and assume that the diffusivity $\nu$ lies in the  regime
\begin{align}\label{thm:3d-mu}
0<\nu\leq
\frac{2^{-15}}{(1+\beta^2)^{3/2}}.
\end{align}
Then there  exists a constant $C_\beta>0$, depending only on $\beta$, such that for all $t\geq 0$:

\textup{(i)}
The nonzero streamwise modes in shear coordinates satisfy the exponential decay estimate
\begin{align}\label{thm:3d-nonzero}
\|(N,\boldsymbol{V},\boldsymbol{H})_{\neq}(t)\|_{H^m}
\leq
C_\beta\,
\nu^{-\widetilde\Gamma_\beta}
e^{-c_\beta\nu^{{1}/{3}}t}
\|(n,\boldsymbol{v},\boldsymbol{b})_{\mathrm{in}}\|_{H^{m+1}}.
\end{align}

\textup{(ii)}
Let $m\geq0$ and assume that
$(n_{\mathrm{in}},\boldsymbol{v}_{\mathrm{in}},\boldsymbol{b}_{\mathrm{in}})_0
\in H^m(\mathbb R\times\mathbb T)$.
For the zero streamwise mode ($k=0$), the transverse magnetic
components satisfy
\begin{align*}
\bigl\|(b_0^2,b_0^3)(t)\bigr\|_{H^m}
\leq
\bigl\|(b_{\mathrm{in},0}^2,b_{\mathrm{in},0}^3)\bigr\|_{H^m},
\qquad t\geq0.
\end{align*}
The remaining components obey the algebraic bounds
\begin{align}
&\bigl\|
\bigl(
n_0,
|\nabla_{yz}|^{-1}\operatorname{div}_{yz}(v_0^2,v_0^3),
v_0^2,v_0^3,\boldsymbol{b}_0
\bigr)(t)
\bigr\|_{H^m}
\leq
C_\beta
\bigl\|(n_{\mathrm{in}},\boldsymbol{v}_{\mathrm{in}},\boldsymbol{b}_{\mathrm{in}})_0
\bigr\|_{H^m}
+
C_\beta t\,
\|b_{\mathrm{in},0}^2\|_{H^m},\label{thm:3d-zero-sobolev1}\\[2mm]
&\|v_0^1(t)\|_{H^m}
\leq
\|v_{\mathrm{in},0}^1\|_{H^m}
+
C_\beta t\,
\bigl\|(n_{\mathrm{in}},\boldsymbol{v}_{\mathrm{in}},\boldsymbol{b}_{\mathrm{in}})_0
\bigr\|_{H^m}
+
C_\beta t^2\,
\|b_{\mathrm{in},0}^2\|_{H^m}.\label{thm:3d-zero-sobolev}
\end{align}
Here
\begin{align*}
\nabla_{yz}=(\partial_y,\partial_z),\qquad
\operatorname{div}_{yz}(v_0^2,v_0^3)
=\partial_yv_0^2+\partial_zv_0^3,
\qquad
|\nabla_{yz}|=(-\Delta_{yz})^{1/2}.
\end{align*}
The operator
$|\nabla_{yz}|^{-1}\operatorname{div}_{yz}$
is understood as a Fourier multiplier on the transverse velocity.
The constant $C_\beta>0$ is independent of $t$ and $\nu$.
\end{theorem}
\begin{remark}
The terms involving $b_{\mathrm{in},0}^2$ account for magnetic
stretching by the background shear and its coupling to the velocity.
The quadratic term in \eqref{thm:3d-zero-sobolev} is an upper bound.

If, in addition,
\begin{align*}
b_{\mathrm{in},0}^2=0,
\end{align*}
then $b_0^2(t)\equiv0$, and \eqref{thm:3d-zero-sobolev1} gives uniform-in-time bounds for the density, transverse velocity, and magnetic perturbations, while \eqref{thm:3d-zero-sobolev} gives an at-most-linear lift-up bound for $v_0^1$.
Under this structural condition, if also
\begin{align*}
|\partial_y|^{-1}
(n_{\mathrm{in}},
 v_{\mathrm{in}}^2,
 v_{\mathrm{in}}^3,
 b_{\mathrm{in}}^1)_0
\in H^m(\mathbb R\times\mathbb T),
\end{align*}
then the streamwise velocity satisfies the refined estimate
\begin{align}\label{thm:3d-zero-refined}
\|v_0^1(t)\|_{H^m}
\leq&
\|v_{\mathrm{in},0}^1\|_{H^m}
+
C_\beta
\bigl\|
|\partial_y|^{-1}
(n_{\mathrm{in}},
 v_{\mathrm{in}}^2,
 v_{\mathrm{in}}^3,
 b_{\mathrm{in}}^1)_0
\bigr\|_{H^m}
+
t\,
\bigl\|
(v_{\mathrm{in},0}^2,v_{\mathrm{in},0}^3)
\bigr\|_{H^m}.
\end{align}
We prove \eqref{thm:3d-zero-refined} at the end of the proof of Lemma~\ref{le_3d_zero}.
\end{remark}

\vskip .1in
\subsection{Organization of the paper}
The remainder of the paper is organized as follows.
\begin{itemize}[leftmargin=2em]
\item In Section~\ref{sec:2i}, we prove Theorem~\ref{dingli1} for the 2D ideal compressible MHD system. Passing to Fourier shear coordinates, we introduce the good unknown $\boldsymbol{{W}}=({W}^1,{W}^2)^{\top}$ to derive a symmetric $2\times 2$ wave system, perform a slow--fast diagonalization in the exterior region, match the adiabatic action with the critical wave energy across the interfaces, and recover the physical variables in Section~\ref{subsec_complete}.

\item In Section~\ref{sec:2d}, we prove Theorem~\ref{dingli2} for the 2D viscous and resistive compressible MHD system. We construct the time-dependent Fourier multipliers in Section~\ref{subsec:2d-multipliers}, establish the $\nu^{1/3}$ enhanced dissipation estimate for the nonzero streamwise modes via the good unknown $\Omega+N-\nu D$ and hypocoercive energy functionals in Section~\ref{subsec:2d-nonzero}, and bound the zero streamwise mode in Section~\ref{subsec:2d-zero}.
\item In Section~\ref{sec:3i}, we prove Theorem~\ref{dingli3} for the 3D ideal compressible MHD system. We formulate the $3\times 3$ symmetric wave system for $\boldsymbol{{W}}=({W}^1,{W}^2,{W}^3)^{\top}$, analyze the time-dependent rotation of the slow--fast--Alfv\'en eigenframe, and close the uniform exterior energy bounds via the anisotropically weighted action functional $J_L$.
\item In Section~\ref{sec:3d}, we prove Theorem~\ref{dingli4} for the 3D viscous and resistive compressible MHD system, combining 3D Fourier multipliers and modified hypocoercive energies for the nonzero streamwise modes with a direct analysis of the zero streamwise mode.
\end{itemize}

\section{Proof of Theorem~\ref{dingli1}: Ideal two-dimensional compressible MHD}
\label{sec:2i}

In this section, we shall prove Theorem~\ref{dingli1}. Passing to the sheared coordinates $(X,Y)=(x-ty,y)$, we set
\begin{align*}
 (N,\boldsymbol{V},\boldsymbol{H})(t,X,Y)=(n,\boldsymbol{v},\boldsymbol{b})(t,X+tY,Y),
\end{align*}
so that the spatial gradient and Laplacian become
\begin{align*}
 \nabla_L=(\partial_X,\partial_Y-t\partial_X),\qquad
 \Delta_L=\partial_X^2+(\partial_Y-t\partial_X)^2.
\end{align*}
Let $(k,\eta)\in\mathbb{Z}\times\mathbb{R}$ denote the Fourier dual variables of $(X,Y)$. Restricting attention to the nonzero streamwise modes $k\neq0$, we write
\begin{align*}
 q(t)=\eta-kt,
 \qquad \tau(t)={q(t)}/{k}={\eta}/{k}-t,
 \qquad p(t)=k^2+q(t)^2=k^2\bigl(1+\tau(t)^2\bigr)
\end{align*}
for the sheared vertical frequency, the shifted time variable, and the Fourier symbol of $-\Delta_L$, respectively. Taking the Fourier transform of \eqref{eq:linearized} in $(X,Y)$ and abusing notation  by omitting hats, we obtain for each $k\neq0$ the modewise system:
\begin{equation}\label{eq:fourier-system}
\left\{
\begin{aligned}
 &\partial_tN+\ii kV^1+\ii qV^2=0,\\
 &\partial_tV^1+V^2+\ii kN=0,\\
 &\partial_tV^2+\ii qN-\ii k\beta H^2+\ii q\beta H^1=0,\\
 &\partial_tH^1-H^2+\ii\beta qV^2=0,\\
 &\partial_tH^2-\ii k\beta V^2=0,\\
 &kH^1+qH^2=0.
\end{aligned}
\right.
\end{equation}

\subsection{A good unknown and the symmetric wave system}\label{sec_goodunknown}
From the first and fourth equations in \eqref{eq:fourier-system}, we observe that the linear combination $N-\beta^{-1}H^1$ effectively eliminates the coupling term involving $qV^2$:
\begin{align*}
\partial_t\left(N-\beta^{-1} H^1\right)
=-\ii kV^1-\beta^{-1} H^2.
\end{align*}
Moreover, the fifth equation in \eqref{eq:fourier-system} directly yields
\begin{align*}
\partial_t\left(\frac{H^2}{\ii k\beta}\right)=V^2.
\end{align*}
These observations motivate the introduction of the new variables
\begin{equation}\label{eq:zeta-def}
{W}^1=\frac{\ii}{k}\left(N-\beta^{-1} H^1\right),
\qquad
{W}^2=\frac{1}{\ii k\beta}H^2.
\end{equation}

Invoking the magnetic divergence constraint $kH^1+qH^2=0$, we can express the magnetic components as
\begin{align*}
H^1=-\ii\beta q{W}^2,
\qquad
H^2=\ii k\beta{W}^2,
\end{align*}
which in turn implies
\begin{align*}
N=-\ii(k{W}^1+q{W}^2).
\end{align*}
Furthermore, the evolution of ${W}^1$ and ${W}^2$ is governed by
\begin{align*}
\partial_t{W}^1=V^1+{W}^2,
\qquad
\partial_t{W}^2=V^2.
\end{align*}
We can therefore reconstruct the original physical variables strictly from $\boldsymbol{{W}}=({W}^1,{W}^2)^{\top}$ and its time derivative:
\begin{equation}\label{eq:reconstruction}
\begin{aligned}
V^1&=\partial_t{W}^1-{W}^2,
&\quad V^2&=\partial_t{W}^2,\\
N&=-\ii(k{W}^1+q{W}^2),
&\quad H^1&=-\ii\beta q{W}^2,
&\quad H^2&=\ii k\beta{W}^2.
\end{aligned}
\end{equation}

Differentiating the equations for ${W}^1$ and ${W}^2$ with respect to time and substituting the relations for $V^1$ and $V^2$, we arrive at a closed second-order wave system for $\boldsymbol{{W}}$:
\begin{equation}\label{eq:oscillator}
\partial_t^2\boldsymbol{{W}}+\mathcal{A}_\beta(t)\boldsymbol{{W}}=0,
\qquad \text{with}\quad
\mathcal{A}_\beta(t)=k^2\mathcal{M}_\beta(\tau),
\end{equation}
where the time-dependent matrix $\mathcal{M}_\beta(\tau)$ is given by
\begin{equation}\label{eq:Mbeta}
\mathcal{M}_\beta(\tau)=
\begin{pmatrix}
1&\tau\\
\tau&\beta^2+(1+\beta^2)\tau^2
\end{pmatrix}.
\end{equation}

For any $\boldsymbol{z} \in \mathbb{C}^2$, the associated quadratic form is
\begin{equation}\label{eq:quadratic-form}
\boldsymbol{z}^*\mathcal{A}_\beta(t)\boldsymbol{z}
=|kz_1+qz_2|^2+\beta^2(k^2+q^2)|z_2|^2.
\end{equation}
In particular, $\mathcal{A}_\beta(t)$ is strictly positive definite whenever $k\neq0$ and $\beta\neq0$. In view of the reconstruction formulas \eqref{eq:reconstruction}, this quadratic form evaluated at $\boldsymbol{{W}}$ coincides precisely with the physical potential energy:
\begin{equation*}
\boldsymbol{{W}}^*\mathcal{A}_\beta(t)\boldsymbol{{W}}
=|N|^2+|\boldsymbol{H}|^2.
\end{equation*}

By the elementary inequality $|z_1|^2+|z_2|^2 \le 2|z_1+\tau z_2|^2 + 2(1+\tau^2)|z_2|^2$, the expression \eqref{eq:quadratic-form} implies the structural coercivity bounds
\begin{equation}\label{eq:A-coercivity}
c_\beta k^2|\boldsymbol{z}|^2
\le \boldsymbol{z}^*\mathcal{A}_\beta(t)\boldsymbol{z}
\le C_\beta k^2\langle\tau\rangle^2|\boldsymbol{z}|^2,
\end{equation}
where $c_\beta, C_\beta>0$ denote constants depending only on $\beta$.

At the initial time $t=0$, the relations \eqref{eq:zeta-def}--\eqref{eq:reconstruction} ensure that the energy of the wave system is controlled by the initial physical perturbation:
\begin{equation}\label{eq:initial-energy}
E_{W}(0):=
|\partial_t \boldsymbol{{W}}(0)|^2
+\boldsymbol{{W}}(0)^*\mathcal{A}_\beta(0)\boldsymbol{{W}}(0)
\le C_\beta
\bigl(
|N_{\mathrm{in}}|^2+|\boldsymbol{V}_{\mathrm{in}}|^2+|\boldsymbol{H}_{\mathrm{in}}|^2
\bigr).
\end{equation}
Indeed, the potential part is exactly $|N_{\mathrm{in}}|^2+|\boldsymbol{H}_{\mathrm{in}}|^2$, while for the kinetic part we have $\partial_t\boldsymbol{{W}} = (V^1+{W}^2, V^2)^{\top}$ with $|{W}^2| \le |H^2|/|\beta k| \le |\boldsymbol{H}|/|\beta|$ since $|k| \ge 1$.

\begin{remark}
	This reduction is reminiscent of the wave formulation used by Wu and Zhu for two-dimensional non-resistive compressible MHD near a constant background magnetic field \cite{WuZhu2022}, where the wave structure reveals regularization induced by the magnetic field.   In physical variables the corresponding relations
	are $\boldsymbol{v}=(\partial_t+y\partial_x)\boldsymbol{{W}}-{W}^2e_1$,
	$n=-\operatorname{div}\boldsymbol{{W}}$ and
	$\boldsymbol{b}=\beta\partial_x \boldsymbol{{W}}-\beta e_1\operatorname{div} \boldsymbol{{W}}$.
	These are consistent with the displacement formulation for ideal MHD
	equilibria with flow \cite{FriemanRotenberg1960}.
	The contribution used here is the explicit invertible reduction for Couette
	flow and the frequency-uniform estimates obtained from its time-dependent
	wave matrix.
\end{remark}

\subsection{Slow--fast decomposition and exterior control}

The trace and determinant of $\mathcal{M}_\beta(\tau)$ are
\begin{align*}
 \operatorname{tr}\mathcal{M}_\beta=(1+\beta^2)(1+\tau^2),
 \qquad
 \det \mathcal{M}_\beta=\beta^2(1+\tau^2).
\end{align*}
Its eigenvalues $\lambda_s\le\lambda_f$ are the two roots of
\begin{equation}\label{eq:eigen-polynomial}
 \lambda^2-(1+\beta^2)(1+\tau^2)\lambda
 +\beta^2(1+\tau^2)=0.
\end{equation}
Explicitly,
\begin{align*}
 \lambda_{s,f}(\tau)
 =\frac12\left((1+\beta^2)(1+\tau^2)
 \mp\sqrt{(1+\beta^2)^2(1+\tau^2)^2
 -4\beta^2(1+\tau^2)}\right).
\end{align*}
The eigenvalues coincide only when $|\beta|=1$ and $\tau=0$.  In this region, there is no
diagonalization.

We do not need a delicate asymptotic expansion of
the roots.  What matters is to identify their two different scales and to know
how fast those scales vary along a Fourier trajectory.  The next lemma shows
that one branch remains of order one while the other grows like
$\la\tau\ra^2$.  After taking square roots this will produce a slow frequency
of order $|k|$ and a fast frequency of order $|k|\la\tau\ra$. For any fixed $\beta\neq0,$ let $R_\beta\ge4$ be a constant depending only on $\beta$.

\begin{lemma}\label{lem:eigen}
There are constants $0<c_\beta<C_\beta<\infty$ such that
\begin{align*}
 c_\beta\le \lambda_s(\tau)\le C_\beta,
 \qquad
 c_\beta\la\tau\ra^2\le \lambda_f(\tau)
 \le C_\beta\la\tau\ra^2
\end{align*}
for all $\tau\in\R$.  In addition, for $|\tau|\ge R_\beta\ge4$, we have
\begin{align*}
	&|\pa_t\lambda_s|\le C_\beta\la\tau\ra^{-3},&
	|\pa_t^2\lambda_s|\le& C_\beta\la\tau\ra^{-4},\\
	&|\pa_t\lambda_f|\le C_\beta\la\tau\ra,&
	|\pa_t^2\lambda_f|\le& C_\beta.
\end{align*}
Here $\pa_t=-\pa_\tau$ along a fixed Fourier trajectory $(k,\eta)$.
\end{lemma}

\begin{proof}
Because $\mathcal{M}_\beta$ is positive definite, both eigenvalues are positive and
$\lambda_s+\lambda_f=\operatorname{tr}\mathcal{M}_\beta$.  Hence
\begin{align*}
 \frac{\operatorname{tr}\mathcal{M}_\beta}{2}\le \lambda_f\le \operatorname{tr}\mathcal{M}_\beta.
\end{align*}
Using $\lambda_s\lambda_f=\det \mathcal{M}_\beta$ gives rise to
\begin{align*}
 \frac{\det \mathcal{M}_\beta}{\operatorname{tr}\mathcal{M}_\beta}\le \lambda_s\le \frac{2\det \mathcal{M}_\beta}{\operatorname{tr}\mathcal{M}_\beta}.
\end{align*}
Since $\frac{\det \mathcal{M}_\beta}{\operatorname{tr}\mathcal{M}_\beta}=\frac{\beta^2}{1+\beta^2} $, this gives
$\lambda_s\sim_\beta1$ and
$\lambda_f\sim_\beta1+\tau^2$ uniformly in $\tau$.

It remains to quantify the variation of the two branches for large
$|\tau|$.  Let $z=1+\tau^2$ and
\begin{align*}
 c_\beta^*=\frac{4\beta^2}{(1+\beta^2)^2}\le1.
\end{align*}
Rationalizing the slow root $ \lambda_s$ in \eqref{eq:eigen-polynomial} gives
\begin{align*}
 \lambda_s(z)
 =\frac{2\beta^2}{1+\beta^2}
 \left(1+\sqrt{1-\frac{c_\beta^*}{z}}\right)^{-1}.
\end{align*}
For $|\tau|\ge R_\beta\ge 4$,  one has $z\ge 17$  and
$1- {c_\beta^*}/{z}\ge {16}/{17}$.  All denominators in the next differentiations are
thus bounded away from zero.  Differentiating once in $z$ gives
\begin{align*}
 \pa_z\lambda_s
 =-\frac{\beta^2c_\beta^*}{1+\beta^2}
 \frac{z^{-2}(1-c_\beta^*/z)^{-1/2}}
 {\left(1+\sqrt{1-c_\beta^*/z}\right)^2},
\end{align*}
Hence, we obtain $|\pa_z\lambda_s|\le C_\beta z^{-2}$.  Differentiating this expression once
more yields $|\pa_z^2\lambda_s|\le C_\beta z^{-3}$.  Along a fixed Fourier
trajectory,
\begin{align*}
 \pa_tz=-2\tau,\qquad \pa_t^2z=2.
\end{align*}
Consequently, we have
\begin{align*}
 |\pa_t\lambda_s|
 =|\pa_z\lambda_s|\,|\pa_tz|
 \le C_\beta |\tau|z^{-2}
 \le C_\beta\la\tau\ra^{-3},
\end{align*}
and
\begin{align*}
 |\pa_t^2\lambda_s|
 \le |\pa_z^2\lambda_s|\,|\pa_tz|^2
     +|\pa_z\lambda_s|\,|\pa_t^2z|
 \le C_\beta\la\tau\ra^{-4}.
\end{align*}
Finally, since $\lambda_f=(1+\beta^2)z-\lambda_s$, the preceding estimates together with
$|\pa_tz|\lesssim\la\tau\ra$ and $\pa_t^2z=2$ imply
\begin{align*}
 |\pa_t\lambda_f|\le C_\beta\la\tau\ra,
 \qquad
 |\pa_t^2\lambda_f|\le C_\beta.
\end{align*}
This proves Lemma \ref{lem:eigen}.
\end{proof}

Define the two characteristic frequencies by
\begin{align*}
 \omega_s=|k|\sqrt{\lambda_s},
 \qquad
 \omega_f=|k|\sqrt{\lambda_f}.
\end{align*}
We refer to $\omega_s$ and $\omega_f$ as the slow and fast frequencies, respectively.
Lemma~\ref{lem:eigen} gives
\begin{equation}\label{eq:frequency-size}
 \omega_s\sim_\beta |k|,
 \qquad
 \omega_f\sim_\beta |k|\la\tau\ra.
\end{equation}
\begin{corollary}\label{Cor:freq}
	For $|\tau|\ge 4$,  we have
	\begin{equation*}
	\begin{aligned}
	|\pa_t\omega_s|&\le C_\beta|k|\la\tau\ra^{-3},
	&|\pa_t^2\omega_s|&\le C_\beta|k|\la\tau\ra^{-4},\\
	|\pa_t\omega_f|&\le C_\beta|k|,
	&|\pa_t^2\omega_f|&\le C_\beta|k|\la\tau\ra^{-1}.
	\end{aligned}
	\end{equation*}
\end{corollary}

Since the eigenvalue bounds alone do not control the original variables, and we also need to know the orientation of the eigendirections and the rate at which they rotate, we next diagonalize away from the critical region. For $|\tau|\ge 4$,  the two
eigenvalues are uniformly separated.  Define
\begin{align*}
 \alpha(\tau)=\frac{\lambda_s(\tau)-1}{\tau},
\end{align*}
and choose the orthonormal eigenvectors
\begin{align*}
 \boldsymbol{e}_s=\frac{(1,\alpha)^{\top}}{\sqrt{1+\alpha^2}},
 \qquad
 \boldsymbol{e}_f=\frac{(-\alpha,1)^{\top}}{\sqrt{1+\alpha^2}}.
\end{align*}
Writing $\alpha=\tan\theta$, we have
\begin{align*}
 \mathcal{R}(\tau)=(\boldsymbol{e}_s,\boldsymbol{e}_f)
 =\begin{pmatrix}
 \cos\theta&-\sin\theta\\
 \sin\theta&\cos\theta
 \end{pmatrix}, \qquad \mathcal{R}^{\top} \mathcal{M}_\beta \mathcal{R} = \operatorname{diag}\{\lambda_s, \lambda_f\}.
\end{align*}

The next lemma shows that, in the far
field, the slow eigenvector is almost horizontal, the fast eigenvector is
almost vertical, and the rotation speed is integrable.

\begin{lemma}\label{lem:rotation}
For $|\tau|\ge 4$, we have
\begin{align*}
 |\boldsymbol{e}_s^2|+|\boldsymbol{e}_f^1|\le C_\beta\la\tau\ra^{-1},
 \qquad
 |\boldsymbol{e}_s^1|+|\boldsymbol{e}_f^2|\le2,
\end{align*}
and
\begin{align*}
 |\pa_t\theta|\le C_\beta\la\tau\ra^{-2},
 \qquad
 |\pa_t^2\theta|\le C_\beta\la\tau\ra^{-3}.
\end{align*}
\end{lemma}

\begin{proof}
Since $|\lambda_s-1|\le C_\beta$ and $ |\tau| \ge 4$, we have $
 |\alpha(\tau)|
 ={|\lambda_s-1|}/{|\tau|}
 \le C_\beta \langle \tau \rangle^{-1}.$
This gives rise to
\begin{align*}
 |\boldsymbol{e}_s^2| + |\boldsymbol{e}_f^1|=\frac{2|\alpha|}{\sqrt{1+\alpha^2}} \le C_\beta \langle \tau \rangle^{-1},\qquad |\boldsymbol{e}_s^1|+|\boldsymbol{e}_f^2|=\frac{2}{\sqrt{1+\alpha^2}}\le2.
\end{align*}

For the rotation rate, note that $\pa_t\tau=-1$.  Differentiating
$\alpha= \frac{\lambda_s-1}{\tau}$  gives
\begin{align*}
 \pa_t\alpha
 =\frac{\pa_t\lambda_s}{\tau}
  +\frac{\lambda_s-1}{\tau^2}.
\end{align*}
By Lemma \ref{lem:eigen}, the first term is $O_\beta(\la\tau\ra^{-4})$ and the second is
$O_\beta(\la\tau\ra^{-2})$; hence
$|\pa_t\alpha|\le C_\beta\la\tau\ra^{-2}$.  Differentiating once more,
\begin{align*}
 \pa_t^2\alpha
 =\frac{\pa_t^2\lambda_s}{\tau}
  +\frac{2\pa_t\lambda_s}{\tau^2}
  +\frac{2(\lambda_s-1)}{\tau^3},
\end{align*}
so Lemma~\ref{lem:eigen} yields
$|\pa_t^2\alpha|\le C_\beta\la\tau\ra^{-3}$.  Finally, since
$\theta=\arctan\alpha$,
\begin{align*}
 \pa_t\theta=\frac{\pa_t\alpha}{1+\alpha^2},
 \qquad
 \pa_t^2\theta
 =\frac{\pa_t^2\alpha}{1+\alpha^2}
  -\frac{2\alpha(\pa_t\alpha)^2}{(1+\alpha^2)^2}.
\end{align*}
The already established bounds for $\alpha$, $\pa_t\alpha$ and
$\pa_t^2\alpha$ give the  estimates.
\end{proof}

\smallskip
Define
\begin{align*}
 \boldsymbol{W}=\mathcal{R}(\tau)\boldsymbol y,
 \qquad
 \boldsymbol y=(y_s,y_f)^{\top},
\end{align*}
and
\begin{align*}
 \mathcal{C}:=\mathcal{R}^{\top}\pa_t\mathcal{R}
 =\begin{pmatrix}0&-\pa_t\theta\\ \pa_t\theta&0\end{pmatrix}.
\end{align*}
We have
\begin{align*}
 \pa_t\boldsymbol{W}
 =\mathcal{R}(\pa_t\boldsymbol y+\mathcal{C}\boldsymbol y).
\end{align*}
Substituting this relation into \eqref{eq:oscillator} gives
\begin{equation*}
\left\{
\begin{aligned}
 \pa_t^2y_s+\omega_s^2y_s
 &=2\partial_t \theta\pa_ty_f+\partial_t^2 \theta y_f+\theta_t^2y_s=:F_s,\\
 \pa_t^2y_f+\omega_f^2y_f
 &=-2\partial_t \theta\pa_ty_s-\partial_t^2 \theta y_s+\theta_t^2y_f=:F_f.
\end{aligned}
\right.
\end{equation*}
The key point is that the mode coupling is of order
$\la\tau\ra^{-2}$ or better(see Lemma \ref{lem:rotation}).

For $\partial_t^2y+\omega^2y=0$, the normalized energy
$\lvert \partial_ty\rvert^2+\omega^2\lvert y\rvert^2$
varies proportionally to ${\partial_t\omega}/{\omega}$.
On the fast branch,
$\omega_f\sim |k|\langle\tau\rangle$ and
${|\partial_t\omega_f|}/{\omega_f}\sim\langle\tau\rangle^{-1}$,
which is not integrable.
This logarithmic loss is an artifact of the energy choice.
We therefore take the energy
${|\partial_ty|^2}/{\omega}+\omega|y|^2$;
the cross correction in the following lemma cancels its leading variation exactly,
leaving only an integrable derivative of the frequency.

\begin{lemma}\label{lem:adiabatic}
Consider
\begin{align*}
 \partial_t^2y+(\omega(t))^2y=F,
 \qquad \omega(t)>0,
\end{align*}
and define
\begin{equation*}
 I=\frac{|\partial_ty|^2}{\omega}+\omega|y|^2,
 \qquad
 a=\frac{\partial_t\omega}{\omega^2},
 \qquad
 J=I+a\operatorname{Re}(y\overline{\partial_ty}).
\end{equation*}
If $|a|\le1/2$, then
\begin{align*}
 \frac34I\le J\le\frac54I,
\end{align*}
and
\begin{equation}\label{2deq:action-derivative}
 |\partial_t J|
 \le \frac12|\partial_t a|I
 +3\frac{|F|}{\sqrt\omega}I^{1/2}.
\end{equation}
\end{lemma}

\begin{proof}
By the arithmetic--geometric mean inequality,
\begin{align*}
 |y|\,|\partial_ty|
 \le\frac12\left(\frac{|\partial_ty|^2}{\omega}+\omega|y|^2\right)
 =\frac12I,
\end{align*}
which gives the equivalence of $I$ and $J$.

A direct differentiation gives
\begin{align*}
 \partial_t I
 =\frac{2}{\omega}\operatorname{Re}(F\overline{\partial_ty})
 -\frac{\partial_t\omega}{\omega^2}
 \bigl(|\partial_ty|^2-\omega^2|y|^2\bigr).
\end{align*}
On the other hand,
\begin{align*}
 \frac{\dd}{\dd t}\operatorname{Re}(y\overline{\partial_ty})
 =|\partial_ty|^2-\omega^2|y|^2
 +\operatorname{Re}(y\overline F).
\end{align*}
Because $a=\partial_t\omega/\omega^2$, the nonintegrable variation of the standard
action cancels exactly, and hence
\begin{align*}
 \partial_t J
 =\frac{2}{\omega}\operatorname{Re}(F\overline{\partial_ty})
 +\partial_t a\operatorname{Re}(y\overline{\partial_ty})
 +a\operatorname{Re}(y\overline F).
\end{align*}
Since
\begin{align*}
 |\partial_ty|\le\sqrt\omega I^{1/2},
 \qquad
 |y|\le\omega^{-1/2}I^{1/2},
\end{align*}
and $|a|\le1/2$, we obtain \eqref{2deq:action-derivative}.
\end{proof}

For the slow and fast frequencies set
\begin{align*}
 a_j=\frac{\pa_t\omega_j}{\omega_j^2},
 \qquad j\in\{s,f\}.
\end{align*}
By \eqref{eq:frequency-size}, Corollary \ref{Cor:freq} and $k \neq 0$ we obtain
\begin{align*}
 |a_s|\le C_\beta |k|^{-1} \la\tau\ra^{-3},
 \qquad
 |a_f|\le C_\beta |k|^{-1} \la\tau\ra^{-2},
\end{align*}
and
\begin{align*}
 |\pa_ta_s|\le C_\beta |k|^{-1} \la\tau\ra^{-4},
 \qquad
 |\pa_ta_f|\le C_\beta |k|^{-1} \la\tau\ra^{-3}.
\end{align*}

Let
\begin{align*}
 I_s=&\frac{|\partial_t y_s|^2}{\omega_s}+\omega_s|y_s|^2, & I_f=&\frac{|\partial_t y_f|^2}{\omega_f}+\omega_f|y_f|^2,& \\
 J_s=&I_s+a_s\operatorname{Re}(y_s\overline{\partial_ty_s}), &J_f=&I_f+a_f\operatorname{Re}(y_f\overline{\partial_ty_f}).
\end{align*}
 and define the total energy as
\begin{align*}
 \mathcal{J}_{tot}=J_s+J_f.
\end{align*}

\begin{proposition}\label{prop:exterior}
For $|\tau|\ge R_\beta$, we have
\begin{equation}\label{eq:exterior-diff}
 |\pa_t\mathcal{J}_{tot}|
 \le C_\beta\la\tau\ra^{-3/2}\mathcal{J}_{tot}.
\end{equation}
Consequently, on any time interval $[t_1,t_2]$ contained in
$\big\{|\tau|\ge R_\beta\big\}$,
\begin{align*}
 \mathcal{J}_{tot}(t_2)\sim_\beta \mathcal{J}_{tot}(t_1).
\end{align*}
\end{proposition}

\begin{proof}
We first estimate the forcing terms in the diagonal system.  Since
$J_j\sim I_j$ and
\begin{align*}
 |\pa_ty_j|\le \sqrt{\omega_j}\,I_j^{1/2},
 \qquad
 |y_j|\le \omega_j^{-1/2}I_j^{1/2},
\end{align*}
the slow forcing satisfies
\begin{align*}
 \frac{|F_s|}{\sqrt{\omega_s}}
 &\le 2|\partial_t \theta|
       \sqrt{\frac{\omega_f}{\omega_s}}I_f^{1/2}
   +\frac{|\partial_t^2 \theta|}{\sqrt{\omega_s\omega_f}}I_f^{1/2}
   +\frac{|\partial_t \theta|^2}{\omega_s}I_s^{1/2}.
\end{align*}
Using
$\omega_s\sim_\beta|k|$,
$\omega_f\sim_\beta|k|\la\tau\ra$ and Lemma \ref{lem:rotation} gives rise to
\begin{align}
 \frac{|F_s|}{\sqrt{\omega_s}}
 &\le C_\beta\la\tau\ra^{-3/2}I_f^{1/2}
     +C_\beta\la\tau\ra^{-4}I_s^{1/2}.
 \label{eq:Fs-action}
\end{align}
Similarly,
\begin{align}
 \frac{|F_f|}{\sqrt{\omega_f}}
 &\le 2|\partial_t \theta|
       \sqrt{\frac{\omega_s}{\omega_f}}I_s^{1/2}
   +\frac{|\partial_t^2 \theta|}{\sqrt{\omega_s\omega_f}}I_s^{1/2}
   +\frac{|\partial_t \theta|^2}{\omega_f}I_f^{1/2}\nonumber\\
   &\le C_\beta\la\tau\ra^{-5/2}I_s^{1/2}
   +C_\beta\la\tau\ra^{-5}I_f^{1/2}.
   \label{eq:Ff-action}
\end{align}

We now apply Lemma~\ref{lem:adiabatic} separately to $y_s$ and $y_f$. Choosing $ R_\beta \ge 4$  large enough such that $ |a_j| = {|\partial_t\omega_j|}/{\omega^2_j} \le 1/2$, then
using $|\pa_ta_s|\lesssim_\beta\la\tau\ra^{-4}$,
$|\pa_ta_f|\lesssim_\beta\la\tau\ra^{-3}$ and
\eqref{eq:Fs-action}--\eqref{eq:Ff-action}, we get
\begin{align*}
 |\pa_tJ_s|
 &\le C_\beta\la\tau\ra^{-4}I_s
   +C_\beta\la\tau\ra^{-3/2}I_s^{1/2}I_f^{1/2},\\
 |\pa_tJ_f|
 &\le C_\beta\la\tau\ra^{-3}I_f
   +C_\beta\la\tau\ra^{-5/2}I_s^{1/2}I_f^{1/2}.
\end{align*}
By $2I_s^{1/2}I_f^{1/2}\le I_s+I_f$ and $J_j\sim I_j$,
\begin{align*}
 |\pa_t\mathcal{J}_{tot}|
 \le C_\beta\la\tau\ra^{-3/2}(I_s+I_f)
 \le C_\beta\la\tau\ra^{-3/2}\mathcal{J}_{tot},
\end{align*}
which is \eqref{eq:exterior-diff}.

Since $\pa_t\tau=-1$, for any exterior interval $[t_1,t_2]$, we have
\begin{align*}
 \left|\log\frac{\mathcal{J}_{tot}(t_2)}{\mathcal{J}_{tot}(t_1)}\right|
 \le C_\beta\int_{t_1}^{t_2}\la\tau(s)\ra^{-3/2}\dd s
 \le C_\beta\int_{R_\beta}^{\infty}\la r\ra^{-3/2}\dd r
 \le C_\beta.
\end{align*}
Exponentiating gives the required two-sided comparison.
\end{proof}

\subsection{Critical propagation and global mode control}
In the critical region $|\tau|\le R_\beta$, including the case $|\beta|=1$ and $\tau=0$, we use the symmetric wave energy $\mathcal{E}_{\mathrm{sym}}(t)$ directly, without asymptotic diagonalization (see \eqref{eq:H-energy}).

Before stating the global result, we record precisely how these two energies
propagate and match. The following lemma bridges the far-field analysis and the
critical process.
\begin{lemma}\label{lem:critical-matching}
Define the symmetric wave energy
\begin{equation}\label{eq:H-energy}
 \mathcal{E}_{\mathrm{sym}}(t)=\frac1{|k|}
 \left(|\pa_t\boldsymbol{W}|^2
 +\boldsymbol{W}^*\mathcal{A}_\beta\boldsymbol{W}\right).
\end{equation}
If a time interval $[t_1,t_2]$ is contained in
$\{|\tau|\le R_\beta\}$, then
\begin{equation}\label{eq:critical-comparison}
 \mathcal{E}_{\mathrm{sym}}(t_2)\sim_\beta \mathcal{E}_{\mathrm{sym}}(t_1).
\end{equation}
At either interface $\tau=R_\beta$ or $\tau=-R_\beta$,
\begin{equation*}
 \mathcal{E}_{\mathrm{sym}}(t)\sim_\beta \mathcal{J}_{tot}(t).
\end{equation*}
The constants depend on $\beta$ and the fixed choice of $R_\beta$, but not on
$k$ or $\eta$.
\end{lemma}

\begin{proof}
	Differentiating \eqref{eq:H-energy}, and using
	$\partial_t^2\boldsymbol W=-\mathcal{A}_\beta\boldsymbol{W}$ together with the symmetry
	of $\mathcal{A}_\beta$, we find that all terms involving $\partial_t\boldsymbol W$ cancel:
\begin{align*}
 \pa_t\mathcal{E}_{\mathrm{sym}}(t)
 &=\frac1{|k|}\left(
 2\operatorname{Re}(\partial_t^2\boldsymbol W\cdot\overline{\partial_t\boldsymbol W})
 +2\operatorname{Re}(\mathcal{A}_\beta\boldsymbol{W}\cdot
       \overline{\partial_t\boldsymbol W})
 +\boldsymbol{W}^*(\pa_t\mathcal{A}_\beta)\boldsymbol{W}\right)\\
 &=\frac1{|k|}
 \boldsymbol{W}^*(\pa_t\mathcal{A}_\beta)\boldsymbol{W}.
\end{align*}
Since $\mathcal{A}_\beta=k^2\mathcal{M}_\beta(\tau)$ and $|\tau|\le R_\beta$,
\begin{align*}
 \|\pa_t\mathcal{A}_\beta\|
 =k^2\|\pa_\tau \mathcal{M}_\beta(\tau)\|
 \le C_\beta k^2.
\end{align*}
Hence, combining this with  \eqref{eq:A-coercivity}, we obtain
\begin{align*}
 |\pa_t \mathcal{E}_{\mathrm{sym}}(t)|
 \le \frac{C_\beta k^2}{|k|}|\boldsymbol{W}|^2
 \le C_\beta \mathcal{E}_{\mathrm{sym}}(t).
\end{align*}
Since $\tau_t=-1$, every trajectory spends at most $2R_\beta$ units of time in the critical strip; therefore, Gronwall's inequality applied in $ [t_1,t_2] \subset \{|\tau|\le R_\beta\}$ yields \eqref{eq:critical-comparison}.

We next compare $\mathcal{E}_{\mathrm{sym}}$ and $\mathcal{J}_{tot}$ at an interface. At such an interface, $|\tau|=R_\beta$ is fixed, so
\begin{align*}
\omega_s\sim_\beta |k|,\qquad
\omega_f\sim_\beta |k|,
\end{align*}
and Lemma~\ref{lem:adiabatic} yields
\begin{align*}
 \mathcal{J}_{tot}\sim_\beta I_s+I_f
 \sim_\beta \frac{|\pa_t\boldsymbol y|^2}{|k|}
             +|k||\boldsymbol y|^2.
\end{align*}
Furthermore
$\boldsymbol{W}=\mathcal{R}\boldsymbol y$ and
$\partial_t\boldsymbol W=\mathcal{R}(\partial_t\boldsymbol y+\mathcal{C}\boldsymbol y)$, where
$\mathcal{C}=\mathcal{R}^{\top}\partial_t \mathcal{R}$ is uniformly bounded at the fixed interfaces.
Since $|k|\ge1$, we have $|\mathcal{C}\boldsymbol y|^2/|k|\le C_\beta |k||\boldsymbol y|^2$.  It follows that
$$|\partial_t\boldsymbol W|^2 = |\partial_t\boldsymbol y+\mathcal{C}\boldsymbol y|^2
 \le2|\partial_t\boldsymbol y|^2+2|\mathcal{C}\boldsymbol y|^2 \le C_\beta \left(|\partial_t\boldsymbol y|^2 + |k|^2 |\boldsymbol y|^2 \right)\rev{.}$$
Combining this with $ \boldsymbol{W}^*\mathcal{A}_\beta\boldsymbol{W} \le C_\beta |k|^2 |\boldsymbol{W}|^2 = C_\beta |k|^2 |\boldsymbol y|^2$, we obtain $ \mathcal{E}_{\mathrm{sym}} \lesssim_\beta \mathcal{J}_{tot}$.

On the other hand, since $ \boldsymbol{W}^*\mathcal{A}_\beta\boldsymbol{W} \ge c_\beta |k|^2 |\boldsymbol{W}|^2 = c_\beta |k|^2 |\boldsymbol y|^2$ and $|\partial_t\boldsymbol y|^2
\le2|\partial_t\boldsymbol y+\mathcal{C}\boldsymbol y|^2+2|\mathcal{C}\boldsymbol y|^2 \le C_\beta \left(|\partial_t\boldsymbol W|^2+ \boldsymbol{W}^*\mathcal{A}_\beta\boldsymbol{W} \right)$,  we conclude that
\begin{align*}
 \mathcal{E}_{\mathrm{sym}}(t)\sim_\beta
 \frac{|\pa_t\boldsymbol y|^2}{|k|}+|k||\boldsymbol y|^2
 \sim_\beta \mathcal{J}_{tot}(t).
\end{align*}
This proves the lemma.
\end{proof}

There is one more comparison that will be used when the initial
point already lies in the exterior region  $ |\tau| \ge R_\beta$, by \eqref{eq:frequency-size}, $ \partial_t\boldsymbol y=\mathcal{R}^{\top}\partial_t\boldsymbol W-\mathcal{C}\boldsymbol y$ and $|\mathcal{C}|\lesssim_\beta\la\tau\ra^{-2}$, we have
\begin{align}\label{eq:initial-exterior-comparison}
	\mathcal{J}_{tot}(t) &\sim \frac{|\partial_ty_s|^2}{\omega_s}+\omega_s |y_s|^2 + \frac{|\partial_ty_f|^2}{\omega_f}+\omega_f |y_f|^2\nonumber\\
	&\lesssim_\beta     \frac{| \partial_t\boldsymbol y|^2 }{|k|} + \frac{1 }{|k|}\left(  |k|^2 \lambda_s |y_s|^2 + |k|^2 \lambda_f |y_f|^2 \right)\nonumber\\
	&= \frac{|\partial_t\boldsymbol y|^2 }{|k|} + \frac{1 }{|k|} \boldsymbol{W}^*\mathcal{A}_\beta\boldsymbol{W}\nonumber\\
	&\le \frac{C_\beta}{|k|} \left( |\partial_t\boldsymbol W|^2 + \boldsymbol{W}^*\mathcal{A}_\beta\boldsymbol{W} \right) \sim_\beta \mathcal{E}_{\mathrm{sym}}(t)
\end{align}
In the last inequality,  we have used \eqref{eq:A-coercivity}.

The proof of the global estimate is now a finite concatenation of the three
steps just established: exterior propagation, interface matching, and critical
propagation.  Since $\tau(t)={\eta}/{k}-t$ is strictly decreasing, the direction of
travel is always
\begin{align*}
 E_+:=\{\tau>R_\beta\}
 \quad\longrightarrow\quad
 E_{crit}:=\{|\tau|\le R_\beta\}
 \quad\longrightarrow\quad
 E_-:=\{\tau<-R_\beta\}.
\end{align*}
The proof below treats the six possible configurations of the initial and final points among these three regions. For convenience, we define
\begin{align*}
\mathcal E_{k,\eta}^2=|N_{\rm in}|^2+|\boldsymbol{V}_{\rm in}|^2+|\boldsymbol{H}_{\rm in}|^2.
\end{align*}

\begin{figure}[t]
    \centering
    \begin{tikzpicture}[
        x=1.65cm,
        y=1.30cm,
        >=Latex,
        every node/.style={
            font=\footnotesize
        },
        state/.style={
            draw,
            rounded corners=2pt,
            minimum width=1.55cm,
            minimum height=0.72cm,
            align=center,
            inner sep=3pt
        },
        ext/.style={
            state,
            fill=blue!8
        },
        crit/.style={
            state,
            fill=green!10
        },
        intf/.style={
            state,
            fill=orange!14,
            minimum width=1.60cm
        },
        arr/.style={
            ->,
            semithick,
            shorten <=2pt,
            shorten >=2pt
        },
        case/.style={
            anchor=east,
            font=\small
        },
        edge label/.style={
            midway,
            above=2pt,
            fill=white,
            inner sep=1.5pt,
            font=\scriptsize,
            align=center
        }
    ]

    \node[case] at (-0.65,0) {(I)};
    \node[ext] (I1) at (0.55,0)
        {$E_+(0)$\\[-1mm]$\tau_0>R_\beta$};
    \node[ext] (I2) at (3.65,0)
        {$E_+(t)$\\[-1mm]$\tau(t)>R_\beta$};

    \draw[arr] (I1) -- node[edge label] {Ext} (I2);

    \node[case] at (-0.65,-1.35) {(II)};
    \node[ext] (II1) at (0.55,-1.35)
        {$E_+(0)$};
    \node[intf] (II2) at (2.25,-1.35)
        {$\Gamma_+$\\[-1mm]$\tau=R_\beta$};
    \node[crit] (II3) at (4.35,-1.35)
        {$E_{\mathrm{crit}}(t)$};

    \draw[arr] (II1) -- node[edge label] {Ext} (II2);
    \draw[arr] (II2) -- node[edge label, text width=1.15cm]
        {Match/\\Crit} (II3);

    \node[case] at (-0.65,-2.70) {(III)};
    \node[ext] (III1) at (0.35,-2.70)
        {$E_+(0)$};
    \node[intf] (III2) at (2.05,-2.70)
        {$\Gamma_+$};
    \node[crit] (III3) at (3.75,-2.70)
        {$E_{\mathrm{crit}}(t)$};
    \node[intf] (III4) at (5.45,-2.70)
        {$\Gamma_-$};
    \node[ext] (III5) at (7.15,-2.70)
        {$E_-(t)$};

    \draw[arr] (III1) -- node[edge label] {Ext} (III2);
    \draw[arr] (III2) -- node[edge label] {Match} (III3);
    \draw[arr] (III3) -- node[edge label] {Crit} (III4);
    \draw[arr] (III4) -- node[edge label, text width=1.15cm]
        {Match/\\Ext} (III5);

    \node[case] at (-0.65,-4.05) {(IV)};
    \node[crit] (IV1) at (0.55,-4.05)
        {$E_{\mathrm{crit}}(0)$};
    \node[crit] (IV2) at (3.65,-4.05)
        {$E_{\mathrm{crit}}(t)$};

    \draw[arr] (IV1) -- node[edge label] {Crit} (IV2);

    \node[case] at (-0.65,-5.40) {(V)};
    \node[crit] (V1) at (0.55,-5.40)
        {$E_{\mathrm{crit}}(0)$};
    \node[intf] (V2) at (2.45,-5.40)
        {$\Gamma_-$\\[-1mm]$\tau=-R_\beta$};
    \node[ext] (V3) at (4.55,-5.40)
        {$E_-(t)$};

    \draw[arr] (V1) -- node[edge label] {Crit} (V2);
    \draw[arr] (V2) -- node[edge label, text width=1.15cm]
        {Match/\\Ext} (V3);

    \node[case] at (-0.65,-6.75) {(VI)};
    \node[ext] (VI1) at (0.55,-6.75)
        {$E_-(0)$\\[-1mm]$\tau_0<-R_\beta$};
    \node[ext] (VI2) at (3.65,-6.75)
        {$E_-(t)$};

    \draw[arr] (VI1) -- node[edge label] {Ext} (VI2);

    \end{tikzpicture}

    \caption{The six possible paths on the time interval $[0,t]$.
    Here
    \[
        E_+=\{\tau>R_\beta\},\qquad
        E_{\mathrm{crit}}=\{|\tau|\le R_\beta\},\qquad
        E_-=\{\tau<-R_\beta\},
    \] 
    and $\Gamma_\pm$ denote the interfaces $\tau=\pm R_\beta$.
    The labels ``Ext'', ``Match'', and ``Crit'' refer, respectively,
    to Proposition~\ref{prop:exterior}, the interface comparison in
    Lemma~\ref{lem:critical-matching}, and the critical-region comparison
    in the same lemma. Since $\partial_t\tau=-1$, no reverse transition
    can occur.}
    \label{fig:path-diagram}
\end{figure}

\begin{proposition}\label{prop:global-action}
For every $k\neq0$, $\eta\in\R$, and $t\ge0$, when
$|\tau(t)|\ge R_\beta$,
\begin{equation}\label{eq:global-action}
 I_s(t)+I_f(t)
 \le \frac{C_\beta}{|k|}
\mathcal E_{k,\eta}^2.
\end{equation}
If $|\tau(t)|\le R_\beta$, then
\begin{equation}\label{eq:global-critical}
 \mathcal{E}_{\mathrm{sym}}(t)
 \le \frac{C_\beta}{|k|}
 \mathcal E_{k,\eta}^2.
\end{equation}
\end{proposition}

\begin{proof}
By \eqref{eq:initial-energy},
\begin{equation}\label{eq:H0-bound}
 \mathcal{E}_{\mathrm{sym}}(0)\le \frac{C_\beta}{|k|}\mathcal E_{k,\eta}^2.
\end{equation}
If the initial point is exterior, then
\eqref{eq:initial-exterior-comparison} and Lemma~\ref{lem:adiabatic} also give
\begin{equation}\label{eq:A0-bound}
\mathcal{J}_{tot}(0)\le \frac{C_\beta}{|k|}\mathcal E_{k,\eta}^2.
\end{equation}
We now consider these six configurations in turn.

\medskip
\noindent\emph{Case (I): $\tau(0)>R_\beta$ and $\tau(t)>R_\beta$.}
The whole interval is contained in the right exterior region.  Proposition
\ref{prop:exterior} gives
\begin{align*}
 \mathcal{J}_{tot}(t)\le C_\beta \mathcal{J}_{tot}(0)
 \le \frac{C_\beta}{|k|}\mathcal E_{k,\eta}^2.
\end{align*}
Since $I_s+I_f\sim \mathcal{J}_{tot}$, this proves \eqref{eq:global-action}.

\medskip
\noindent\emph{Case (II): $\tau(0)>R_\beta$ and
$|\tau(t)|\le R_\beta$.}
Let $t_+$ be the unique time such that $\tau(t_+)=R_\beta$.
Exterior propagation on $[0,t_+]$ gives
\begin{align*}
 \mathcal{J}_{tot}(t_+)\le C_\beta \mathcal{J}_{tot}(0).
\end{align*}
At $t_+$, Lemma~\ref{lem:critical-matching} yields
$\mathcal{E}_{\mathrm{sym}}(t_+)\le C_\beta \mathcal{J}_{tot}(t_+)$.  Propagating $\mathcal{E}_{\mathrm{sym}}$ from $t_+$ to $t$ inside
the critical strip gives
\begin{align*}
 \mathcal{E}_{\mathrm{sym}}(t)\le C_\beta \mathcal{E}_{\mathrm{sym}}(t_+)
 \le C_\beta \mathcal{J}_{tot}(0)
 \le \frac{C_\beta}{|k|}\mathcal E_{k,\eta}^2,
\end{align*}
which is \eqref{eq:global-critical}.

\medskip
\noindent\emph{Case (III): $\tau(0)>R_\beta$ and
$\tau(t)<-R_\beta$.}
There are unique times $t_+<t_-$ with
$\tau(t_+)=R_\beta$ and $\tau(t_-)=-R_\beta$.  We concatenate the four
comparisons:
\begin{align*}
 \mathcal{J}_{tot} (t_+)
 \le C_\beta \mathcal{J}_{tot}(0),
 \qquad
 \mathcal{E}_{\mathrm{sym}}(t_+)\le C_\beta \mathcal{J}_{tot}(t_+),
\end{align*}
\begin{align*}
 \mathcal{E}_{\mathrm{sym}}(t_-)\le C_\beta \mathcal{E}_{\mathrm{sym}}(t_+),
 \qquad
 \mathcal{J}_{tot}(t_-)\le C_\beta \mathcal{E}_{\mathrm{sym}}(t_-).
\end{align*}
A second application of Proposition~\ref{prop:exterior} on $[t_-,t]$ gives
\begin{align*}
  \mathcal{J}_{tot}(t)
 \le C_\beta \mathcal{J}_{tot}(t_-)
 \le C_\beta \mathcal{J}_{tot}(0)
 \le \frac{C_\beta}{|k|}\mathcal E_{k,\eta}^2.
\end{align*}
Thus \eqref{eq:global-action} holds after the trajectory has crossed the whole
critical strip.

\medskip
\noindent\emph{Case (IV): $|\tau(0)|\le R_\beta$ and
$|\tau(t)|\le R_\beta$.}
No interface is crossed.  Lemma~\ref{lem:critical-matching} and
\eqref{eq:H0-bound} give directly
\begin{align*}
 \mathcal{E}_{\mathrm{sym}}(t)\le C_\beta \mathcal{E}_{\mathrm{sym}}(0)
 \le \frac{C_\beta}{|k|}\mathcal E_{k,\eta}^2.
\end{align*}

\medskip
\noindent\emph{Case (V): $|\tau(0)|\le R_\beta$ and
$\tau(t)<-R_\beta$.}
Let $t_-$ be the unique exit time with $\tau(t_-)=-R_\beta$.  First
\begin{align*}
 \mathcal{E}_{\mathrm{sym}}(t_-)\le C_\beta \mathcal{E}_{\mathrm{sym}}(0).
\end{align*}
Matching at $t_-$ gives
$ \mathcal{J}_{tot}(t_-)\le C_\beta \mathcal{E}_{\mathrm{sym}}(t_-)$, and exterior propagation from $t_-$ to
$t$ yields
\begin{align*}
 \mathcal{J}_{tot}(t)
 \le C_\beta \mathcal{E}_{\mathrm{sym}}(0)
 \le \frac{C_\beta}{|k|}\mathcal E_{k,\eta}^2.
\end{align*}

\medskip
\noindent\emph{Case (VI): $\tau(0)<-R_\beta$.}
Since $\tau$ is decreasing, the trajectory stays in the left exterior region
for every later time.  Proposition~\ref{prop:exterior} and
\eqref{eq:A0-bound} give the desired  bound .

These six cases exhaust all possibilities for $t\ge0$.  The constants remain
uniform because each trajectory crosses $\Gamma_+$ and $\Gamma_-$ at most once
and the critical residence time is at most $2R_\beta$.  This proves both
\eqref{eq:global-action} and \eqref{eq:global-critical}.
\end{proof}

\begin{corollary}\label{cor:y}
	For every $k\neq0$, $\eta\in\R$, and $t\ge0$, when
	$|\tau(t)|\ge R_\beta$,
	\begin{equation*}
	\begin{aligned}
	|\pa_ty_s|&\le C_\beta\mathcal E_{k,\eta},
	&|y_s|&\le C_\beta|k|^{-1}\mathcal E_{k,\eta},\\
	|\pa_ty_f|&\le C_\beta\la\tau\ra^{1/2}\mathcal E_{k,\eta},
	&|y_f|&\le C_\beta|k|^{-1}\la\tau\ra^{-1/2}
	\mathcal E_{k,\eta}.
	\end{aligned}
	\end{equation*}
	\begin{proof}
		In the exterior region $|\tau(t)|\ge R_\beta$, Proposition~\ref{prop:global-action} and
		$J_j\sim I_j$ give $I_s+I_f\le C_\beta|k|^{-1}\mathcal E_{k,\eta}^2$.
		For the slow branch,
		\begin{align*}
		\frac{|\pa_ty_s|^2}{\omega_s}
		+\omega_s|y_s|^2
		\le \frac{C_\beta}{|k|}\mathcal E_{k,\eta}^2,
		\qquad \omega_s\sim_\beta|k|,
		\end{align*}
		which gives
		$|\pa_ty_s|\le C_\beta\mathcal E_{k,\eta}$ and
		$|y_s|\le C_\beta|k|^{-1}\mathcal E_{k,\eta}$.  For the fast branch,
		$\omega_f\sim_\beta|k|\la\tau\ra$, so the same calculation gives
		$|\pa_ty_f|\le C_\beta\la\tau\ra^{1/2}\mathcal E_{k,\eta}$ and
		$|y_f|\le C_\beta|k|^{-1}\la\tau\ra^{-1/2}\mathcal E_{k,\eta}$.
		Thus we complete the proof.
	\end{proof}
\end{corollary}

\begin{lemma}\label{lem:zeta}
	For every $k\neq0$, $\eta\in\R$, and $t\ge0$, we have
	\begin{equation}\label{eq:zeta-mode}
	\begin{aligned}
	|{W}^1(t)|&\le C_\beta|k|^{-1}\mathcal E_{k,\eta},&
	|{W}^2(t)|&\le C_\beta|k|^{-1}\la\tau(t)\ra^{-1/2}
	\mathcal E_{k,\eta},\\
	|\pa_t{W}^1(t)|&\le C_\beta\mathcal E_{k,\eta},&
	|\pa_t{W}^2(t)|&\le C_\beta\la\tau(t)\ra^{1/2}
	\mathcal E_{k,\eta}.
	\end{aligned}
	\end{equation}
	\begin{proof}
		\noindent\emph{Case 1: $ |\tau| \le R_\beta$.} By \eqref{eq:global-critical} in Proposition \ref{prop:global-action} and $ \langle \tau \rangle \sim_\beta 1$ directly, we have
		\begin{align*}
			|\partial_t \boldsymbol{W}| + |k| |\boldsymbol{W}| \le C_\beta  \mathcal E_{k,\eta}.
		\end{align*}
		This implies \eqref{eq:zeta-mode}.
		
		\medskip
		\noindent\emph{Case 2: $ |\tau| \ge R_\beta$.}
		Combining Lemma \ref{lem:rotation} and Corollary \ref{cor:y} gives the estimates of $ {W}^1$ and ${W}^2$.
		Next, we note that
		\begin{align*}
			\pa_t{W}^1
			&=e_s^1(\pa_ty_s-\partial_t \theta y_f)
			+e_f^1(\pa_ty_f+\partial_t \theta y_s),\\
			\pa_t{W}^2&
			=e_s^2(\pa_ty_s-\partial_t \theta y_f)
			+e_f^2(\pa_ty_f+\partial_t \theta y_s).
		\end{align*}
		Applying Lemma \ref{lem:rotation} and Corollary \ref{cor:y}, we obtain
		\begin{align*}
			|\pa_t{W}^1(t)| &\le C_\beta \left( |\partial_t y_s| + \langle \tau \rangle^{-2} |y_f|\right) + C_\beta \langle \tau \rangle^{-1} \left( |\partial_t y_f| + \langle \tau \rangle^{-2} |y_s|\right) \le C_\beta\mathcal E_{k,\eta},\\
			|\pa_t{W}^2(t)| &\le C_\beta \langle \tau \rangle^{-1} \left( |\partial_t y_s| + \langle \tau \rangle^{-2} |y_f|\right) + C_\beta \left( |\partial_t y_f| + \langle \tau \rangle^{-2} |y_s| \right) \le C_\beta\la\tau(t)\ra^{1/2}
			\mathcal E_{k,\eta}.
		\end{align*}
		Combining two cases above, we complete the proof.
	\end{proof}
\end{lemma}

\subsection{Completion of the proof of Theorem~\ref{dingli1}}\label{subsec_complete}
Having established uniform control on the auxiliary wave variables in the preceding proposition, we now recover the estimates for the original physical perturbations.

Combining \eqref{eq:reconstruction} with Lemma~\ref{lem:zeta}, we obtain the mode-by-mode bounds
\begin{equation}\label{eq:physical-mode}
\begin{aligned}
 |V^1|\le& C_\beta\mathcal E_{k,\eta},&
 &|V^2|\le C_\beta\la\tau\ra^{1/2}\mathcal E_{k,\eta},\quad
 |H^2|\le C_\beta\la\tau\ra^{-1/2}\mathcal E_{k,\eta},\\
 |H^1|+|N|\le& C_\beta\la\tau\ra^{1/2}\mathcal E_{k,\eta},&
 &\left|N-\frac1\beta H^1\right|
 =|k{W}^1|
 \le C_\beta\mathcal E_{k,\eta}.
\end{aligned}
\end{equation}
To isolate the velocity components that experience inviscid damping, we consider the Fourier symbols
\begin{align*}
D = \ii kV^1+\ii qV^2,\qquad \Omega = \ii kV^2-\ii qV^1,
\end{align*}
which correspond to the sheared divergence $\operatorname{div}_L \boldsymbol{V}$ and vorticity $\operatorname{curl}_L \boldsymbol{V}$, respectively. It follows from \eqref{eq:physical-mode} that
\begin{align*}
 |D|
 \le |k||V^1|+|q||V^2|
 \le C_\beta|k|\la\tau\ra^{3/2}\mathcal E_{k,\eta},
\end{align*}
and
\begin{align*}
 |\Omega|
 \le |k||V^2|+|q||V^1|
 \le C_\beta|k|\la\tau\ra\mathcal E_{k,\eta}.
\end{align*}
By the Hodge decomposition in Fourier space, the irrotational and solenoidal parts of $\boldsymbol{V}$ are given by
\begin{equation}\label{eq:helmholtz-symbol}
 \widehat{\mathbb{Q}\boldsymbol{V}}
 =-\frac{\ii(k,q)^{\top}}{k^2+q^2}D,
 \qquad
 \widehat{\mathbb{P}\boldsymbol{V}}
 =-\frac{\ii(-q,k)^{\top}}{k^2+q^2}\Omega.
\end{equation}
Exploiting the time decay provided by the elliptic symbol $p = k^2+q^2 = k^2(1+\tau^2)$ in the denominator of \eqref{eq:helmholtz-symbol}, we deduce the modewise damping estimates
\begin{align*}
 |(\mathbb{Q}\boldsymbol{V})^1|
 \le \frac{|k|}{p}|D|
 \le C_\beta\frac{\la\tau\ra^{3/2}}{1+\tau^2}
      \mathcal E_{k,\eta}
 \le C_\beta\la\tau\ra^{-1/2}\mathcal E_{k,\eta},
\end{align*}
and
\begin{align*}
 |(\mathbb{P}\boldsymbol{V})^2|
 \le \frac{|k|}{p}|\Omega|
 \le C_\beta\la\tau\ra^{-1}\mathcal E_{k,\eta}.
\end{align*}
Estimating the remaining two components $(\mathbb{Q}\boldsymbol{V})^2$ and $(\mathbb{P}\boldsymbol{V})^1$ in an analogous manner, we arrive at
\begin{equation}\label{eq:helmholtz-mode}
\begin{aligned}
 |(\mathbb{Q}\boldsymbol{V})^1|&\le C_\beta\la\tau\ra^{-1/2}\mathcal E_{k,\eta},&
 |(\mathbb{Q}\boldsymbol{V})^2|&\le C_\beta\la\tau\ra^{1/2}\mathcal E_{k,\eta},\\
 |(\mathbb{P}\boldsymbol{V})^1|&\le C_\beta\mathcal E_{k,\eta},&
 |(\mathbb{P}\boldsymbol{V})^2|&\le C_\beta\la\tau\ra^{-1}\mathcal E_{k,\eta}.
\end{aligned}
\end{equation}
These inequalities provide the mode-by-mode characterization of anisotropic inviscid damping.

Finally, we invoke the elementary inequalities
\begin{equation}\label{eq:mixing-weight}
 \la\tau(t)\ra^{1/2}
 \le C\la t\ra^{1/2}\la{\eta}/{k}\ra^{1/2}, \qquad \la\tau(t)\ra^{-1/2}
 \le C\la t\ra^{-1/2}\la{\eta}/{k}\ra^{1/2},\qquad \la\tau(t)\ra^{-1}
 \le C\la t\ra^{-1}\la{\eta}/{k}\ra.
\end{equation}
For $k\neq0$, combining the first bound in \eqref{eq:helmholtz-mode} with \eqref{eq:mixing-weight} gives
\begin{align*}
 |\widehat{(\mathbb{Q}\boldsymbol{V})^1}(t,k,\eta)|
 \le C_\beta\la t\ra^{-1/2}\la k,\eta\ra^{1/2}
      \mathcal E_{k,\eta}.
\end{align*}
Squaring this inequality, summing over $k\neq0$, and integrating in $\eta\in\mathbb{R}$ via Plancherel's theorem yield
\begin{align*}
 \|(\mathbb{Q}\boldsymbol{v})^1_{\neq}(t)\|_{L^2}
 \le C_\beta\la t\ra^{-1/2}
      \|\mathcal U_{{\rm in},\neq}\|_{H^{1/2}}.
\end{align*}
The remaining estimates in \eqref{eq:main-half}--\eqref{eq:main-growth} follow by the same argument from \eqref{eq:physical-mode}, \eqref{eq:helmholtz-mode}, and \eqref{eq:mixing-weight}. This completes the proof of Theorem~\ref{dingli1}. \hfill $\square$

\smallskip
\section{Proof of Theorem~\ref{dingli2}: Viscous and resistive two-dimensional compressible MHD}
\label{sec:2d}

In this section, we prove Theorem~\ref{dingli2}.
Introducing the sheared divergence, vorticity, and current density
\begin{align*}
D=&\operatorname{div}_L \boldsymbol{V}=\partial_X V^1+\partial_Y^L V^2,\nn\\
\Omega=&\nabla_L^\perp\cdot \boldsymbol{V}=\partial_X V^2-\partial_Y^L V^1,\nn\\
J=&\nabla_L^\perp\cdot \boldsymbol{H}=\partial_X H^2-\partial_Y^L H^1,
\end{align*}
we can rewrite the linearized system \eqref{2dfull}  in terms of $(N,D,\Omega,J)$ as
\begin{align}\label{eq:linear-system-physical}
\begin{cases}
\partial_t N+D=0,\\[1mm]
\partial_t D+2\partial_X V^2+\Delta_L N-2\nu\Delta_L D-\beta\partial_Y^L J=0,\\[1mm]
\partial_t \Omega-D-\nu\Delta_L\Omega-\beta\partial_X J=0,\\[1mm]
\partial_t J-2\partial_X H^1-\nu\Delta_L J-\beta\partial_X\Omega-\beta\partial_Y^L D=0.
\end{cases}
\end{align}

Taking the Fourier transform in $(X,Y)$ with dual variables $(k,\eta)\in\mathbb{Z}\times\mathbb{R}$ and omitting hats as in Section~\ref{sec:2i}, we recall that $q(t)=\eta-kt$ and $p(t)=k^2+q(t)^2$ satisfy $\partial_t p=-2kq$, and that $(\boldsymbol{V},\boldsymbol{H})$ are recovered for $p>0$ via
\begin{align*}
V^1=-\frac{\ii k}{p}D+\frac{\ii q}{p}\Omega,\qquad
V^2=-\frac{\ii q}{p}D-\frac{\ii k}{p}\Omega,\qquad
H^1=\frac{\ii q}{p}J,\qquad
H^2=-\frac{\ii k}{p}J.
\end{align*}
Substituting these relations into the Fourier transform of \eqref{eq:linear-system-physical} yields the modewise ODE system
\begin{align}\label{eq:linear-system-fourier}
\begin{cases}
\partial_t N + D = 0, \\[2mm]
\partial_t D
- \frac{\partial_t p}{p}D
+ \frac{2k^2}{p}\Omega
- pN
+ 2\nu p D
- \ii\beta q J = 0, \\[2mm]
\partial_t\Omega - D + \nu p\Omega - \ii\beta k J = 0, \\[2mm]
\partial_t J
- \frac{\partial_t p}{p}J
- \ii\beta(qD + k\Omega)
+ \nu p J = 0.
\end{cases}
\end{align}

In the remainder of this section, we treat the nonzero streamwise modes ($k\neq0$) and the zero streamwise mode ($k=0$) separately. For $k\neq0$, the diffusive damping $-\nu p=-\nu k^2(1+\tau^2)$ in \eqref{eq:linear-system-fourier} degenerates to $O(\nu k^2)$ inside the resonant critical strip $|\tau|\lesssim \nu^{-1/3}$, while the shear-induced non-normal couplings of order $k^2/p$ and ${|\partial_t p|}/{p}$ can trigger transient algebraic growth near $\tau=0$. To bridge the enhanced dissipation rate $O(\nu^{1/3})$ across this critical strip and absorb the non-integrable or transient error terms in the energy estimates, we first construct a family of time-dependent Fourier multipliers.

\subsection{Time-dependent Fourier multipliers}\label{subsec:2d-multipliers}

For the nonzero streamwise modes ($k\neq0$), recalling $\tau={\eta}/{k}-t$, we first introduce the multipliers $m_1$ and $m_2$ to capture the enhanced dissipation and  the inviscid  damping effects:
\begin{align*}
m_1(t,k,\eta)
=
\exp\left(
2\arctan\bigl(-\nu^{{1}/{3}}\tau\bigr)+\pi
\right),
\qquad
m_2(t,k,\eta)
=
\exp\left(
\frac94\left(\arctan(-\tau)+\frac\pi2\right)
\right).
\end{align*}
Since $\partial_t\tau=-1$ and $p=k^2(1+\tau^2)$, their  time derivatives are given by
\begin{align*}
\theta_1:=\frac{\partial_tm_1}{m_1}
=
\frac{2\nu^{{1}/{3}}}{1+\nu^{{2}/{3}}\tau^2},
\qquad
\theta_2:=\frac{\partial_tm_2}{m_2}
=
\frac{9k^2}{4p}.
\end{align*}

Next, to  absorb ${\partial_t p}/{p}$ and the residual magnetic coupling inside the diffusive threshold $|\tau|\lesssim\nu^{-1/3}$, we set
\begin{align*}
H_\beta=8(1+\beta^2)(129+64|\beta|),
\end{align*}
and fix a smooth even cutoff function $\chi\in C^\infty(\mathbb R)$ satisfying $0\leq\chi\leq1$,
\begin{align*}
\chi(z)=1
\quad\text{for }|z|\leq H_\beta/2,
\qquad
\chi(z)=0
\quad\text{for }|z|\geq H_\beta.
\end{align*}
Define the  function
\begin{align}\label{eq:Lambda-def}
\Lambda_\beta(z)
=
\frac{
\max\left\{
2|z|,\;
-z+\sqrt{(1+\beta^2)z^2+\beta^2}
\right\}
}{2(1+z^2)}.
\end{align}
Using $\partial_t p=-2kq=-2k^2\tau$ and $p=k^2(1+\tau^2)$, we can express $\Lambda_\beta(\tau)$ in terms of ${\partial_t p}/{p}$ and ${|k|}/{\sqrt{p}}$ as
\begin{align*}
\Lambda_\beta(\tau)
=
\max\Bigg\{
\left|\frac{\partial_t p}{2p}\right|,\quad
\frac{\partial_t p}{4p}+
\sqrt{\frac{(\partial_t p)^2}{16p^2}+\frac{\beta^2k^2}{4p}}\
\Bigg\}.
\end{align*}
We then define the third  multiplier
\begin{align}\label{eq:ma-def}
m_3(t,k,\eta)
=
\exp\left[
\frac1{1-\nu^{{1}/{3}}\delta_\beta}
\int_{\tau}^{\infty}
\chi(\nu^{{1}/{3}}z)
\left(
\Lambda_\beta(z)
+\frac{\nu|z|}{1+z^2}
\right)\dd z
\right],
\end{align}
where  $\delta_\beta=1/[64(1+\beta^2)]$ is fixed in Theorem~\ref{dingli2}. Since $\Lambda_\beta$ is continuous and $\partial_t\tau=-1$, differentiating \eqref{eq:ma-def} with respect to $t$ yields
\begin{align}\label{eq:theta-a}
\theta_3:=\frac{\partial_tm_3}{m_3}
=
\frac{\chi(\nu^{{1}/{3}}\tau)}{1-\nu^{{1}/{3}}\delta_\beta}
\left(
\Lambda_\beta(\tau)+\frac{\nu}{2}\frac{|\partial_t p|}{p}
\right).
\end{align}

Finally, we define the total multiplier $M$ and its logarithmic derivative $\Theta$ by
\begin{align*}
M=(m_1m_2m_3)^{-1},
\qquad
\Theta=\theta_1+\theta_2+\theta_3,
\end{align*}
so that
\begin{align*}
\frac{\partial_tM}{M}=-\Theta.
\end{align*}
For the zero streamwise mode ($k=0$), we simply set $m_1=m_2=m_3=M=1$.

The following lemma summarizes the pointwise bounds for the multipliers $m_1,m_2,m_3$ and shows how $\theta_1$ combines with the viscous damping rate $\nu p$ to yield the enhanced dissipation scale $\nu^{1/3}$.

\begin{lemma}\label{le_m1}
For every $k\neq0$ and $\nu\in(0,1]$, the multipliers satisfy
\begin{align*}
1\leq m_1\leq e^{2\pi},
\qquad
1\leq m_2\leq e^{{9\pi}/{4}},
\qquad
1\leq m_3\leq C_\beta\nu^{-\Gamma_\beta},
\end{align*}
where $\Gamma_\beta$ is the exponent defined in Theorem~\ref{dingli2}. Consequently,
\begin{align*}
1\leq M^{-1}\leq C_\beta\nu^{-\Gamma_\beta}.
\end{align*}
Moreover,
\begin{align*}
\theta_1+\nu p\geq\nu^{{1}/{3}}.
\end{align*}
\end{lemma}

\begin{proof}
The bounds for $m_1$ and $m_2$ follow  from their definitions and the fact that $\arctan(\cdot)\in(-\pi/2,\pi/2)$. Since $|k|\geq1$ and $p=k^2(1+\tau^2)\geq 1+\tau^2$, we have
\begin{align*}
\theta_1+\nu p
\geq
\nu^{{1}/{3}}
\left(
\frac{2}{1+\nu^{{2}/{3}}\tau^2}
+\nu^{{2}/{3}}\tau^2
\right)
\geq\nu^{{1}/{3}},
\end{align*}
where the last inequality follows from the elementary bound $\frac{2}{1+x}+x\geq1$ for all $x\geq0$.

To estimate $m_3$, we examine the asymptotic behavior of $\Lambda_\beta(z)$ as $|z|\to\infty$. From \eqref{eq:Lambda-def}, we have
\begin{align*}
\Lambda_\beta(z)
=
\frac{1+\sqrt{1+\beta^2}}{2|z|}
+O_\beta(|z|^{-3})
\qquad\text{as } z\to-\infty,
\end{align*}
and
\begin{align*}
\Lambda_\beta(z)
=
\frac1{z}
\max\left\{
1,\frac{\sqrt{1+\beta^2}-1}{2}
\right\}
+O_\beta(z^{-3})
\qquad\text{as } z\to+\infty.
\end{align*}
Note that these expansions remain valid even when the two arguments of the maximum in \eqref{eq:Lambda-def} share the same leading coefficient, since taking the maximum preserves the $O_\beta(|z|^{-3})$ remainder. Recalling the definition of $\Gamma_\beta$ from Theorem~\ref{dingli2}, we see that the sum of the two leading coefficients at $\pm\infty$ is precisely $3\Gamma_\beta$. Integrating $\Lambda_\beta(z)$ over $[-R, R]$ for any $R\geq1$ therefore yields
\begin{align*}
\int_{-R}^{R}\Lambda_\beta(z)\dd z
\leq
3\Gamma_\beta\log R+C_\beta.
\end{align*}

Since $\operatorname{supp}\chi\subset[-H_\beta,H_\beta]$ with $H_\beta>1$, the integrand in \eqref{eq:ma-def} is supported in $|z|\leq R:=H_\beta\nu^{-1/3}$. Using the identity
\begin{align*}
\int_{-R}^{R}\frac{|z|}{1+z^2}\dd z
=
\log(1+R^2),
\end{align*}
we deduce from \eqref{eq:ma-def} that
\begin{align*}
\log m_3
&\leq
\frac1{1-\nu^{{1}/{3}}\delta_\beta}
\left[
3\Gamma_\beta\log(H_\beta\nu^{-\frac{1}{3}})
+C_\beta
+\nu\log(1+H_\beta^2\nu^{-\frac{2}{3}})
\right]\\
&\leq
\Gamma_\beta\log\frac1\nu
+C_\beta
+
\frac{
\Gamma_\beta \nu^{{1}/{3}}\delta_\beta+\frac23\nu
}{1-\nu^{{1}/{3}}\delta_\beta}
\log\frac1\nu.
\end{align*}
Since $\delta_\beta\leq{1}/{64}$ and $\sup_{0<\nu\leq1}(\nu^{{1}/{3}}+\nu)\log(1/\nu)<\infty$, the last term on the right-hand side is uniformly bounded by a constant depending only on $\beta$. Exponentiating both sides gives $1\leq m_3\leq C_\beta\nu^{-\Gamma_\beta}$, which combined with the bounds for $m_1$ and $m_2$ completes the proof.
\end{proof}

\subsection{Good unknowns and the rescaled nonzero-mode system}
\label{subsec:2d-nonzero}

To balance the scaling of the state variables and eliminate the leading-order viscous coupling $-\nu p D$ in the vorticity equation, we introduce the rescaled good unknowns
\begin{align*}
U=p^{-1/2}D,
\qquad
G=p^{-1/2}(\Omega+N-\nu D),
\qquad
K=p^{-1/2}J.
\end{align*}
In terms of $(N,U,G,K)$, the Fourier-transformed system \eqref{eq:linear-system-fourier} takes the form
\begin{align}\label{eq:rescaled-system}
\begin{cases}
\partial_tN=-\sqrt p\,U,\\[1mm]
\partial_tU
=\dfrac{\partial_t p}{2p}U-\dfrac{2k^2}{p}G+\dfrac{2k^2}{p^{3/2}}N- \nu\dfrac{2 k^2}{p}U
+\sqrt p\,N-2\nu pU+\ii\beta qK,\\[2mm]
\partial_tG
=-\dfrac{\partial_t p}{2p}G-\nu pG+\nu^2pU-\nu \dfrac{\partial_t p}{p}U
+\nu \dfrac{2 k^2}{p}G-\nu \dfrac{2k^2}{p^{3/2}}N+\nu^2\dfrac{2 k^2}{p}U
+\ii\beta(k-\nu q)K,\\[2mm]
\partial_tK
=\dfrac{\partial_t p}{2p}K+
\ii\beta\left((q+\nu k)U+kG-\dfrac{k}{\sqrt p}N\right)
-\nu pK.
\end{cases}
\end{align}

We define the diagonal energy functional
\begin{align}\label{eq:E0-def}
\mathcal{E}_{\mathrm{diag}}(t)=|N|^2+|U|^2+|G|^2+|K|^2.
\end{align}
Differentiating \eqref{eq:E0-def} in time along \eqref{eq:rescaled-system} and noting that the leading-order acoustic and Alfv\'en couplings $\pm\sqrt{p}\,\operatorname{Re}(N\overline{U})$, $\pm\operatorname{Re}(\ii\beta q K\overline{U})$, and $\pm\operatorname{Re}(\ii\beta k K\overline{G})$ cancel out, we obtain the energy identity
\begin{align}\label{eq:E0-identity}
\frac12\partial_t\mathcal{E}_{\mathrm{diag}}(t)
=&
-2\nu p|U|^2-\nu p|G|^2-\nu p|K|^2
+\mathcal{R}_{\mathrm{freq}}+\mathcal{R}_{\mathrm{shear}}+\mathcal{R}_{\mathrm{mag}}
+\nu^2p\operatorname{Re}(G\overline U),
\end{align}
where the remainder terms accounting for the time-dependent frequency rescaling, shear-induced coupling, and residual magnetic interaction are given respectively by
\begin{align*}
\mathcal{R}_{\mathrm{freq}}
&=
\frac{\partial_t p}{2p}\bigl(|U|^2-|G|^2+|K|^2\bigr)
- \frac{\nu\partial_t p}{p}\operatorname{Re}(G\overline U),\\
\mathcal{R}_{\mathrm{shear}}
&=
-\dfrac{2 k^2}{p}\operatorname{Re}(U\overline G)
+\frac{2k^2}{p^{3/2}}\operatorname{Re}(U\overline N)
-\dfrac{2 \nu k^2}{p} |U|^2+ \dfrac{2 \nu k^2}{p}|G|^2\\
&\quad
-\dfrac{2\nu k^2}{p^{3/2}}\operatorname{Re}(G\overline N)
+\dfrac{2\nu^2 k^2}{p}\operatorname{Re}(G\overline U),\\
\mathcal{R}_{\mathrm{mag}}
&=
-\operatorname{Re}(\ii\beta\nu kK\overline U)
-\operatorname{Re}(\ii\beta\nu qK\overline G)
-\operatorname{Re}\left(
\ii\beta\frac{k}{\sqrt p}N\overline K
\right).
\end{align*}

Since the continuity equation in \eqref{eq:rescaled-system} contains no direct diffusion, the diagonal energy identity \eqref{eq:E0-identity} lacks dissipation in $N$. To recover damping for the density perturbation via hypocoercivity, we introduce the cross term
\begin{align}\label{eq:cross-energy}
\mathcal{E}_{\mathrm{cro}}(t)=-2\nu^{{1}/{3}}\delta_\beta p^{-\frac12}\operatorname{Re}(N\overline U),
\end{align}
 and define the modified energy
\begin{align}\label{modifiedenergy}
\mathcal{E}_{\mathrm{mod}}(t)=\mathcal{E}_{\mathrm{diag}}(t) +\mathcal{E}_{\mathrm{cro}}(t).
\end{align}
Since $p\geq k^2\geq1$ for $k\neq0$ and $\nu\in(0,1]$, Cauchy's inequality implies
\begin{align}\label{eq:energy-equivalence}
(1-\nu^{{1}/{3}}\delta_\beta)\mathcal{E}_{\mathrm{diag}}(t)\leq \mathcal{E}_{\mathrm{mod}}(t)\leq(1+\nu^{{1}/{3}}\delta_\beta)\mathcal{E}_{\mathrm{diag}}(t),
\end{align}
and in particular,
\begin{align*}
(1-\delta_\beta)\mathcal{E}_{\mathrm{diag}}(t)\leq \mathcal{E}_{\mathrm{mod}}(t)\leq(1+\delta_\beta)\mathcal{E}_{\mathrm{diag}}(t).
\end{align*}
Differentiating \eqref{eq:cross-energy} in time along \eqref{eq:rescaled-system} and noting that the $\partial_t p/(2p)$ contributions arising from $\partial_t(p^{-1/2})$ and $\partial_t U$ cancel out, we obtain
\begin{align}\label{eq:cross-identity}
\frac12\partial_t\mathcal{E}_{\mathrm{cro}}(t)
=&
-\nu^{{1}/{3}}\delta_\beta|N|^2+\nu^{{1}/{3}}\delta_\beta|U|^2
+2\nu^{\frac{4}{3}}\delta_\beta\sqrt p\,\operatorname{Re}(N\overline U)
+
\frac {2\nu^{\frac{4}{3}}k^2\delta_\beta}{p^{3/2}}\operatorname{Re}(N\overline U)
\nonumber\\
&+
\frac {2\nu^{{1}/{3}}k^2\delta_\beta }{p^{3/2}}\operatorname{Re}(N\overline G)
-
\frac {2\nu^{{1}/{3}}k^2\delta_\beta }{p^2}|N|^2
-
\frac {\nu^{{1}/{3}}\delta_\beta\beta q}{\sqrt p}\operatorname{Im}(N\overline K).
\end{align}

\begin{lemma}\label{le_neq}
For every $m\geq0$, the nonzero streamwise modes satisfy the enhanced dissipation estimate
\begin{align}\label{eq:final-sobolev-estimate}
\|(N,\boldsymbol{V},\boldsymbol{H})_{\neq}(t)\|_{H^m}
\leq
C_\beta\nu^{-\Gamma_\beta}
\exp\left(
-\frac{\delta_\beta}{4(1+\delta_\beta)}
\nu^{{1}/{3}}t
\right)
\|(N,\boldsymbol{V},\boldsymbol{H})_{\neq}(0)\|_{H^m}.
\end{align}
\end{lemma}

\begin{proof}
We first estimate the shear and magnetic coupling jointly.
The Hermitian quadratic form for $(U, G, N, K)$
\begin{align*}
\frac{\partial_t p}{2p}\bigl(|U|^2-|G|^2+|K|^2\bigr)
-
\operatorname{Re}\left(
\frac{i k\beta}{\sqrt p}N\overline K
\right)
\end{align*}
has eigenvalues $\frac{\partial_t p}{2p}$, $-\frac{\partial_t p}{2p}$, and
\begin{align*}
\frac{\partial_t p}{4p}\pm
\sqrt{\frac{(\partial_t p)^2}{16p^2}+\frac{\beta^2|k|^2}{4p}}.
\end{align*}
Its largest eigenvalue is therefore
$\Lambda_\beta(\tau)$, and hence
\begin{align*}
\frac{\partial_t p}{2p}\bigl(|U|^2-|G|^2+|K|^2\bigr)
-
\operatorname{Re}\left(
\frac{ik\beta}{\sqrt p}N\overline K
\right)
\leq
\Lambda_\beta(\tau)\mathcal{E}_{\mathrm{diag}}(t).
\end{align*}
The remaining term in $\mathcal{R}_{\mathrm{freq}}$ satisfies
\begin{align*}
\left| \frac{\nu\partial_t p}{p}\operatorname{Re}(G\overline U)\right|
\leq
\frac{\nu}{2}\frac{|\partial_t p|}{p}\mathcal{E}_{\mathrm{diag}}(t).
\end{align*}
For the other two magnetic terms, Young's inequality gives
\begin{align*}
\left|
\operatorname{Re}(i\beta\nu kK\overline U)
+
\operatorname{Re}(i\beta\nu qK\overline G)
\right|\leq&
\frac1{16}\nu p(|U|^2+|G|^2)
+4\beta^2\nu\frac{k^2+q^2}{p}|K|^2\\
\leq&
\frac1{16}\nu p(|U|^2+|G|^2)
+\frac18\nu^{{1}/{3}}|K|^2.
\end{align*}
Here we used
\begin{align*}
\nu^{{2}/{3}}\leq\frac1{64(1+\beta^2)}.
\end{align*}
Consequently,
\begin{align*}
\mathcal{R}_{\mathrm{freq}}+\mathcal{R}_{\mathrm{mag}}
\leq&
\left(
\Lambda_\beta(\tau)+\frac{\nu}{2}\frac{|\partial_t p|}{p}
\right)\mathcal{E}_{\mathrm{diag}}(t)
+\frac1{16}\nu p(|U|^2+|G|^2)
+\frac18\nu^{{1}/{3}}|K|^2.
\end{align*}

Since $\nu\leq1/512$,
\begin{align*}
|\mathcal{R}_{\mathrm{shear}}|
\leq
(2+3\nu+\nu^2)\frac{k^2}{p}\mathcal{E}_{\mathrm{diag}}
\leq
\left(2+\frac1{128}\right)\frac{k^2}{p}\mathcal{E}_{\mathrm{diag}}(t).
\end{align*}
The last term of $\mathcal R_{\mathrm{shear}}$ is included in this bound.
For the remaining term in \eqref{eq:E0-identity}, we use
\begin{align*}
\left|\nu^2p\operatorname{Re}(G\overline U)\right|
\leq \frac{\nu^2p}{2}(|U|^2+|G|^2)
\leq \frac1{1024}\nu p(|U|^2+|G|^2).
\end{align*}

We next estimate the terms in \eqref{eq:cross-identity}.
Using Young's inequality,
\begin{align*}
2\nu^{{1}/{3}}\delta_\beta\frac {|k|^2}{p\sqrt p}
\left|\operatorname{Re}(N\overline G)\right|
&\leq
\frac{\nu^{{1}/{3}}\delta_\beta}{8}|N|^2
+8\nu^{{1}/{3}}\delta_\beta\frac{|k|^4}{p^2}|G|^2\\
&\leq
\frac18\nu^{{1}/{3}}\delta_\beta|N|^2+\frac{|k|^2}{8p}|G|^2,
\\
\nu^{{1}/{3}}\delta_\beta|U|^2
&\leq
\frac1{64}\nu^{{1}/{3}}|U|^2,
\\
2\nu^{\frac43}\delta_\beta\sqrt p
\left|\operatorname{Re}(N\overline U)\right|
&\leq
\frac18\nu^{{1}/{3}}\delta_\beta|N|^2+8\nu^{{1}/{3}}\delta_\beta\nu^2p|U|^2\\
&\leq
\frac18\nu^{{1}/{3}}\delta_\beta|N|^2+\frac1{32}\nu p|U|^2,
\\
2\nu^{\frac43}\delta_\beta\frac {|k|^2}{p\sqrt p}
\left|\operatorname{Re}(N\overline U)\right|
&\leq
\frac1{512}\nu^{{1}/{3}}\delta_\beta|N|^2
+\delta_\beta\nu^{{1}/{3}}|U|^2,
\\
\nu^{{1}/{3}}\delta_\beta|\beta|\frac{|q|}{\sqrt p}
\left|\operatorname{Im}(N\overline K)\right|
&\leq
\frac18\nu^{{1}/{3}}\delta_\beta|N|^2+2\nu^{{1}/{3}}\delta_\beta\beta^2|K|^2\\
&\leq
\frac18\nu^{{1}/{3}}\delta_\beta|N|^2+\frac1{32}\nu^{{1}/{3}}|K|^2.
\end{align*}
Combining these estimates and discarding the nonpositive
term $-2\nu^{{1}/{3}}\delta_\beta|k|^2p^{-2}|N|^2$, we obtain
\begin{align}\label{eq:Em-inequality}
\frac12\partial_t\mathcal{E}_{\mathrm{mod}}(t)
\leq&
-\frac{319}{512}\nu^{{1}/{3}}\delta_\beta|N|^2
-\frac78\nu p(|U|^2+|G|^2+|K|^2)
+\frac{35}{16}\frac{|k|^2}{p}\mathcal{E}_{\mathrm{diag}}(t)
\nonumber\\
&+
\left(
\Lambda_\beta(\tau)+\frac{\nu}{2}\frac{|\partial_t p|}{p}
\right)\mathcal{E}_{\mathrm{diag}}(t)
+\frac1{32}\nu^{{1}/{3}}|U|^2
+\frac5{32}\nu^{{1}/{3}}|K|^2.
\end{align}

Set
\begin{align*}
\mathcal{E}_{\mathrm{mul}}(t)=M^2\mathcal{E}_{\mathrm{mod}}(t).
\end{align*}
Then
\begin{align*}
\frac12\partial_t\mathcal{E}_{\mathrm{mul}}
=
\frac12M^2\partial_t\mathcal{E}_{\mathrm{mod}}
-M^2(\theta_1+\theta_2+\theta_3)\mathcal{E}_{\mathrm{mod}}.
\end{align*}

\medskip
\noindent
\textbf{Case 1:}
$|\tau|\leq(H_\beta/2)\nu^{-\frac13}$.

In this region, $\chi(-\nu^{{1}/{3}}\tau)=1$.
By \eqref{eq:theta-a} and
\eqref{eq:energy-equivalence}, we have
\begin{align*}
\theta_3\mathcal{E}_{\mathrm{mod}}
\geq
\left(
\Lambda_\beta(\tau)+\frac{\nu}{2}\frac{|\partial_t p|}{p}
\right)\mathcal{E}_{\mathrm{diag}}.
\end{align*}
Moreover,
\begin{align*}
\theta_2\mathcal{E}_{\mathrm{mod}}(t)-\frac{35}{16}\frac{|k|^2}{p}\mathcal{E}_{\mathrm{diag}}(t)
\geq
\left(
\frac94-\frac{35}{16(1-\delta_\beta)}
\right)\frac{|k|^2}{p}\mathcal{E}_{\mathrm{mod}}(t),
\end{align*}
and
$
\frac94-\frac{35}{16(1-\delta_\beta)}>0.
$
Thus
\begin{align*}
&\frac12\partial_t\mathcal{E}_{\mathrm{mul}}(t)
+
M^2\theta_1\mathcal{E}_{\mathrm{mod}}(t)
+
\left(
\frac94-\frac{35}{16(1-\delta_\beta)}
\right)M^2\frac{k^2}{p}\mathcal{E}_{\mathrm{mod}}(t)\\
&\quad\leq
M^2\left[
-\frac{319}{512}\nu^{{1}/{3}}\delta_\beta|N|^2
-\frac78\nu p(|U|^2+|G|^2+|K|^2)
+\frac1{32}\nu^{{1}/{3}}|U|^2
+\frac5{32}\nu^{{1}/{3}}|K|^2
\right].
\end{align*}

\medskip
\noindent
\textbf{Case 2:}
$|\tau|\geq(H_\beta/2)\nu^{-\frac13}$.

The definition of $\Lambda_\beta$ implies
\begin{align*}
\Lambda_\beta(\tau)
\leq
\left|\frac{\partial_t p}{2p}\right|+\frac{|\beta||k|}{2\sqrt p}.
\end{align*}
Since $\nu\leq1/512$,
\begin{align*}
\Lambda_\beta(\tau)+\frac{\nu}{2}\frac{|\partial_t p|}{p}
\leq
\frac{129}{256}\frac{|\partial_t p|}{p}+\frac{|\beta||k|}{2\sqrt p}.
\end{align*}
Using
\begin{align*}
\frac{|\partial_t p|}{p}\leq\frac2{|\tau|},
\qquad
\frac{|k|}{\sqrt p}\leq\frac1{|\tau|},
\end{align*}
we find
\begin{align*}
\Lambda_\beta(\tau)+\frac{\nu}{2}\frac{|\partial_t p|}{p}
&\leq
\frac{129/64+|\beta|}{H_\beta}\nu^{{1}/{3}}
=
\frac{\nu^{{1}/{3}}\delta_\beta}{8}.
\end{align*}
Discarding the nonnegative term $M^2\theta_3\mathcal{E}_{\mathrm{mod}}(t)$
therefore gives
\begin{align*}
&\frac12\partial_t\mathcal{E}_{\mathrm{mul}}(t)
+
M^2\theta_1\mathcal{E}_{\mathrm{mod}}(t)
+
\left(
\frac94-\frac{35}{16(1-\delta_\beta)}
\right)M^2\frac{k^2}{p}\mathcal{E}_{\mathrm{mod}}(t)\\
&\quad\leq
M^2\left(
-\frac{319}{512}\nu^{{1}/{3}}\delta_\beta|N|^2
-\frac78\nu p(|U|^2+|G|^2+|K|^2)\right)\nn\\
&\qquad+M^2\left(+\frac1{32}\nu^{{1}/{3}}|U|^2
+\frac5{32}\nu^{{1}/{3}}|K|^2
+\frac{\delta_\beta}{8}\nu^{{1}/{3}}\mathcal{E}_{\mathrm{diag}}(t)
\right).
\end{align*}

\medskip
The last inequality, being weaker than the estimate in
Case~1, is valid in both regions. By Lemma~\ref{le_m1},
\begin{align*}
\frac58\nu p+(1-\delta_\beta)\theta_1
\geq
\frac58(\nu p+\theta_1)
\geq
\frac58\nu^{{1}/{3}}.
\end{align*}
Furthermore,
\begin{align*}
\frac{319}{512}-\frac18
=
\frac{255}{512}>\frac14,
\qquad
\frac58-\frac5{32}-\frac{\delta_\beta}{8}
>\frac14.
\end{align*}
Using $\mathcal{E}_{\mathrm{mod}}\geq(1-\delta_\beta)\mathcal{E}_{\mathrm{diag}}$, we conclude that
\begin{align}\label{eq:weighted-dissipation}
\frac12\partial_t\mathcal{E}_{\mathrm{mul}}(t)
+&
\frac14\delta_\beta\nu^{{1}/{3}}M^2|N|^2
+
\left(
\frac94-\frac{35}{16(1-\delta_\beta)}
\right)M^2\frac{|k|^2}{p}\mathcal{E}_{\mathrm{mod}}(t)
\nonumber\\
&+
\frac14\nu pM^2(|U|^2+|G|^2+|K|^2)
+
\frac14\nu^{{1}/{3}}M^2(|U|^2+|G|^2+|K|^2)
\leq0.
\end{align}
Since
\begin{align*}
\mathcal{E}_{\mathrm{mul}}(t)\leq(1+\delta_\beta)M^2\mathcal{E}_{\mathrm{diag}}(t),
\end{align*}
it follows that
\begin{align*}
\partial_t\mathcal{E}_{\mathrm{mul}}(t)
+
\frac{\delta_\beta}{2(1+\delta_\beta)}
\nu^{{1}/{3}}\mathcal{E}_{\mathrm{mul}}(t)
\leq0.
\end{align*}

Write $Z=(N,U,G,K)$. Gronwall's inequality,
Lemma~\ref{le_m1}, and $M(0,k,\eta)\leq1$ yield
\begin{align*}
|Z(t,k,\eta)|
\leq
C_\beta\nu^{-\Gamma_\beta}
\exp\left[
-\frac{\delta_\beta}{4(1+\delta_\beta)}
\nu^{{1}/{3}}t
\right]
|Z(0,k,\eta)|.
\end{align*}
Multiplying the squared estimate by
$\langle k,\eta\rangle^{2m}$, summing over $k\neq0$,
and integrating over $\eta$, we obtain
\begin{align}\label{eq:Z-decay}
\|Z_{\neq}(t)\|_{H^m}
\leq
C_\beta\nu^{-\Gamma_\beta}
\exp\left[
-\frac{\delta_\beta}{4(1+\delta_\beta)}
\nu^{{1}/{3}}t
\right]
\|Z_{\neq}(0)\|_{H^m}.
\end{align}
This argument applies to every real $m\geq0$.

It remains to recover the physical variables. The Hodge
decomposition and the divergence-free condition give
\begin{align*}
\boldsymbol{V}
=
\nabla_L\Delta_L^{-1}D
+\nabla_L^\perp\Delta_L^{-1}\Omega,
\qquad
\boldsymbol{H}=\nabla_L^\perp\Delta_L^{-1}J.
\end{align*}
Since
\begin{align*}
\Omega=\sqrt p\,G-N+\nu\sqrt p\,U,
\end{align*}
we have
\begin{align*}
|\boldsymbol{V}|
\leq
p^{-1/2}(|D|+|\Omega|)
\leq
(1+\nu)|U|+|G|+p^{-\frac12}|N|
\leq
2(|U|+|G|+|N|),
\end{align*}
and
\begin{align*}
|\boldsymbol{H}|=p^{-\frac12}|J|=|K|.
\end{align*}
Conversely, at $t=0$,
\begin{align*}
|U(0)|\leq|\boldsymbol{V}(0)|,
\qquad
|K(0)|=|\boldsymbol{H}(0)|,
\end{align*}
and
\begin{align*}
|G(0)|
\leq
(1+\nu)|\boldsymbol{V}(0)|+|N(0)|.
\end{align*}
Thus
\begin{align*}
\|Z_{\neq}(0)\|_{H^m}
\leq
C\|(N,\boldsymbol{V},\boldsymbol{H})_{\neq}(0)\|_{H^m}.
\end{align*}
Combining these bounds with \eqref{eq:Z-decay} proves
\eqref{eq:final-sobolev-estimate}.
This completes the proof of Lemma \ref{le_neq}.
\end{proof}

\subsection{The zero streamwise mode}
\label{subsec:2d-zero}

Unlike the nonzero modes, the zero streamwise mode ($k=0$) does not experience shear-induced phase mixing and is governed by a one-dimensional system in $y$.

\begin{lemma}\label{le_2d_zero}
For every $m\geq0$, and for any $|\partial_y|^{-1}(n_0,\boldsymbol{v}_0,\boldsymbol{b}_0)_{\mathrm{in}}\in H^m(\R)$, the zero streamwise mode satisfies
\begin{align}
\|(n_0,v_0^2,b_0^1)(t)\|_{H^m}
&\leq
C_\beta\|(n_0,v_0^2,b_0^1)_{\mathrm{in}}\|_{H^m},\label{nvb_zero}\\
\|v_0^1(t)\|_{H^m}
&\leq\|v_0^1(0)\|_{H^m}+
C_\beta \||\partial_y|^{-1}(n_0,\boldsymbol{v}_0,\boldsymbol{b}_0)_{\mathrm{in}}\|_{H^m}.\label{v2_zero}
\end{align}
\end{lemma}

\begin{proof}
Since $\operatorname{div}\boldsymbol{b}=0$ implies $\partial_yb_0^2=0$ and $b_0^2\in L^2(\mathbb R)$, we have $b_0^2\equiv0$. Taking the Fourier transform in $y$ with dual variable $\eta\in\R$ (and omitting hats as before), we see that $(n_0,v_0^2,b_0^1,v_0^1)$ satisfies
\begin{align}\label{eq:2d-zero-sys}
\begin{cases}
\partial_tn_0+\ii\eta v_0^2=0,\\
\partial_tv_0^2+\ii\eta n_0+2\nu\eta^2v_0^2
+\ii\beta\eta b_0^1=0,\\
\partial_tb_0^1+\ii\beta\eta v_0^2+\nu\eta^2b_0^1=0,\\
\partial_tv_0^1+\nu\eta^2v_0^1+v_0^2=0.
\end{cases}
\end{align}
For each $\eta\in\R$, we define the modified zero-mode energy
\begin{align*}
\mathcal{E}_{0,\eta}(t)
=
|n_0|^2+|v_0^2|^2+|b_0^1|^2
-\frac{\nu\eta}{128(1+\beta^2)(1+\nu^2\eta^2)}\operatorname{Im}(n_0\overline{v_0^2}).
\end{align*}
Since $\frac{|\nu\eta|}{1+\nu^2\eta^2}\leq\frac12$, Cauchy's inequality ensures the uniform equivalence
\begin{align}\label{eq:E0-equiv-zero}
\frac34\bigl(|n_0|^2+|v_0^2|^2+|b_0^1|^2\bigr)
\leq \mathcal{E}_{0,\eta}(t)
\leq
\frac54\bigl(|n_0|^2+|v_0^2|^2+|b_0^1|^2\bigr).
\end{align}

From the first three equations in \eqref{eq:2d-zero-sys}, we have the basic energy identity
\begin{align*}
\frac12\partial_t
\bigl(|n_0|^2+|v_0^2|^2+|b_0^1|^2\bigr)
+2\nu\eta^2|v_0^2|^2+\nu\eta^2|b_0^1|^2=0,
\end{align*}
together with the cross-term identity
\begin{align*}
\partial_t\operatorname{Im}(n_0\overline{v_0^2})
=
\eta(|n_0|^2-|v_0^2|^2)
+\beta\eta\operatorname{Re}(n_0\overline{b_0^1})
-2\nu\eta^2\operatorname{Im}(n_0\overline{v_0^2}).
\end{align*}
Combining these two identities yields
\begin{align*}
\frac12\partial_t\mathcal{E}_{0,\eta}(t)
+2\nu\eta^2|v_0^2|^2+\nu\eta^2|b_0^1|^2
=&
-\frac{\nu\eta^2}{256(1+\beta^2)(1+\nu^2\eta^2)}\bigl(|n_0|^2-|v_0^2|^2+\beta\operatorname{Re}(n_0\overline{b_0^1})\bigr)\\
&+
\frac{\nu^2\eta^3}{128(1+\beta^2)(1+\nu^2\eta^2)}
\operatorname{Im}(n_0\overline{v_0^2}).
\end{align*}
By Young's inequality and $\frac{\nu\eta^2}{1+\nu^2\eta^2}\leq\nu\eta^2$, the last two terms on the right-hand side are bounded by
\begin{align*}
&\frac{\nu\eta^2}{256(1+\beta^2)(1+\nu^2\eta^2)}
\left|\beta\operatorname{Re}(n_0\overline{b_0^1})
-2\nu\eta\operatorname{Im}(n_0\overline{v_0^2})\right|\\
&\quad\leq
\frac{\nu\eta^2}{1024(1+\beta^2)(1+\nu^2\eta^2)}|n_0|^2
+\frac{\nu\eta^2\beta^2}{128(1+\beta^2)(1+\nu^2\eta^2)}|b_0^1|^2
+\frac{\nu^3\eta^4}{32(1+\beta^2)(1+\nu^2\eta^2)}|v_0^2|^2\\
&\quad\leq
\frac{\nu\eta^2}{1024(1+\beta^2)(1+\nu^2\eta^2)}|n_0|^2
+\frac{\nu\eta^2}{128}|b_0^1|^2
+\frac{\nu\eta^2}{32}|v_0^2|^2.
\end{align*}
Consequently,
\begin{align*}
\frac12\partial_t\mathcal{E}_{0,\eta}(t)
+\frac{3\nu\eta^2}{1024(1+\beta^2)(1+\nu^2\eta^2)}|n_0|^2
+\nu\eta^2|v_0^2|^2+\frac12\nu\eta^2|b_0^1|^2
\leq0.
\end{align*}
In particular, $\partial_t \mathcal{E}_{0,\eta}(t)\leq0$, so \eqref{eq:E0-equiv-zero} implies that for all $t\geq0$ and $\eta\in\R$,
\begin{align}\label{eq:zero-pointwise}
|(n_0,v_0^2,b_0^1)(t,\eta)|
\leq
\sqrt{\frac53}\,|(n_0,v_0^2,b_0^1)(0,\eta)|.
\end{align}
Multiplying the square of \eqref{eq:zero-pointwise} by $\langle\eta\rangle^{2m}$ and integrating over $\eta\in\R$  yields \eqref{nvb_zero}.

To bound $v_0^1$, we integrate the last equation in \eqref{eq:2d-zero-sys} by Duhamel's formula:
\begin{align*}
v_0^1(t,\eta)
=
e^{-\nu\eta^2t}v_0^1(0,\eta)
-
\int_0^t
e^{-\nu\eta^2(t-s)}v_0^2(s,\eta)\dd s.
\end{align*}
Using the continuity equation $v_0^2 = \frac{\ii}{\eta} \partial_s n_0$ for $\eta\neq0$ and integrating by parts in $s$, we obtain
\begin{align*}
\int_0^t e^{-\nu\eta^2(t-s)} v_0^2(s,\eta)\dd s
=
\frac{\ii}{\eta} \left( n_0(t,\eta) - e^{-\nu\eta^2 t} n_0(0,\eta) - \nu\eta^2 \int_0^t e^{-\nu\eta^2(t-s)} n_0(s,\eta)\dd s \right).
\end{align*}
In view of \eqref{eq:zero-pointwise}, the last integral is bounded by
\begin{align*}
\nu\eta^2 \int_0^t e^{-\nu\eta^2(t-s)} |n_0(s,\eta)|\dd s
\leq&
\sup_{0\leq s\leq t}|n_0(s,\eta)| \int_0^t \nu\eta^2 e^{-\nu\eta^2(t-s)}\dd s\nn\\
\leq&
\sqrt{\frac53}\,|(n_0, v_0^2, b_0^1)(0,\eta)|.
\end{align*}
Hence
\begin{align*}
|v_0^1(t,\eta)|
\leq
|v_0^1(0,\eta)|
+
\frac{C}{|\eta|}|(n_0,v_0^2,b_0^1)(0,\eta)|.
\end{align*}

Squaring both sides, multiplying by $\langle\eta\rangle^{2m}$, and integrating over $\eta$ yield \eqref{v2_zero}.
\end{proof}

Combining Lemmas~\ref{le_neq} and \ref{le_2d_zero} completes the proof of Theorem~\ref{dingli2}.

\bigskip

\section{Proof of Theorem~\ref{dingli3}: Ideal three-dimensional compressible MHD}
\label{sec:3i}

In this section, we prove Theorem~\ref{dingli3}. Passing to the sheared coordinates
\begin{align*}
X=x-ty,
\qquad
Y=y,
\qquad
Z=z,
\end{align*}
we set
\begin{align*}
(N,\boldsymbol{V},\boldsymbol{H})(t,X,Y,Z)
=
(n,\boldsymbol{v},\boldsymbol{b})(t,X+tY,Y,Z).
\end{align*}
Let $(k,\eta,\ell)\in\mathbb{Z}\times\mathbb{R}\times\mathbb{Z}$ denote the Fourier dual variables of $(X,Y,Z)$. Taking the Fourier transform in $(X,Y,Z)$ and omitting hats for notational simplicity, we define the sheared vertical frequency and the symbol of $-\Delta_L$ by
\begin{align*}
q(t)=\eta-kt,
\qquad
p(t)=k^2+q(t)^2+\ell^2.
\end{align*}
Throughout the remainder of this section, we are concerned with the nonzero streamwise modes $k\neq0$ and introduce the  variables
\begin{align*}
\tau(t)={\eta}/{k}-t,
\qquad
r(t)=\sqrt{\tau(t)^2+\left({\ell}/{k}\right)^2}.
\end{align*}

To reduce the first-order linearized system to a symmetric wave equation, we introduce the three-dimensional good unknowns
\begin{align}\label{lin9}
{W}^1
=
\frac{\mathrm{i}}{k}
\left(
N-{\beta^{-1}H^1}
\right),
\qquad
{W}^2
=
\frac{H^2}{\mathrm{i}k\beta},
\qquad
{W}^3
=
\frac{H^3}{\mathrm{i}k\beta}.
\end{align}
By the divergence-free constraint $kH^1+qH^2+\ell H^3=0$, the magnetic and density perturbations can be reconstructed from $\boldsymbol{{W}}=({W}^1,{W}^2,{W}^3)^{\top}$ via
\begin{align*}
H^1=-\mathrm{i}\beta(q{W}^2+\ell{W}^3),\qquad
H^2=\mathrm{i}k\beta{W}^2,\qquad
H^3=\mathrm{i}k\beta{W}^3,\qquad
N=-\mathrm{i}(k{W}^1+q{W}^2+\ell{W}^3).
\end{align*}
Moreover, the continuity and induction equations in Fourier space imply that
\begin{align}\label{lin10}
\left\{
\begin{aligned}
\partial_t{W}^1&=V^1+{W}^2,\\
\partial_t{W}^2&=V^2,\\
\partial_t{W}^3&=V^3.
\end{aligned}
\right.
\end{align}
Writing the state vectors in column form as
\begin{align*}
\boldsymbol{{W}}
=
\begin{pmatrix}
{W}^1\\
{W}^2\\
{W}^3
\end{pmatrix},
\qquad
\boldsymbol{V}=
\begin{pmatrix}
V^1\\
V^2\\
V^3
\end{pmatrix},
\end{align*}
we can express \eqref{lin10}  as
\begin{align*}
\partial_t\boldsymbol{{W}}
=
\boldsymbol{V}+{W}^2e_1,
\end{align*}
from which the velocity field is recovered via
\begin{align}\label{lin13}
\boldsymbol{V}
=
\partial_t\boldsymbol{{W}}-{W}^2e_1.
\end{align}

Differentiating \eqref{lin10} in time and substituting the momentum equations together with the reconstruction formulas for $(N,\boldsymbol{H})$, the first component ${W}^1$ satisfies
\begin{align}\label{lin14}
\partial_t^2{W}^1
=
\partial_tV^1+\partial_t{W}^2
=
-\mathrm{i}kN=
-k\left(k{W}^1+q{W}^2+\ell{W}^3\right).
\end{align}
Similarly, the second and third components satisfy
\begin{align*}
\partial_t^2{W}^2
&=
\partial_tV^2
=
-\mathrm{i}qN+\mathrm{i}k\beta H^2
-\mathrm{i}q\beta H^1
\notag\\
&=
-kq{W}^1
-\left(\beta^2k^2+(1+\beta^2)q^2\right){W}^2
-(1+\beta^2)q\ell{W}^3,
\end{align*}
and
\begin{align}\label{lin16}
\partial_t^2{W}^3
&=
\partial_tV^3
=
-\mathrm{i}\ell N+\mathrm{i}k\beta H^3
-\mathrm{i}\ell\beta H^1
\notag\\
&=
-k\ell{W}^1
-(1+\beta^2)q\ell{W}^2
-\left(\beta^2k^2+(1+\beta^2)\ell^2\right){W}^3.
\end{align}
Collecting \eqref{lin14}--\eqref{lin16}, we arrive at the closed second-order symmetric wave system
\begin{align}\label{lin17}
\partial_t^2\boldsymbol{{W}}
+
\mathcal{A}_\beta(t)\boldsymbol{{W}}
=
0,
\end{align}
with the time-dependent symmetric matrix
\begin{align*}
\mathcal{A}_\beta(t)
=
\begin{pmatrix}
k^2 & kq & k\ell\\
kq & \beta^2k^2+(1+\beta^2)q^2
& (1+\beta^2)q\ell\\
k\ell & (1+\beta^2)q\ell
& \beta^2k^2+(1+\beta^2)\ell^2
\end{pmatrix}.
\end{align*}
Associated with \eqref{lin17}, we define the wave energy
\begin{align}\label{lin19}
\mathcal{E}_{wave}(t)
=
\left|\partial_t\boldsymbol{{W}}\right|^2
+
\boldsymbol{{W}}^{*}\mathcal{A}_\beta(t)\boldsymbol{{W}}.
\end{align}

A direct expansion shows that the quadratic form associated with $\mathcal{A}_\beta(t)$ can be written as
\begin{align}\label{lin20}
\boldsymbol{{W}}^{*}\mathcal{A}_\beta(t)\boldsymbol{{W}}
=&
\left|k{W}^1+q{W}^2+\ell{W}^3\right|^2
+\beta^2\left|q{W}^2+\ell{W}^3\right|^2
+\beta^2k^2\left(\left|{W}^2\right|^2
+\left|{W}^3\right|^2\right).
\end{align}
In view of the reconstruction formulas for $N$ and $\boldsymbol{H}$, \eqref{lin20} simplifies to the exact potential energy identity
\begin{align}\label{lin21}
\boldsymbol{{W}}^{*}\mathcal{A}_\beta(t)\boldsymbol{{W}}
=
|N|^2+|\boldsymbol{H}|^2.
\end{align}
Moreover, since $|k|\ge1$ and
\begin{align*}
V^1=\partial_t{W}^1-{W}^2,
\end{align*}
it follows from \eqref{lin20} that
\begin{align}\label{lin23}
|V^1|^2
=
\left|\partial_t{W}^1-{W}^2\right|^2
\leq
2\left(\left|\partial_t{W}^1\right|^2
+\left|{W}^2\right|^2\right)
\leq
C_\beta
\left(
\left|\partial_t\boldsymbol{{W}}\right|^2
+
\boldsymbol{{W}}^{*}\mathcal{A}_\beta(t)\boldsymbol{{W}}
\right).
\end{align}
Combining \eqref{lin21} and \eqref{lin23} with $(V^2,V^3)=(\partial_t{W}^2,\partial_t{W}^3)$ and $|H^2|^2=\beta^2k^2|{W}^2|^2$, we obtain the two-sided energy equivalence
\begin{align*}
c_\beta\left(|\boldsymbol{V}|^2+|N|^2+|\boldsymbol{H}|^2\right)
\leq
\left|\partial_t\boldsymbol{{W}}\right|^2
+
\boldsymbol{{W}}^{*}\mathcal{A}_\beta(t)\boldsymbol{{W}}
\leq
C_\beta
\left(
|\boldsymbol{V}|^2+|N|^2+|\boldsymbol{H}|^2
\right).
\end{align*}
Next, using the elementary inequality
\begin{align*}
k^2\left(
|{W}^1|^2+|{W}^2|^2+|{W}^3|^2
\right)
\leq&
2\left|k{W}^1+q{W}^2+\ell{W}^3\right|^2
+2\left|q{W}^2+\ell{W}^3\right|^2
+
k^2\left(
|{W}^2|^2+|{W}^3|^2
\right)
\end{align*}
together with \eqref{lin20}, we deduce the lower bound
\begin{align*}
k^2|\boldsymbol{{W}}|^2
=
k^2\left(
|{W}^1|^2+|{W}^2|^2+|{W}^3|^2
\right)
\leq
C_\beta
\boldsymbol{{W}}^{*}\mathcal{A}_\beta(t)\boldsymbol{{W}}.
\end{align*}
Conversely, writing
\begin{align*}
p(t)
=
k^2+q(t)^2+\ell^2
=
k^2\bigl(1+r(t)^2\bigr),
\end{align*}
we apply the Cauchy--Schwarz inequality to \eqref{lin20} to obtain the upper bound
\begin{align*}
\boldsymbol{{W}}^{*}\mathcal{A}_\beta(t)\boldsymbol{{W}}
\leq
C_\beta p(t)|\boldsymbol{{W}}|^2
=
C_\beta p(t)
\left(
|{W}^1|^2+|{W}^2|^2+|{W}^3|^2
\right).
\end{align*}

To block-diagonalize $\mathcal{A}_\beta(t)$ for $r>0$, we introduce the time-dependent orthonormal basis of $\mathbb{R}^3$:
\begin{align}\label{lin29}
e_1=(1,0,0)^{\top},
\qquad
e_h
=
{r}^{-1}\left(0,\tau,{\ell}/{k}\right)^{\top},
\qquad
e_a
=
{r}^{-1}\left(0,-{\ell}/{k},\tau\right)^{\top},
\end{align}
and form the orthogonal matrix
\begin{align*}
\mathcal{Q}(t)=(e_1,e_h(t),e_a(t)).
\end{align*}
A direct computation yields the block decomposition
\begin{align*}
\mathcal{Q}(t)^{\top}\mathcal{A}_\beta(t) \mathcal{Q}(t)
=
k^2
\begin{pmatrix}
1&r&0\\
r&\beta^2+(1+\beta^2)r^2&0\\
0&0&\beta^2
\end{pmatrix}
=:
k^2\mathcal{M}_\beta(t).
\end{align*}
Here the upper-left $2\times2$ block of $\mathcal{M}_\beta(t)$ has the exact same structure as the two-dimensional wave matrix \eqref{eq:Mbeta} with $|\tau|$ replaced by $r$, while the decoupled $(3,3)$-entry represents the transverse Alfv\'en branch. Unlike the two-dimensional setting, however, the basis vectors $e_h(t)$ and $e_a(t)$ rotate in time whenever $\ell\neq0$, so the time derivatives of $\mathcal{Q}(t)$ will induce nontrivial couplings among the wave branches.

The eigenvalues of $\mathcal{M}_\beta(t)$ are given explicitly by the fast and slow magnetosonic branches
\begin{align*}
\lambda_f
&=
\frac{(1+\beta^2)(1+r^2)
+
\sqrt{(1+\beta^2)^2(1+r^2)^2
-4\beta^2(1+r^2)}}{2},\\[1mm]
\lambda_s
&=
\frac{(1+\beta^2)(1+r^2)
-
\sqrt{(1+\beta^2)^2(1+r^2)^2
-4\beta^2(1+r^2)}}{2},
\end{align*}
together with the constant Alfv\'en eigenvalue
\begin{align*}
\lambda_a=\beta^2.
\end{align*}
At $r=0$, the three eigenvalues reduce to
\begin{align*}
\lambda_f=\max\{1,\beta^2\},
\qquad
\lambda_s=\min\{1,\beta^2\},
\qquad
\lambda_a=\beta^2.
\end{align*}
In particular, $\lambda_a$ always coincides with one of the magnetosonic eigenvalues at $r=0$, and in the resonant case $|\beta|=1$ and $r=0$ all three branches degenerate simultaneously:
\begin{align*}
\lambda_f=\lambda_s=\lambda_a=1,
\end{align*}
precluding a smooth global diagonalization near $r=0$.

Define the corresponding frequencies by
\begin{align*}
\omega_j=|k|\sqrt{\lambda_j},
\qquad
j\in\big\{f,s,a\big\}.
\end{align*}

\begin{lemma}\label{le_sfa}
There exist constants $c_\beta,C_\beta>0$, depending only on
$\beta$, such that, for every $r\geq0$,
\begin{align*}
c_\beta(1+r^2)
\leq
\lambda_f
\leq
C_\beta(1+r^2),
\qquad
\lambda_a=\beta^2,
\end{align*}
and
\begin{align*}
c_\beta
\leq
\lambda_s
\leq
C_\beta.
\end{align*}
Moreover, for $r\geq R_\beta \ge 4$,
\begin{align*}
\omega_s \sim_\beta |k|,
\qquad
\left|\partial_t\omega_s\right|
\leq C_\beta |k|r^{-3},
\qquad
\left|\partial_t^2\omega_s\right|
\leq C_\beta |k|r^{-4},
\end{align*}
\begin{align*}
\omega_f \sim_\beta |k|r,
\qquad
\left|\partial_t\omega_f\right|
\leq C_\beta |k|,
\qquad
\left|\partial_t^2\omega_f\right|
\leq C_\beta |k|r^{-1},
\end{align*}
and
\begin{align*}
\omega_a \sim_\beta |k|,
\qquad
\partial_t\omega_a=0,
\qquad
\partial_t^2\omega_a=0.
\end{align*}
\begin{proof}
	The proof follows from the eigenvalue formulas above and is analogous
	to that of Lemma 2.1 and Corollary 2.2 for the two-dimensional
	compressible MHD system. We omit the details.
\end{proof}
\end{lemma}
We next analyze the mode coupling induced by the time-dependent rotation of the eigenframe in the exterior region $r>0$. Associated with the upper-left $2\times2$ magnetosonic block of $\mathcal{M}_\beta(t)$, we define the mixing ratio and rotation angle by
\begin{align*}
\alpha(r)
=
\frac{\lambda_s(r)-1}{r},
\qquad
\theta(r)=\arctan\alpha(r)\in\left(-\frac{\pi}{2},0\right).
\end{align*}
The normalized eigenvectors of $\mathcal{A}_\beta(t)$ corresponding to the slow magnetosonic, fast magnetosonic, and Alfv\'en branches are then given by
\begin{align}\label{lin47}
\left\{
\begin{aligned}
e_s
&=
\frac{1}{\sqrt{1+\alpha^2}}e_1
+
\frac{\alpha}{\sqrt{1+\alpha^2}}e_h
=
\cos\theta\,e_1+\sin\theta\,e_h,\\
e_f
&=
-\frac{\alpha}{\sqrt{1+\alpha^2}}e_1
+
\frac{1}{\sqrt{1+\alpha^2}}e_h
=
-\sin\theta\,e_1+\cos\theta\,e_h,\\
e_a
&=
\left(0,-\frac{\ell}{kr},\frac{\tau}{r}\right)^{\top}.
\end{aligned}
\right.
\end{align}
By construction, $\{e_s,e_f,e_a\}$ forms an orthonormal frame in $\mathbb{R}^3$; in particular,
\begin{align*}
e_s\perp e_f,
\qquad
e_s\perp e_a,
\qquad
e_f\perp e_a.
\end{align*}
Forming the orthogonal matrix
\begin{align*}
\mathcal{R}(t)=(e_s(t),e_f(t),e_a(t)),
\end{align*}
we diagonalize $\mathcal{A}_\beta(t)$ via
\begin{align}\label{lin52}
\mathcal{R}(t)^{\top}\mathcal{A}_\beta(t) \mathcal{R}(t)
=
\operatorname{diag}
\left(
\omega_s^2,\omega_f^2,\omega_a^2
\right).
\end{align}

To quantify the  coupling generated by the time variation of this moving frame, we introduce the skew-symmetric connection matrix
\begin{align*}
\mathcal{C}(t)=\mathcal{R}(t)^{\top}\partial_t\mathcal{R}(t).
\end{align*}
Using $\partial_t\tau=-1$ and $\partial_t(r^{-1})=\tau r^{-3}$, we differentiate $e_h$ and $e_a$ in \eqref{lin29} with respect to $t$ to find
\begin{align}\label{lin55}
\partial_te_h
&=
\partial_t\left(\frac{1}{r}\right)
\begin{pmatrix}
0\\
\tau\\
\frac{\ell}{k}
\end{pmatrix}
+
\frac{1}{r}
\begin{pmatrix}
0\\
\partial_t\tau\\
0
\end{pmatrix}=
\left(
0,
-\frac{(\frac{\ell}{k})^2}{r^3},
\frac{\tau(\frac{\ell}{k})}{r^3}
\right)^{\top}
=
\frac{\ell}{kr^2}e_a,
\end{align}
and, analogously,
\begin{align*}
\partial_te_a
&=
\partial_t\left(\frac{1}{r}\right)
\begin{pmatrix}
0\\
-\frac{\ell}{k}\\
\tau
\end{pmatrix}
+
\frac{1}{r}
\begin{pmatrix}
0\\
0\\
\partial_t\tau
\end{pmatrix} =
-\frac{\ell}{kr^2}e_h.
\end{align*}
Inverting the planar rotation in \eqref{lin47} gives
\begin{align}\label{lin59}
e_1
=
\cos\theta\,e_s-\sin\theta\,e_f,
\qquad
e_h
=
\sin\theta\,e_s+\cos\theta\,e_f.
\end{align}
Differentiating \eqref{lin47} in time and substituting \eqref{lin55}--\eqref{lin59}, we obtain the frame evolution equations
\begin{align}\label{lin61}
\left\{
\begin{aligned}
\partial_te_s
&=
(\partial_t\theta)\,e_f
+
\frac{\ell}{kr^2}\sin\theta\,e_a,\\
\partial_te_f
&=
-(\partial_t\theta)\,e_s
+
\frac{\ell}{kr^2}\cos\theta\,e_a,\\
\partial_te_a
&=
-\frac{\ell}{kr^2}\sin\theta\,e_s
-\frac{\ell}{kr^2}\cos\theta\,e_f.
\end{aligned}
\right.
\end{align}
In view of
\begin{align*}
\mathcal{C}_{ij}=e_i\cdot\partial_te_j,
\qquad
i,j\in\{s,f,a\},
\end{align*}
it follows  from \eqref{lin61} and the orthonormality of $\{e_s, e_f, e_a\}$ that

\begin{align}\label{lin63}
\mathcal{C}
=
\begin{pmatrix}
e_s^{\top}\\\\
e_f^{\top}\\\\
e_a^{\top}
\end{pmatrix}
\begin{pmatrix}
\partial_te_s&\partial_te_f&\partial_te_a
\end{pmatrix}=
\begin{pmatrix}
0
&
-\partial_t\theta
&
-\dfrac{\ell}{kr^2}\sin\theta
\\[2mm]
\partial_t\theta
&
0
&
-\dfrac{\ell}{kr^2}\cos\theta
\\[2mm]
\dfrac{\ell}{kr^2}\sin\theta
&
\dfrac{\ell}{kr^2}\cos\theta
&
0
\end{pmatrix}.
\end{align}
In particular, $\mathcal{C}$ is skew-symmetric.

\begin{lemma}\label{le_theta}
There exists a constant $R_\beta\geq 4$ such that for all $r\geq R_\beta$,
\begin{align}\label{lin69}
\left|\partial_t\theta\right|
&\leq C_\beta r^{-2},
\qquad
\left|
\frac{\ell}{kr^2}\sin\theta
\right|
\leq
C_\beta\left|{\ell}/{k}\right|r^{-3},
\qquad
\left|
\frac{\ell}{kr^2}\cos\theta
\right|
\leq
C_\beta\left|{\ell}/{k}\right|r^{-2},
\end{align}
and
\begin{align}\label{lin70}
\left|\partial_t^2\theta\right|
\leq C_\beta r^{-3},
\qquad
\left|
\partial_t\left(
\frac{\ell}{kr^2}\sin\theta
\right)
\right|
\leq
C_\beta\left|{\ell}/{k}\right|r^{-4},
\qquad
\left|
\partial_t\left(
\frac{\ell}{kr^2}\cos\theta
\right)
\right|
&\leq
C_\beta\left|{\ell}/{k}\right|r^{-3}.
\end{align}
\begin{proof}
	For $r\geq R_\beta$, the uniform bound on $\lambda_s$ implies
	\begin{align*}
	\left|\lambda_s(r)-1\right|
	\leq C_\beta,
	\end{align*}
	while direct differentiation gives
	\begin{align*}
	\left|\partial_t\left(\frac{1}{r^2}\right)\right|
	=
	\left|\frac{2\tau}{r^4}\right|
	\lesssim r^{-3}.
	\end{align*}
	Combining these bounds with the argument of Lemma~2.3 in the two-dimensional setting yields \eqref{lin69}--\eqref{lin70}; we omit the  details.
\end{proof}
\end{lemma}

To diagonalize the principal part of the wave system \eqref{lin17} in the exterior region $r\ge R_\beta$, we pass to the eigenframe coordinates by setting
\begin{align}\label{lin86}
\boldsymbol{{W}}=\mathcal{R}(t)\boldsymbol{y},
\qquad
\boldsymbol{y}=(y_s,y_f,y_a)^{\top}.
\end{align}
Since $\partial_t\boldsymbol{{W}}=\mathcal{R}(\partial_t\boldsymbol{y}+\mathcal{C}\boldsymbol{y})$ and $\partial_t^2\boldsymbol{{W}}=\mathcal{R}\bigl(\partial_t^2\boldsymbol{y}+2\mathcal{C}\partial_t\boldsymbol{y}+(\partial_t\mathcal{C}+\mathcal{C}^2)\boldsymbol{y}\bigr)$, left-multiplying \eqref{lin17} by $\mathcal{R}(t)^{\top}$ and using \eqref{lin52} yield the coupled mode system
\begin{align*}
\partial_t^2\boldsymbol{y}+\Lambda^2_\omega(t)\boldsymbol{y}
=
-2\mathcal{C}(t)\partial_t\boldsymbol{y}
-
\mathcal{D}(t)\boldsymbol{y},
\end{align*}
where
\begin{align*}
\Lambda^2_\omega(t)
=
\operatorname{diag}
\left(
\omega_s^2,\omega_f^2,\omega_a^2
\right),
\qquad
\mathcal{D}(t)=\partial_t\mathcal{C}(t)+\mathcal{C}(t)^2.
\end{align*}
Written componentwise, for each $j\in\{s,f,a\}$ we have
\begin{align}\label{lin89}
\partial_t^2y_j+\omega_j^2y_j
=
F_j
:=
-2\sum_{i\in\{s,f,a\}} \mathcal{C}_{ji}\partial_ty_i
-
\sum_{i\in\{s,f,a\}} \mathcal{D}_{ji}y_i.
\end{align}

\begin{remark}
In contrast to the two-dimensional case, the three-dimensional eigenframe $\mathcal{R}(t)$ couples all three wave families, and an unweighted sum of the branch actions
\begin{align*}
I_j=\frac{|\partial_t y_j|^2}{\omega_j}+\omega_j|y_j|^2
\qquad (j\in\{s,f,a\})
\end{align*}
fails to close uniformly in frequency. To see the main obstruction, consider the coupling $-2\mathcal{C}_{af}\partial_t y_f$ exerted by the fast magnetosonic mode on the Alfv\'en mode. Using \eqref{lin63}, $\omega_f\sim_\beta |k|r$, and  $\omega_a=|\beta||k|$, we find that its contribution to $\partial_t I_a$ scales as
\begin{align}\label{lin84}
\frac{\left|\mathcal{C}_{af}\partial_ty_f\right|}{\sqrt{\omega_a}}
\leq
\frac{|\ell\cos\theta|}{|k|r^2}
\sqrt{\frac{\omega_f}{\omega_a}}\,I_f^{1/2}
\leq
C_\beta
\left|{\ell}/{k}\right|r^{-3/2}I_f^{1/2}.
\end{align}
Along a Fourier trajectory, the time integral of the coupling coefficient $\left|{\ell}/{k}\right|r^{-3/2}$ over the exterior region scales as
\begin{align}\label{lin85}
\int_{\mathbb{R}}
\frac{|{\ell}/{k}|}
{\left(\tau^2+({k}^{-1}\ell)^2\right)^{3/4}}
\,\dd\tau
=
\left|{\ell}/{k}\right|^{1/2}
\int_{\mathbb{R}}
\left(1+s^2\right)^{-3/4}\,\dd s
\sim
\left|{\ell}/{k}\right|^{1/2},
\end{align}
which grows without bound as $|{\ell}/{k}|\to\infty$ and precludes a uniform Gronwall estimate for the unweighted action $J_0=I_s+I_f+I_a$. Overcoming this lack of uniform integrability requires tracking the finer structure of $\mathcal{C}$ and $\mathcal{D}$ and introducing an anisotropically weighted action functional that penalizes the fast mode by $\langle\frac{\ell}{k}\rangle$. In fact, we consider
$I_\alpha=I_s+\langle{k}^{-1}\ell\rangle^\alpha I_f+I_a$, with the same weight on the corrected
actions. Since $|\mathcal C_{af}|=|\mathcal C_{fa}|\lesssim_\beta|{k}^{-1}\ell|r^{-2}$,
the two directions of the fast--Alfv\'en coupling have respective bounds
\begin{align*}
\frac{\left|\mathcal{C}_{af}\partial_ty_f\right|}{\sqrt{\omega_a}}I_a^{1/2}
&\lesssim_\beta |{\ell}/{k}|\langle{\ell}/{k}\rangle^{-{\alpha}/{2}}r^{-3/2}I_\alpha,\\
\langle{\ell}/{k}\rangle^\alpha \frac{\left|\mathcal{C}_{fa}\partial_t y_a\right|}{\sqrt{\omega_f}}  I_f^{1/2}
&\lesssim_\beta |{\ell}/{k}|\langle{\ell}/{k}\rangle^{{\alpha}/{2}}r^{-5/2}I_\alpha.
\end{align*}
For $|{\ell}/{k}|\ge R_\beta$ the whole trajectory is exterior. The change of
variable $\tau=|{\ell}/{k}|s$ shows that the integrals of these two coefficient
bounds are comparable, respectively, to
\begin{align*}
|{\ell}/{k}|^{(1-\alpha)/2},\qquad |{\ell}/{k}|^{(\alpha-1)/2}.
\end{align*}
Thus this absolute-value energy argument balances both directions uniformly
precisely at $\alpha=1$.
\end{remark}

To estimate the lower-order coupling terms in \eqref{lin89}, we first compute $\mathcal{D}=\partial_t\mathcal{C}+\mathcal{C}^2$ explicitly:

\begin{align}\label{lin92}
\mathcal{D}
&=
\partial_t\mathcal{C}+\mathcal{C}^2\nonumber\\
&=
\begin{pmatrix}
-(\partial_t\theta)^2
-
\frac{\ell^2\sin^2\theta}{k^2r^4}
&
-\partial_t^2\theta
-
\frac{\ell^2\sin\theta\cos\theta}{k^2r^4}
&
-\partial_t\left(
\frac{\ell\sin\theta}{kr^2}
\right)
+
(\partial_t\theta)
\frac{\ell\cos\theta}{kr^2}
\\\\
\partial_t^2\theta
-
\frac{\ell^2\sin\theta \cos\theta}{k^2r^4}
&
-(\partial_t\theta)^2
-
\frac{\ell^2\cos^2\theta}{k^2r^4}
&
-\partial_t\left(
\frac{\ell\cos\theta}{kr^2}
\right)
-
(\partial_t\theta)\frac{\ell\sin\theta}{kr^2}
\\\\
\partial_t\left(
\frac{\ell\sin\theta}{kr^2}
\right)
+
(\partial_t\theta)
\frac{\ell\cos\theta}{kr^2}
&
\partial_t\left(
\frac{\ell\cos\theta}{kr^2}
\right)
-
(\partial_t\theta)
\frac{\ell\sin\theta}{kr^2}
&
-
\frac{\ell^2}{k^2r^4}
\end{pmatrix}.
\end{align}

\begin{lemma}\label{le_H}
There exists a constant $R_\beta\geq4$ such that for all $r\geq R_\beta$, the
entries of $\mathcal{D}=\partial_t\mathcal{C}+\mathcal{C}^2$ are bounded, up to a multiplicative constant depending only on $\beta$, according to the following table:
\begin{align}\label{lin102}
\begin{array}{c|ccc}
|\mathcal{D}_{ij}|
&
j=s
&
j=f
&
j=a
\\[1mm] \hline
\\
i=s
&
r^{-4}+|k^{-1}\ell|^2r^{-6}
&
r^{-3}+|k^{-1}\ell|^2r^{-5}
&
|k^{-1}\ell|r^{-4}
\\[3mm]
i=f
&
r^{-3}+|k^{-1}\ell|^2r^{-5}
&
r^{-4}+|k^{-1}\ell|^2r^{-4}
&
|k^{-1}\ell|r^{-3}
\\[3mm]
i=a
&
|k^{-1}\ell|r^{-4}
&
|k^{-1}\ell|r^{-3}
&
|k^{-1}\ell|^2r^{-4}
\end{array}
\end{align}
\end{lemma}

\begin{proof}
These bounds follow  by combining the explicit representation of
$\mathcal{D}=\partial_t\mathcal{C}+\mathcal{C}^2$ in \eqref{lin92} with the entrywise estimates established in Lemma~\ref{le_theta}.
\end{proof}

We use the scalar forced-oscillator action and its derivative estimate from Lemma~\ref{lem:adiabatic}, with \eqref{2deq:action-derivative}. For the slow and fast magnetosonic modes as well as the Alfv\'en mode, we set
\begin{align*}
a_j=\frac{\pa_t\omega_j}{\omega_j^2},
\qquad j\in\{s,f\}, \qquad a_a = 0.
\end{align*}

\begin{corollary}\label{cor_a_afa}
For all $r\geq R_\beta \ge 4$, the coefficients $a_j$ satisfy
\begin{align*}
|a_s|
\leq C_\beta |k|^{-1}r^{-3},
\qquad
|\partial_ta_s|
\leq C_\beta |k|^{-1}r^{-4},
\end{align*}
\begin{align*}
|a_f|
\leq C_\beta |k|^{-1}r^{-2},
\qquad
|\partial_ta_f|
\leq C_\beta |k|^{-1}r^{-3},
\end{align*}
and
\begin{align*}
|a_a|=0=|\partial_ta_a|.
\end{align*}
In particular, upon enlarging $R_\beta$ if necessary, we have
\begin{align*}
\max_{j\in\{s,f,a\}}|a_j|
\leq\frac12.
\end{align*}
\begin{proof}
	These bounds follow directly from the frequency estimates in Lemma~\ref{le_sfa}.
\end{proof}
\end{corollary}

To close the energy estimates uniformly in frequency, we introduce the weighted action
\begin{align*}
I_L
=
I_s
+
\left\langle{\ell}/{k}\right\rangle I_f
+
I_a,
\end{align*}
together with its modified counterpart
\begin{align*}
J_L
=
J_s
+
\left\langle{\ell}/{k}\right\rangle J_f
+
J_a.
\end{align*}
By Lemma~\ref{lem:adiabatic} and Corollary~\ref{cor_a_afa}, these two quantities are equivalent for $r\geq R_\beta$:
\begin{align}\label{lin119}
\frac34 I_L
\leq
J_L
\leq
\frac54 I_L.
\end{align}
Combining the bounds for the coupling coefficients $\mathcal{C}_{ij}$ with the matrix estimates in \eqref{lin102}, we establish the following estimates.
\begin{lemma}\label{le_force_C}
There exists a constant $R_\beta\geq4$ such that for all $r\geq R_\beta$,
\begin{align}\label{lin120}
\left\{
\begin{aligned}
\omega_s^{-1/2}
\sum_{j\in\{s,f,a\}}
|\mathcal{C}_{sj}\partial_ty_j|\,I_s^{1/2}
&\leq
C_\beta  I_L
\left[
\left\langle{\ell}/{k}\right\rangle^{-1/2} r^{-3/2}
+
\left|{\ell}/{k}\right|r^{-3}
\right],\\
\left\langle{\ell}/{k}\right\rangle
\omega_f^{-1/2}
\sum_{j\in\{s,f,a\}}
|\mathcal{C}_{fj}\partial_ty_j|\,I_f^{1/2}
&\leq
C_\beta
\left\langle{\ell}/{k}\right\rangle^{1/2} r^{-5/2}
 I_L
\left[1+\left|{\ell}/{k}\right|
\right],\\
\omega_a^{-1/2}
\sum_{j\in\{s,f,a\}}
|\mathcal{C}_{aj}\partial_ty_j|\,I_a^{1/2}
&\leq
C_\beta \left| {\ell}/{k}\right| I_L
\left[r^{-3}+\left\langle{\ell}/{k}\right\rangle^{-1/2} r^{-3/2}
\right].
\end{aligned}
\right.
\end{align}
\begin{proof}
By the definition of $I_L$ and the frequency bounds in Lemma~\ref{le_sfa}, the time derivatives of the mode amplitudes satisfy
\begin{align*}
&|\partial_ty_s|
\leq
\sqrt{\omega_s} I_L^{1/2} \lesssim_\beta |k|^{1/2} I_L^{1/2},
\qquad
|\partial_ty_f|
\leq
|k|^{1/2} r^{1/2} \left\langle {\ell}/{k} \right\rangle^{-1/2} I_L^{1/2},\nonumber\\
&|\partial_ty_a|
\leq
\sqrt{\omega_a } I_L^{1/2} \lesssim_\beta |k|^{1/2}I_L^{1/2}.
\end{align*}
Combining these inequalities with the bounds on the entries of $\mathcal{C}$ in Lemma~\ref{le_theta} yields the first estimate in \eqref{lin120}.
The remaining two estimates follow in an analogous manner, completing the proof.
\end{proof}
\end{lemma}

\begin{lemma}\label{le_force_H}
There exists a constant $R_\beta\geq4$ such that for all $r\geq R_\beta$,
\begin{align}\label{lin128}
\left\{
\begin{aligned}
&\omega_s^{-1/2}
\sum_{j\in\{s,f,a\}}
|\mathcal{D}_{sj}y_j|\,I_s^{1/2}
\leq
C_\beta |k|^{-1} I_L
\left[
\left\langle {\ell}/{k} \right\rangle^{-1/2} \left( r^{-7/2} + \left|{\ell}/{k}\right|^2r^{-{11}/{2}}\right)
+
\left|{\ell}/{k}\right|r^{-4}
\right],\\
&\left\langle{\ell}/{k}\right\rangle
\omega_f^{-1/2}
\sum_{j\in\{s,f,a\}}
|\mathcal{D}_{fj}y_j|\,I_f^{1/2}\\
&\quad\leq
C_\beta |k|^{-1}
\left\langle{\ell}/{k}\right\rangle^{1/2} r^{-1/2}
I_L
\left[r^{-3} + \left\langle{\ell}/{k}\right\rangle^{-1/2} r^{-1/2} \left(r^{-4} + \left|{\ell}/{k}\right|^2 r^{-4} \right) + \left|{\ell}/{k}\right|r^{-3}
\right],\\
&\omega_a^{-1/2}
\sum_{j\in\{s,f,a\}}
|\mathcal{D}_{aj}y_j|\,I_a^{1/2}
\leq
C_\beta |k|^{-1} \left| {\ell}/{k}\right| I_L
\left[r^{-4}+\left\langle{\ell}/{k}\right\rangle^{-1/2} r^{-7/2} + \left| {\ell}/{k}\right|r^{-4}
\right].
\end{aligned}
\right.
\end{align}
\begin{proof}
	Arguing as in the proof of Lemma~\ref{le_force_C} and invoking the entrywise bounds for $\mathcal{D}_{ij}$ in Lemma~\ref{le_H}, we readily obtain \eqref{lin128}; the details are omitted.
\end{proof}
\end{lemma}

\begin{proposition}\label{prop_far}
There exists $R_\beta\geq4$ such that, for $r\geq R_\beta$,
\begin{align*}
\left|\partial_t J_L\right|
\leq
C_\beta
\left(
r^{-2}
+
\left\langle{\ell}/{k}\right\rangle^{1/2}
r^{-3/2}
\right)J_L.
\end{align*}
Moreover, if $[t_1,t_2] \subset \{r| r\geq R_\beta\}$, then
\begin{align*}
J_L(t_1)\sim_\beta J_L(t_2).
\end{align*}
\end{proposition}

\begin{proof}
By \eqref{2deq:action-derivative} in Lemma \ref{lem:adiabatic}, we choose $ R_\beta$ large enough such that $ |a_j| \le 1/2$, we have
\begin{align*}
\left|\partial_tJ_L\right|
\leq&
1/2|\partial_ta_s|I_s
+
1/2\left\langle{\ell}/{k}\right\rangle
|\partial_ta_f|I_f
\notag\\
&+
3\omega_s^{-1/2}|F_s|I_s^{1/2}
+
3\left\langle {\ell}/{k}\right\rangle
\omega_f^{-1/2} |F_f|I_f^{1/2}
+
3\omega_a^{-1/2} |F_a|I_a^{1/2}.
\end{align*}

Using Corollary \ref{cor_a_afa}, together with
Lemmas \ref{le_force_C}-\ref{le_force_H}, we obtain

\begin{align*}
\left|\partial_tJ_L\right|
&\lesssim_\beta
 |k|^{-1}r^{-3}I_L +\omega_s^{-1/2}
\sum_{j\in\{s,f,a\}}\left(
|\mathcal{C}_{sj}\partial_ty_j|+ |\mathcal{D}_{sj}y_j|\right)\,I_s^{1/2}\nonumber\\
&\quad +\left\langle{\ell}/{k}\right\rangle \omega_f^{-1/2}
\sum_{j\in\{s,f,a\}}\left(
|\mathcal{C}_{fj}\partial_ty_j|+ |\mathcal{D}_{fj}y_j|\right)\,I_f^{1/2}
+  \omega_a^{-1/2}
\sum_{j\in\{s,f,a\}}\left(
|\mathcal{C}_{aj}\partial_ty_j|+ |\mathcal{D}_{aj}y_j|\right)\,I_a^{1/2}\nonumber\\
&\le  C_\beta |k|^{-1}r^{-3}I_L +
C_\beta
\left[
\left\langle{\ell}/{k}\right\rangle^{-1/2} r^{-3/2}
+
\left|{\ell}/{k}\right|r^{-3}
\right]I_L
\notag\\
&\quad +
C_\beta
\left\langle{\ell}/{k}\right\rangle^{1/2} r^{-5/2}
\left[1+\left|{\ell}/{k}\right|
\right]I_L  +
C_\beta \left| {\ell}/{k}\right|
\left[r^{-3}+\left\langle{\ell}/{k}\right\rangle^{-1/2} r^{-3/2}
\right]I_L .
\end{align*}

Since $r\geq R_\beta$, $|{\ell}/{k}|\leq r$, and
$J_L\sim_\beta I_L$ by \eqref{lin119}, the preceding estimate implies
\begin{align*}
\left|\partial_tJ_L\right|
\leq
C_\beta
\left(
r^{-2}
+
\left\langle{\ell}/{k}\right\rangle^{1/2}
r^{-3/2}
\right)J_L.
\end{align*}

The second assertion follows from Gronwall's inequality. Indeed, for
$t_1,t_2$ in the same interval with $r\geq R_\beta$,
\begin{align}\label{lin138}
J_L(t_1)
\leq
J_L(t_2)
\exp\left[
C_\beta
\int_{t_1}^{t_2}
\left(
r^{-2}
+
\left\langle{\ell}/{k}\right\rangle^{1/2}
r^{-3/2}
\right)\dd t
\right].
\end{align}
It remains to verify that the coefficient in \eqref{lin138} is
integrable. Denoting
\begin{align*}
R = \int_{t_1}^{t_2}
\left(
r^{-2}
+
\left\langle{\ell}/{k}\right\rangle^{1/2}r^{-3/2}
\right)\dd t :=R_1+R_2,
\end{align*}
\textbf{Case1:} $ \left|{\ell}/{k}\right| \leq
{R_\beta}/{2}.$ In this case, since $ r \ge R_\beta$, we have $ |\tau| \ge {\sqrt{3}} R_\beta/2$, then
\begin{align*}
R \leq \int_{|\tau|\geq \frac{\sqrt{3}}{2} R_\beta}
\frac{\dd\tau}{\tau^2} + \left\langle{\ell}/{k}\right\rangle^{1/2}
\int_{|\tau|\geq \frac{\sqrt{3}}{2}  R_\beta}
|\tau|^{-3/2}\,\dd\tau
\leq C_\beta,
\end{align*}
\textbf{Case2:} $ \left|{\ell}/{k}\right| >
{R_\beta}/{2}.$
We obtain
\begin{align*}
R
\leq&
\int_{\left\{
|\tau|\leq\left|{\ell}/{k}\right|
\right\}
\cup
\left\{
|\tau|\geq\left|{\ell}/{k}\right|
\right\}}
\frac{1}
{\tau^2+\left({\ell}/{k}\right)^2}\dd\tau\nn\\
& + \left\langle{\ell}/{k}\right\rangle^{1/2}
\int_{\left\{
|\tau|\leq\left|{\ell}/{k}\right|
\right\}
\cup
\left\{
|\tau|\geq\left|{\ell}/{k}\right|
\right\}}
{\left[
	\tau^2+\left({\ell}/{k}\right)^2
	\right]^{-3/4}}\dd\tau\nonumber\\
\leq&
C\left|{\ell}/{k}\right|^{-1} + C\left\langle{\ell}/{k}\right\rangle^{1/2}
\left|{\ell}/{k}\right|^{-1/2}
\leq C_\beta.
\end{align*}
Combining the two cases, we conclude that
\begin{align*}
\int_{t_1}^{t_2}
\left(
r^{-2}
+
\left\langle{\ell}/{k}\right\rangle^{1/2}r^{-3/2}
\right)\dd t
\leq C_\beta.
\end{align*}

Since $\partial_t\tau=-1$, for any exterior interval
$[t_1,t_2]$ on which $r\geq R_\beta$, we have
\begin{align*}
\left|
\log\frac{J_L(t_2)}{J_L(t_1)}
\right|
\leq
C_\beta
\int_{t_1}^{t_2}
\left(
r^{-2}
+
\left\langle{\ell}/{k}\right\rangle^{1/2}r^{-3/2}
\right)\dd t
\leq C_\beta.
\end{align*}
Consequently, $J_L(t_1)\sim_\beta J_L(t_2). $ This completes the proof of Proposition \ref{prop_far}.
\end{proof}

To bridge the exterior action $J_L(t)$ across the critical region $\{t\in\mathbb{R}: r(t)\leq R_\beta\}$, we introduce the  wave energy
\begin{align*}
\mathcal H(t)
=
\frac{1}{|k|}
\left(
|\partial_t\boldsymbol{{W}}|^2
+
\boldsymbol{{W}}^{*}\mathcal{A}_\beta(t)\boldsymbol{{W}}
\right).
\end{align*}
In the exterior region $r>0$, recalling from \eqref{lin86} and \eqref{lin52} that
\begin{align*}
\boldsymbol{{W}}=\mathcal{R}\boldsymbol{y},
\qquad
\partial_t\boldsymbol{{W}}
=
\mathcal{R}\partial_t \boldsymbol{y}+(\partial_t\mathcal{R})\boldsymbol{y},
\end{align*}
and
\begin{align*}
\mathcal{R}^{\top}\mathcal{A}_\beta \mathcal{R}
=
\Lambda^2_\omega(t)
=
\operatorname{diag}
\left(
\omega_s^2,\omega_f^2,\omega_a^2
\right),
\end{align*}
we may use the orthogonality of $\mathcal{R}$ to write
\begin{align*}
\mathcal H(t)
=
\frac{1}{|k|}
\left(
\left|\mathcal{R}^{\top}\partial_t\boldsymbol{{W}}\right|^2
+
(\mathcal{R}^{\top}\boldsymbol{{W}})^{*}
\Lambda^2_\omega
(\mathcal{R}^{\top}\boldsymbol{{W}})
\right).
\end{align*}
Setting
\begin{align*}
\boldsymbol{w}=\mathcal{R}^{\top}\partial_t\boldsymbol{{W}}=(w_s,w_f,w_a)^{\top},
\qquad
\boldsymbol{y}=\mathcal{R}^{\top}\boldsymbol{{W}}=(y_s,y_f,y_a)^{\top},
\end{align*}
we arrive at the modal decomposition
\begin{align}\label{lin159}
\mathcal H(t)
=
\frac{1}{|k|}
\sum_{j\in\{s,f,a\}}
\left(
|w_j|^2+\omega_j^2|y_j|^2
\right).
\end{align}

For $r\geq R_\beta \ge 4$, in view of Lemma \ref{le_sfa} and Lemma \ref{lem:adiabatic}, we have
\begin{align}\label{lin162}
J_L(t)
&\sim_\beta
\frac{|\partial_ty_s|^2}{|k|}
+
|k||y_s|^2
+
\left\langle{\ell}/{k}\right\rangle
\left(
\frac{|\partial_ty_f|^2}{|k|r}
+
|k|r|y_f|^2
\right)
+
\frac{|\partial_ty_a|^2}{|k|}
+
|k||y_a|^2,\nonumber\\
&\lesssim_\beta \frac{1}{|k|}
\left(
|\partial_ty_s|^2
+
|\partial_ty_f|^2
+
|\partial_ty_a|^2
\right)
+
\frac{1}{|k|}
\left(
\omega_s^2|y_s|^2
+
\omega_f^2|y_f|^2
+
\omega_a^2|y_a|^2
\right),\nonumber\\
&\lesssim_\beta \frac{1}{|k|}  |\partial_t \boldsymbol{y}|^2 + \frac{1}{|k|} \boldsymbol{{W}}^{*}\mathcal{A}_\beta\boldsymbol{{W}}.
\end{align}
From the relation $\partial_t \boldsymbol{y} = \boldsymbol{w} - \mathcal{C}\boldsymbol{y}$, we derive from \eqref{lin162} and Lemma~\ref{le_theta} that
\begin{align}\label{eq:BC}
    J_L(t) &\lesssim_\beta \frac{1}{|k|} |\boldsymbol{w}|^2 + \frac{\|\mathcal{C}\|^2}{|k|} |\boldsymbol{y}|^2 + \frac{1}{|k|} \boldsymbol{{W}}^{*}\mathcal{A}_\beta\boldsymbol{{W}}\nonumber\\
    &\lesssim_\beta \frac{1}{|k|} |\boldsymbol{w}|^2 + \frac{1}{|k|} \boldsymbol{{W}}^{*}\mathcal{A}_\beta\boldsymbol{{W}} = \mathcal H.
\end{align}

\begin{lemma}\label{le_critical}
Let $[t_1,t_2]$ be an interval such that $ r(t)\leq R_\beta$ for all $t\in[t_1,t_2].$ Then
\begin{align*}
\mathcal H(t_2)\sim_\beta\mathcal H(t_1).
\end{align*}
If the interval contains a time $t_0$ satisfying $ r(t_0)=R_\beta,$ then
\begin{align}\label{lin171}
\mathcal H(t_0)\sim_\beta J_L(t_0)
\end{align}
\end{lemma}

\begin{proof}
The first assertion follows from the estimates established above and
the two-dimensional energy argument. We omit the details.

On the boundary $ r(t_0)= R_\beta$,   it follows from \eqref{eq:BC}
\begin{align}\label{lin173}
J_L(t_0) \lesssim_\beta \mathcal H(t_0).
\end{align}
Next we only need to prove the other side of the inequality.
Since $ \partial_t\boldsymbol{{W}} = \mathcal{R}\left(\partial_t \boldsymbol{y}+\mathcal{C}\boldsymbol{y}\right),$ using  Lemma \ref{le_theta}, we have
\begin{align*}
\left|\partial_t  \boldsymbol{{W}}\right|^2
&=
\left|\partial_t\boldsymbol{y}+\mathcal{C}\boldsymbol{y}\right|^2
\leq
2\left|\partial_t\boldsymbol{y}\right|^2
+
2\left|\mathcal{C}\boldsymbol{y}\right|^2\nonumber\\
&\lesssim_\beta \left(
|\partial_ty_s|^2
+
|\partial_ty_a|^2
+
\left\langle{\ell}/{k}\right\rangle
|\partial_ty_f|^2
\right)+
C_\beta |k|^2
\left(
|y_s|^2
+
\left\langle{\ell}/{k}\right\rangle
|y_f|^2 + |y_a|^2\right)\nonumber\\
&\lesssim_\beta |k| J_L.
\end{align*}
On the other hand,
\begin{align*}
\boldsymbol{{W}}^{*}\mathcal{A}_\beta\boldsymbol{{W}}(t_0)
=
\boldsymbol{y}^{*}\Lambda^2_\omega(t_0)\boldsymbol{y}(t_0)
\leq
C_\beta |k|^2
\left(
|y_s|^2
+
\left\langle{\ell}/{k}\right\rangle
|y_f|^2
+
|y_a|^2
\right)(t_0) \le C_\beta |k|J_L(t_0).
\end{align*}
Combining the two estimates above,  we conclude that
\begin{align*}
\mathcal H(t_0)\leq C_\beta J_L(t_0).
\end{align*}
Together with \eqref{lin173}, we complete the proof of \eqref{lin171}.
\end{proof}

Define the interior and exterior regions by
\begin{align*}
\Omega_{\mathrm{in}}
=
\left\{
t\in\mathbb R:
r(t)<R_\beta
\right\},
\qquad
\Omega_{\mathrm{ex}}
=
\left\{
t\in\mathbb R:
r(t)\geq R_\beta
\right\}.
\end{align*}

If $ \left|{\ell}/{k}\right|\geq R_\beta,$ then $r(t)\geq R_\beta$ for every $t$, and hence the whole time axis belongs to the exterior region. In this case, the estimates follow directly from Proposition~\ref{prop_far}.

If $|\ell/k|<R_\beta$, let $ \tau_\beta
=
\left(
R_\beta^2-\left(\frac{\ell}{k}\right)^2
\right)^{1/2}.$
Then define
\begin{align*}
\mathcal E_+
=
\left\{
t\in\mathbb R:
\tau(t)\mathrel{\rev{>}}\tau_\beta
\right\},
\qquad
\mathcal E_-
=
\left\{
t\in\mathbb R:
\tau(t) < -\tau_\beta
\right\},
\end{align*}
and
\begin{align*}
\Gamma_{\pm}=\left\{
t\in\mathbb R:
\tau(t)=\pm \tau_\beta
\right\}.
\end{align*}
If an endpoint lies on $\Gamma_+$ or $\Gamma_-$, we use the interface comparison at that endpoint.
According to the location of the initial
frequency and its subsequent evolution,
there are six possible transition patterns:
\begin{align*}
\begin{aligned}
&(1): \mathcal E_+\longrightarrow\mathcal E_+,
\\
&(2):\mathcal E_+\longrightarrow \Gamma_+
\longrightarrow \Omega_{\mathrm{in}},
\\
&(3):\mathcal E_+\longrightarrow \Gamma_+
\longrightarrow \Omega_{\mathrm{in}}\longrightarrow \Gamma_-
\longrightarrow\mathcal E_-,
\\
&(4):\Omega_{\mathrm{in}}\longrightarrow \Omega_{\mathrm{in}},
\\
&(5):\Omega_{\mathrm{in}}\longrightarrow \Gamma_-
\longrightarrow\mathcal E_-,
\\
&(6):\mathcal E_-\longrightarrow\mathcal E_-.
\end{aligned}
\end{align*}
For notational simplicity, we define
\begin{align*}
\mathcal E_{k,\eta,\ell}^2
=
|N_{\mathrm{in}}|^2
+
|\boldsymbol{V}_{\mathrm{in}}|^2
+
|\boldsymbol{H}_{\mathrm{in}}|^2
\end{align*}

\begin{proposition}\label{prop_far_crit}
	Let $k\neq 0$, $\eta\in\mathbb R$, and
	$\ell\in\mathbb Z$. Then, for all $t\geq 0$, the following estimates hold:
	\begin{align*}
	J_L(t)\sim_\beta I_L
	\leq
	\frac{C_\beta}{|k|}
	\mathcal E^2_{k,\eta,\ell},
	\qquad r\geq R_\beta,
	\end{align*}
	and
	\begin{align*}
	\mathcal H(t)\leq
	\frac{C_\beta}{|k|}
	\mathcal E^2_{k,\eta,\ell},
	\qquad r<R_\beta.
	\end{align*}
	Here $C_\beta>0$ denotes a constant
	depending only on $\beta$.
\end{proposition}

\begin{proof}
	The argument is analogous to that in the
	two-dimensional setting. We therefore
	only explain how the estimates in the
	exterior and critical regions are combined.

	Throughout the proof, $t_\pm$ denote
	the corresponding transition times,
	whenever they occur.
	
	\medskip
	\noindent
	\textit{Case 1:
		$\mathcal E_+\to\mathcal E_+$.}
	The exterior energy estimate Proposition \ref{prop_far} directly gives $
	J_L(t)
	\lesssim_\beta J_L(0). $
	
	\medskip
	\noindent
	\textit{Case 2:
		$\mathcal E_+\to \Gamma_+ \to \Omega_{\mathrm{in}}$.}
	Combining the energy estimate  in the
	critical region Lemma \ref{le_critical}  with the equivalence
	of the energies at $t_+$, we obtain
	$$
	\mathcal{H}(t)
	\lesssim_\beta \mathcal{H}(t_+)
	\sim_\beta J_L(t_+) \lesssim_\beta J_L(0).
	$$
	
	\medskip
	\noindent
	\textit{Case 3:
		$\mathcal E_+\to\Gamma_+\to \Omega_{\mathrm{in}}
		\to \Gamma_-\to \mathcal E_-$.}
	Applying the exterior and critical
	energy estimates Proposition \ref{prop_far} and Lemma \ref{le_critical}, together
	with the equivalence at the two
	transition times, yields
	$$
	J_L(t)\lesssim_\beta J_L(t_-)
	\sim_\beta \mathcal{H}(t_-)\lesssim_\beta \mathcal{H}(t_+)
	\sim_\beta J_L(t_+)\lesssim_\beta J_L(0).$$
	
	\medskip
	\noindent
	\textit{Case 4: $\Omega_{\mathrm{in}}\to \Omega_{\mathrm{in}}$.}
	The critical-region estimate Lemma \ref{le_critical} implies $
	\mathcal{H}(t)\lesssim_\beta \mathcal{H}(0).$
	
	\medskip
	\noindent
	\textit{Case 5:
		$\Omega_{\mathrm{in}}\to \Gamma_-\to\mathcal E_-$.}
	Using the exterior energy estimate
	and the equivalence at $t_-$, we find
	$$
	J_L(t)
	\lesssim_\beta J_L(t_-)
	\sim_\beta \mathcal{H}(t_-) \lesssim_\beta \mathcal{H}(0).$$
	
	\medskip
	\noindent
	\textit{Case 6:
		$\mathcal E_-\to\mathcal E_-$.}
	The exterior energy estimate Proposition \ref{prop_far} gives $
	J_L(t)
	\lesssim_\beta J_L(0).$
	
	The preceding estimates cover all
	possible transitions between the
	exterior and critical regions.
	Combining them with the corresponding
	initial-data bounds completes the proof.
\end{proof}

\begin{corollary}\label{cor_ysfa}
Let $k\neq 0$, $\eta\in\mathbb R$, and
$\ell\in\mathbb Z$. Then, for all $t\geq 0$, the following estimates hold in the exterior region $r\geq R_\beta$:
\begin{align}\label{lin203}
|y_s|
\leq
C_\beta |k|^{-1} \mathcal E_{k,\eta,\ell},
\qquad
|y_f|
\leq
C_\beta |k|^{-1}
\left\langle{\ell}/{k}\right\rangle^{-1/2}
r^{-1/2}\mathcal E_{k,\eta,\ell},
\qquad
|y_a|
\leq
C_\beta|k|^{-1}\mathcal E_{k,\eta,\ell}.
\end{align}
and
\begin{align}\label{lin202}
|\partial_ty_s|
\leq
C_\beta \mathcal E_{k,\eta,\ell},
\qquad
|\partial_ty_f|
\leq
C_\beta
\left\langle{\ell}/{k}\right\rangle^{-1/2}
r^{1/2}\mathcal E_{k,\eta,\ell},
\qquad
|\partial_ty_a|
\leq
C_\beta \mathcal E_{k,\eta,\ell},
\end{align}
\end{corollary}

\begin{proof}
For $r\geq R_\beta$, the frequency estimates
\begin{align*}
\omega_s\sim |k|,
\qquad
\omega_f\sim |k|r,
\qquad
\omega_a\sim |k|
\end{align*}
and
\begin{align*}
\omega_s|y_s|^2
+
\left\langle{\ell}/{k}\right\rangle
\omega_f|y_f|^2
+
\omega_a|y_a|^2
\lesssim
J_L
\end{align*}
together with Proposition \ref{prop_far_crit} imply \eqref{lin203}.

For \eqref{lin202}, using Proposition \ref{prop_far_crit} and Lemma \ref{le_sfa} gives \eqref{lin202}. This proves the corollary.
\end{proof}

\begin{lemma}\label{le_original_zeta}
Let $k\neq 0$, $\eta\in\mathbb R$, and
$\ell\in\mathbb Z$, we have
\begin{align}\label{lin209}
|{W}^1|+|{W}^3|
\leq
\frac{C_\beta}{|k|}\mathcal E_{k,\eta,\ell},\qquad
|{W}^2|\leq \frac{C_\beta}{|k|} \left(\left\langle{\ell}/{k}\right\rangle^{-1/2}{(1+r^2)}^{-1/4} + |{\ell}/{k}| (1+r^2)^{-1/2}\right)\mathcal E_{k,\eta,\ell},
\end{align}
\begin{align}\label{lin210}
|\partial_t {W}^1| \leq
C_\beta  \mathcal E_{k,\eta,\ell},\qquad
|\partial_t {W}^2| \leq C_\beta
\left\langle{\ell}/{k}\right\rangle^{-1/2}
{(1+r^2)}^{1/4}\mathcal E_{k,\eta,\ell},\qquad |\partial_t {W}^3| \leq
C_\beta  \mathcal E_{k,\eta,\ell}.
\end{align}
\end{lemma}

\begin{proof}
We distinguish two cases.

\textbf{Case 1: $r<R_\beta$.}
By Proposition \ref{prop_far_crit}
\begin{align}\label{lin212}
|\partial_t \boldsymbol{{W}}|+|k||\boldsymbol{{W}}|
\leq C_\beta\mathcal E_{k,\eta,\ell}.
\end{align}
Since $ 1\le \left\langle {\ell}/{k}\right\rangle \le(1+r^2)^{1/2} \le  \sqrt{1+R_\beta^2}$, we have
\begin{align}\label{lin213}
\left\langle {\ell}/{k}\right\rangle^{-1/2} {(1+r^2)}^{-1/4} \ge \left( 1+R_\beta^2\right)^{-1/2},\qquad \left\langle {\ell}/{k}\right\rangle^{-1/2} {(1+r^2)}^{1/4} \ge 1.
\end{align}
Thus,\eqref{lin209}--\eqref{lin210} follow directly from
\eqref{lin212}--\eqref{lin213}.

\vskip .1in
\textbf{Case 2: $r\geq R_\beta$.}
Since
$
\boldsymbol{w}=\mathcal{R}^{\top} \partial_t \boldsymbol{{W}},
$
$\boldsymbol{{W}}=\mathcal{R} \boldsymbol{y},
$
we have
\begin{align*}
\boldsymbol{w}=\partial_t \boldsymbol{y}+\mathcal{C}\boldsymbol{y}.
\end{align*}
Writing $\boldsymbol{w}=(w_s,w_f,w_a)^{\top}$, we obtain
\begin{align*}
\left\{
\begin{aligned}
w_s
&=
\partial_ty_s
-
(\partial_t\theta)y_f
-
\frac{\ell}{kr^2}\sin\theta\,y_a,\\
w_f
&=
\partial_ty_f
+
(\partial_t\theta)y_s
-
\frac{\ell}{kr^2}\cos\theta\,y_a,\\
w_a
&=
\partial_ty_a
+
\frac{\ell}{kr^2}\sin\theta\,y_s
+
\frac{\ell}{kr^2}\cos\theta\,y_f.
\end{aligned}
\right.
\end{align*}

By Lemma \ref{le_theta} and Corollary \ref{cor_ysfa}
\begin{align}\label{lin220}
\left\{
\begin{aligned}
|w_s|
&\leq C_\beta \mathcal{E}_{k,\eta,\ell} \left( 1+ |k|^{-1} \left\langle{\ell}/{k}\right\rangle^{-1/2}
r^{-5/2} +  |k|^{-2} r^{-3}|\ell|\right)
\le C_\beta\mathcal E_{k,\eta,\ell},\\
|w_f|
&\le C_\beta \mathcal{E}_{k,\eta,\ell} \left(   \left\langle{\ell}/{k}\right\rangle^{-1/2}
r^{1/2} + |k|^{-1} r^{-2} + |k|^{-2}    r^{-2}|\ell|\right) \le
C_\beta
\left\langle{\ell}/{k}\right\rangle^{-1/2}
r^{1/2}\mathcal E_{k,\eta,\ell},\\
|w_a|
&\leq C_\beta \mathcal{E}_{k,\eta,\ell} \left( 1+   |k|^{-2} r^{-3}|\ell| + |k|^{-2} |\ell| \left\langle{\ell}/{k}\right\rangle^{-1/2}
r^{-5/2} \right)
\le C_\beta\mathcal E_{k,\eta,\ell}.
\end{aligned}
\right.
\end{align}
The identity $\boldsymbol{W}=\mathcal R\boldsymbol y$ gives
\begin{align}\label{lin226}
\left\{
\begin{aligned}
{W}^1
&=
\cos\theta\,y_s-\sin\theta\,y_f,\\
{W}^2
&=
\frac{\tau}{r}
\left(
\sin\theta\,y_s+\cos\theta\,y_f
\right)
-
\frac{\ell}{kr}y_a,\\
{W}^3
&=
\frac{\ell}{kr}
\left(
\sin\theta\,y_s+\cos\theta\,y_f
\right)
+
\frac{\tau}{r}y_a.
\end{aligned}
\right.
\end{align}

Using the estimates in Corollary \ref{cor_ysfa}, we obtain
\begin{align*}
\left\{
\begin{aligned}
|k||{W}^1|
&\leq
|k||y_s|
+
|k|r^{-1}|y_f|
\leq
C_\beta\mathcal E_{k,\eta,\ell}.\\
|k||{W}^2|
&\leq
|k|\frac{|\tau|}{r}
\left(
|\sin\theta||y_s|
+
|\cos\theta||y_f|
\right)
+
\rev{|k|}\frac{|{\ell}/{k}|}{r}|y_a|\\
&\leq
C_\beta
\left(
\left\langle{\ell}/{k}\right\rangle^{-1/2}r^{-1/2}
+
\left|{\ell}/{k}\right|r^{-1}
\right)
\mathcal E_{k,\eta,\ell},\\
|k||{W}^3|
&\leq
|k|\frac{|{\ell}/{k}|}{r}
\left(
|\sin\theta||y_s|
+
|\cos\theta||y_f|
\right)
+
|k|\frac{|\tau|}{r}|y_a|\\
&\leq
C_\beta\mathcal E_{k,\eta,\ell}.
\end{aligned}
\right.
\end{align*}
Since $ r \ge R_\beta$, we have $ r \sim_\beta (1+r^2)^{1/2}$, which proves \eqref{lin209}.

It remains to prove \eqref{lin210}. Since $ \partial_t\boldsymbol{{W}}=w_s e_s+w_f e_f+w_a e_a,$ we have
\begin{align*}
\left\{
\begin{aligned}
\partial_t {W}^1&=\cos\theta\,w_s-\sin\theta\,w_f,\\
\partial_t{W}^2&=\frac{\tau}{r}\left(\sin\theta\,w_s+\cos\theta\,w_f\right)-\frac{\ell}{kr}w_a,\\
\partial_t{W}^3&=\frac{\ell}{kr}\left(\sin\theta\,w_s+\cos\theta\,w_f\right)+\frac{\tau}{r}w_a.
\end{aligned}
\right.
\end{align*}

Consequently, by \eqref{lin220}
\begin{align*}
\left\{
\begin{aligned}
|\partial_t{W}^1|
&\leq C_\beta\left(1+\left\langle{\ell}/{k}\right\rangle^{-1/2}r^{-1/2}\right)\mathcal E_{k,\eta,\ell} \leq C_\beta\mathcal E_{k,\eta,\ell},\\
|\partial_t{W}^2|
&\leq C_\beta \left(1+\left\langle{\ell}/{k}\right\rangle^{-1/2} r^{1/2}+  r^{-1} \right)\mathcal E_{k,\eta,\ell}\leq C_\beta\left\langle{\ell}/{k}\right\rangle^{-1/2}
r^{1/2}\mathcal E_{k,\eta,\ell},\\
|\partial_t{W}^3|
&\leq
C_\beta
\left(1+ r^{-1}+\left|{\ell}/{k}\right|\left\langle{\ell}/{k}\right\rangle^{-1/2}
r^{-1/2}\right)\mathcal E_{k,\eta,\ell} \leq C_\beta\mathcal E_{k,\eta,\ell}.
\end{aligned}
\right.
\end{align*}
This completes the proof.
\end{proof}

\subsection{Completion of the proof of Theorem~\ref{dingli3}}
Throughout this subsection, we restrict our attention to the nonzero streamwise modes $k \neq 0$. Recalling \eqref{lin13}, we reconstruct the velocity components via
\begin{align}\label{lin239}
V^1=\partial_t{W}^1-{W}^2,
\qquad
V^2=\partial_t{W}^2,
\qquad
V^3=\partial_t{W}^3.
\end{align}
For $V^1$ and $V^3$, Lemma~\ref{le_original_zeta}  yields
\begin{align}\label{lin240}
|V^1|+|V^3|&\leq|\partial_t{W}^1|+|\partial_t{W}^3|+|{W}^2|\leq C_\beta\mathcal E_{k,\eta,\ell},
\end{align}
and similarly, for the vertical component $V^2$,
\begin{align}\label{lin241}
|V^2| \leq |\partial_t{W}^2| \leq C_\beta \left\langle{\ell}/{k}\right\rangle^{-1/2} {(1+r^2)}^{1/4}\mathcal E_{k,\eta,\ell}.
\end{align}

By the Hodge decomposition, the irrotational part of the velocity in Fourier space is given by
\begin{align*}
\left\{
\begin{aligned}
\widehat{(\mathbb{Q} \boldsymbol{V})^1}&=\frac{V^1+\tau V^2+{\ell}/{k}V^3}{1+r^2},\\
\widehat{(\mathbb{Q} \boldsymbol{V})^2}&=\tau\widehat{(\mathbb{Q} \boldsymbol{V})^1},\\
\widehat{(\mathbb{Q} \boldsymbol{V})^3}&=\frac{\ell}{k}\widehat{(\mathbb{Q} \boldsymbol{V})^1}.
\end{aligned}
\right.
\end{align*}
Combining \eqref{lin239}--\eqref{lin241} with the elementary bound $ \left\langle {\ell}/{k} \right\rangle \le (1+r^2)^{1/2}$, we estimate $ \widehat{(\mathbb{Q} \boldsymbol{V})^1}$ as
\begin{align}\label{QV1}
\left|\widehat{(\mathbb{Q} \boldsymbol{V})^1}\right| &\leq C_\beta \left(\frac{1+\left|{\ell}/{k}\right|}{1+r^2}+\frac{|\tau|}{1+r^2}\left\langle{\ell}/{k}\right\rangle^{-1/2}
{(1+r^2)}^{1/4}\right) \mathcal E_{k,\eta,\ell}\nn\\
&\le C_\beta\left\langle{\ell}/{k}\right\rangle^{-1/2}{(1+r^2)}^{-1/4}\mathcal E_{k,\eta,\ell}.
\end{align}
Consequently, the remaining two irrotational components $ \widehat{(\mathbb{Q} \boldsymbol{V})^2}$ and $ \widehat{(\mathbb{Q} \boldsymbol{V})^3}$ satisfy
\begin{align}
\left|\widehat{(\mathbb{Q} \boldsymbol{V})^2}\right| &\leq C_\beta \left\langle{\ell}/{k}\right\rangle^{-1/2}
{(1+r^2)}^{1/4} \mathcal E_{k,\eta,\ell},\label{QV2}\\
\left|\widehat{(\mathbb{Q} \boldsymbol{V})^3}\right|
&\leq C_\beta\left|{\ell}/{k}\right|\left\langle{\ell}/{k}\right\rangle^{-1/2}{(1+r^2)}^{-1/4}\mathcal E_{k,\eta,\ell}\leq C_\beta\mathcal E_{k,\eta,\ell}.\label{QV3}
\end{align}
Turning to the solenoidal part of the velocity, we use the relation $\widehat{(\mathbb{P} \boldsymbol{V})^2} = V^2 - \widehat{(\mathbb{Q} \boldsymbol{V})^2}$ together with \eqref{lin240}--\eqref{lin241} and $\left\langle{\ell}/{k}\right\rangle \le (1+r^2)^{1/2}$ to deduce
\begin{align*}
	\left|\widehat{(\mathbb{P} \boldsymbol{V})^2}\right|&=\left|\frac{-\tau V^1+\left(1+\left({k}^{-1}\ell\right)^2\right)V^2-{k}^{-1}\ell\tau V^3}{1+r^2}\right|\\
	&\le C_\beta \left[
	\frac{|\tau|\left(1+\left|{\ell}/{k}\right|\right)}{1+r^2}+\left\langle{\ell}/{k}\right\rangle^{3/2}(1+r^2)^{-3/4}\right]\mathcal E_{k,\eta,\ell}\\
	&\le C_\beta \frac{\left\langle{\ell}/{k}\right\rangle}{(1+r^2)^{1/2}} \mathcal{E}_{k,\eta,\ell}.
\end{align*}

The horizontal and spanwise solenoidal components are recovered via
\begin{align*}
\widehat{(\mathbb{P} \boldsymbol{V})^1}
=
\widehat{V^1}-\widehat{(\mathbb{Q} \boldsymbol{V})^1},
\qquad
\widehat{(\mathbb{P} \boldsymbol{V})^3}
=
V^3-\widehat{(\mathbb{Q} \boldsymbol{V})^3}.
\end{align*}
Invoking the bounds for $V^1, V^3$ and $ \widehat{(\mathbb{Q} \boldsymbol{V})^1}, \widehat{(\mathbb{Q} \boldsymbol{V})^3}$ established above, we obtain
\begin{align}\label{lin253}
\left|\widehat{(\mathbb{P} \boldsymbol{V})^1}\right|
+
\left|\widehat{(\mathbb{P} \boldsymbol{V})^3}\right|
\leq
C_\beta\mathcal E_{k,\eta,\ell}.
\end{align}

Finally, the magnetic perturbation $\boldsymbol{H}$ and density perturbation $N$ are expressed directly in terms of $\boldsymbol{{W}}$ as
\begin{align}\label{lin254}
H^1=-\mathrm{i}k\beta\left(\tau {W}^2+{\ell}/{k}{W}^3\right),\qquad
H^2=\mathrm{i}k\beta{W}^2,\qquad H^3=\mathrm{i}k\beta{W}^3,
\end{align}
and
\begin{align*}
N
=
-\mathrm{i}k
\left(
{W}^1+\tau{W}^2+{k}^{-1}\ell{W}^3
\right).
\end{align*}
Applying Lemma~\ref{le_original_zeta} yields
\begin{align}\label{B2}
	\left|H^2\right| \le C_\beta  \left(\left\langle{\ell}/{k}\right\rangle^{-1/2}{(1+r^2)}^{-1/4} + |{k}^{-1}\ell| {(1+r^2)^{-1/2}}\right)\mathcal E_{k,\eta,\ell}
\end{align}
as well as $ |H^3|\leq C_\beta\mathcal E_{k,\eta,\ell}.$ Combining this last bound with \eqref{lin253} and Plancherel's theorem, we arrive at
\begin{align}\label{lin260}
\left\|\left( (\mathbb{P} \boldsymbol{V})^1, (\mathbb{P} \boldsymbol{V})^3,H^3\right)_{\neq}\right\|_{L^2} \sim \left\|\left(\widehat{(\mathbb{P} \boldsymbol{V})^1},\widehat{(\mathbb{P} \boldsymbol{V})^3},H^3\right)\right\|_{L^2_{k \neq 0, \eta,\ell}}\lesssim \left\|(n_{\mathrm{in}},\boldsymbol{v}_{\mathrm{in}},\boldsymbol{b}_{\mathrm{in}})_{\neq}\right\|_{L^2}.
\end{align}

\begin{lemma}\label{le_NB1}
	For all $k\neq 0$, $\eta\in\mathbb R$, and
	$\ell\in\mathbb Z$, we have
	\begin{align*}
		\left| N\right| + \left|H^1\right| \le C_\beta \left\langle{\ell}/{k}\right\rangle^{-1/2} {(1+r^2)}^{1/4} \mathcal E_{k,\eta,\ell}.
	\end{align*}
	\begin{proof}
		\textbf{Case 1:} $ r < R_\beta$. Recalling the definitions of $N$ and $\boldsymbol{H}$ together with \eqref{lin21}, we write
		\begin{align*}
			\mathcal H(t) = \frac{1}{|k|} \left( \left|\partial_t \boldsymbol{{W}}\right|^2 + \left| N\right|^2 + \left|\boldsymbol{H}\right|^2\right)
		\end{align*}
		and invoke Proposition~\ref{prop_far_crit} to deduce
		\begin{align*}
			\left| N\right| + \left|H^1\right| \le C_\beta \mathcal E_{k,\eta,\ell} \le C_\beta \left\langle{\ell}/{k}\right\rangle^{-1/2} {(1+r^2)}^{1/4} \mathcal E_{k,\eta,\ell}.
		\end{align*}

		\textbf{Case 2:} $ r \ge R_\beta$. Combining \eqref{lin254} and \eqref{lin226} with Corollary~\ref{cor_ysfa}, we obtain
		\begin{align*}
			\left| H^1\right| =& \left| k\beta r \left( \sin \theta y_s + \cos \theta y_f\right)\right| \nn\\
\le& C_\beta r\left( r^{-1} + \left\langle{\ell}/{k}\right\rangle^{-1/2} r^{-1/2} \right) \mathcal{E}_{k,\eta,\ell}\nn\\
 \le& C_\beta \left\langle{\ell}/{k}\right\rangle^{-1/2} {(1+r^2)}^{1/4}  \mathcal{E}_{k,\eta,\ell}
		\end{align*}
		As for $N$, using the relation $ N = -\mathrm{i}k\left( {W}^1 - \frac{1}{\mathrm{i} k \beta} H^1\right)$, the preceding bound on $H^1$, and Lemma~\ref{le_original_zeta}, we find
		\begin{align*}
			\left|N\right| \le C_\beta \left(|k| |{W}^1| + |H^1|\right) \le C_\beta \left\langle{\ell}/{k}\right\rangle^{-1/2} {(1+r^2)}^{1/4}  \mathcal{E}_{k,\eta,\ell},
		\end{align*}
		where we have used the estimate $ 1 \lesssim_\beta \left\langle{\ell}/{k}\right\rangle^{-1/2} {(1+r^2)}^{1/4}.$
			
		Combining the two cases above completes the proof.
	\end{proof}
\end{lemma}

Next, observe that for $ k \neq 0$,
\begin{align}\label{fact1}
	\frac{\langle t\rangle\left\langle{\ell}/{k}\right\rangle}{(1+r^2)^{1/2}} &\le C \left( \frac{\left(1+\left|{k}^{-1}{\eta}\right|\right) \left\langle{\ell}/{k}\right\rangle}{{(1+r^2)^{1/2}}} + \frac{|\tau| \left\langle{\ell}/{k}\right\rangle}{{(1+r^2)^{1/2}}}\right) \le C \left( 1+\left|{k}^{-1}{\eta}\right| + \left\langle{\ell}/{k}\right\rangle\right)\nonumber\\
	& \le C \left( 1+ |\eta| + |\ell|\right).
\end{align}
Since $\langle\ell/k\rangle/\sqrt{1+r^2}\le1$, the second term in
\eqref{B2} is bounded by the square root of this ratio. Thus \eqref{fact1} gives
\begin{align*}
\frac{1+|\ell/k|}{\langle\ell/k\rangle^{1/2}(1+r^2)^{1/4}}
+\frac{|\ell/k|}{\sqrt{1+r^2}}
\le 3\left(\frac{\langle\ell/k\rangle}{\sqrt{1+r^2}}\right)^{1/2} \lesssim \langle t\rangle^{-1/2}(1+|\eta|+|\ell|)^{1/2}.
\end{align*}
Combining this inequality with \eqref{QV1}, \eqref{QV3}, and \eqref{B2}, and applying Plancherel's theorem, we obtain
\begin{align}\label{lin266}
 \left\|
\left(
(\mathbb{Q} \boldsymbol{V})^1,
(\mathbb{Q} \boldsymbol{V})^3,
H^2
\right)_{\neq}
\right\|_{L^2} \sim \left\|
\left(
\widehat{(\mathbb{Q} \boldsymbol{V})^1},
\widehat{(\mathbb{Q} \boldsymbol{V})^3},
\widehat{H^2}
\right)
\right\|_{L^2_{k \neq 0, \eta,\ell}}
\lesssim
\left\langle t\right\rangle^{-1/2}
\left\|
(n_{\mathrm{in}},\boldsymbol{v}_{\mathrm{in}},\boldsymbol{b}_{\mathrm{in}})_{\neq}
\right\|_{\rev{H^{1/2}}}.
\end{align}
Moreover, \eqref{QV2} and Lemma~\ref{le_NB1} yield
\begin{align*}
	\left|\widehat{(\mathbb{Q} \boldsymbol{V})^2}\right| + \left| \widehat{N}\right| + \left|\widehat{H^1}\right|  \leq C_\beta \left\langle{\ell}/{k}\right\rangle^{-1/2}
	{(1+r^2)}^{1/4} \mathcal E_{k,\eta,\ell}
\end{align*}
which, together with the bound $ (1+r^2)^{1/2} \lesssim \langle t \rangle \left( 1+\left|{\eta}/{k}\right| + \left|{\ell}/{k}\right|   \right) \lesssim \langle t \rangle \left( 1+ |\eta| + |\ell|\right)$, implies
\begin{align}\label{lin269}
\left\|\left(  (\mathbb{Q} \boldsymbol{V})^2 ,H^1,N\right)_{\neq}\right\|_{L^2} \sim \left\|\left( \widehat{(\mathbb{Q} \boldsymbol{V})^2},\widehat{H^1},\widehat{N}\right)\right\|_{L^2_{k \neq 0, \eta,\ell}}\lesssim \left\langle t\right\rangle^{1/2}\left\|(n_{\mathrm{in}},\boldsymbol{v}_{\mathrm{in}},\boldsymbol{b}_{\mathrm{in}})_{\neq}\right\|_{H^{1/2}}.
\end{align}
Finally, for $ (\mathbb{P} \boldsymbol{V})^2$, combining \eqref{fact1} with Plancherel's theorem gives
\begin{align}\label{lin267}
\left\| (\mathbb{P} \boldsymbol{V})^2_{\neq} \right\|_{L^2} \sim \left\|\widehat{(\mathbb{P} \boldsymbol{V})^2}\right\|_{L^2_{k \neq 0, \eta,\ell}} \leq C_\beta \left\langle t\right\rangle^{-1}\left\|(n_{\mathrm{in}},\boldsymbol{v}_{\mathrm{in}},\boldsymbol{b}_{\mathrm{in}})_{\neq}\right\|_{H^1}.
\end{align}
For the two remaining bounds, Lemma~\ref{le_original_zeta} gives
\[
 |N-\beta^{-1}H^1|=|k||W^1|\le C_\beta\mathcal E_{k,\eta,\ell}.
\]
Moreover, \eqref{lin241} gives the same bound for $V^2$ as \eqref{QV2}
does for the vertical irrotational velocity. Applying Plancherel's theorem
and using the same weight estimate as in \eqref{lin269}, we obtain
\begin{align*}
 \|n_{\neq}(t)-\beta^{-1}b^1_{\neq}(t)\|_{L^2}
 &\le C_\beta\|\mathcal U_{\mathrm{in},\neq}\|_{L^2},\\
 \|v^2_{\neq}(t)\|_{L^2}
 &\le C_\beta\langle t\rangle^{1/2}\|\mathcal U_{\mathrm{in},\neq}\|_{H^{1/2}}.
\end{align*}
Combining these estimates with \eqref{lin260}, \eqref{lin266}, \eqref{lin269}, and \eqref{lin267} completes the proof of Theorem~\ref{dingli3}.
\hfill $\square$

\bigskip

\section{Proof of Theorem~\ref{dingli4}:  Viscous and resistive three-dimensional
compressible MHD}
\label{sec:3d}

\subsection{Linearized equations and the good unknowns}\label{subsec:3d-good}

In analogy with the two-dimensional vorticity--current formulation in Section~\ref{sec:2d}, we separate the compressible acoustic modes from the solenoidal Alfv\'en--vorticity waves in three dimensions by introducing
\begin{align*}
D=\operatorname{div}_L\boldsymbol{V},
\qquad
\boldsymbol{\Omega}=\Delta_L\boldsymbol{V}-\nabla_LD,
\qquad
\boldsymbol{J}=\Delta_L\boldsymbol{H}.
\end{align*}
By construction, both $\boldsymbol{\Omega}=-\operatorname{curl}_L^2 \boldsymbol{V}$ and $\boldsymbol{J}=-\operatorname{curl}_L^2 \boldsymbol{H}$ are divergence-free in the sheared coordinates: $\operatorname{div}_L\boldsymbol{\Omega}=\operatorname{div}_L\boldsymbol{J}=0$. In terms of $(N,D,\boldsymbol{\Omega},\boldsymbol{J})$, the linearized system in sheared coordinates takes the form
\begin{align*}
\begin{cases}
\partial_t N+D=0,\\[2mm]
\partial_tD
+2\partial_XV^2
+\Delta_LN
-2\nu\Delta_LD
+\beta\Delta_LH^1
=0,\\[2mm]
\partial_t \boldsymbol{\Omega} +\boldsymbol{\Omega}^2 e_1
+ \begin{pmatrix} \partial_Y^L D \\ -\partial_X D \\ 0 \end{pmatrix}
+2\partial_X\partial_Y^L\boldsymbol{V}
-2\partial_X \nabla_L V^2
-\nu\Delta_L\boldsymbol{\Omega}
-\beta\partial_X \boldsymbol{J}
=0,\\[2mm]
\partial_t \boldsymbol{J}
+2\partial_X\partial_Y^L \boldsymbol{H}
-\boldsymbol{J}^2 e_1
-\beta\partial_X\Delta_L\boldsymbol{V}
+\beta(\Delta_LD) e_1
-\nu\Delta_L\boldsymbol{J}
=0.
\end{cases}
\end{align*}

To eliminate the leading-order compressible coupling $( \partial_Y^L D, -\partial_X D, 0)^{\top}$ and the viscous coupling $-\nu\Delta_L D$ in the $\boldsymbol{\Omega}$-equation, we introduce the differential operator
\begin{align*}
\nabla_L^{\top}=(-\partial_Y^L,\partial_X,0)^{\top}
\end{align*}
and define the good unknowns
\begin{align*}
N_\nu=N-\nu D,\qquad \boldsymbol{\Omega}_\nu=\boldsymbol{\Omega}+\nabla_L^{\top}N_\nu.
\end{align*}
Since $\operatorname{div}_L\nabla_L^{\top}=0$, the modified rotational field $\boldsymbol{\Omega}_\nu$ remains divergence-free ($\operatorname{div}_L\boldsymbol{\Omega}_\nu=0$). Using the equations for $N$ and $D$, we find that $N_\nu$ satisfies
\begin{align*}
\partial_t N_\nu
=
-D+2\nu\partial_X V^2
+\nu\Delta_LN
-2\nu^2 \Delta_LD
+\nu\beta\Delta_LH^1.
\end{align*}
Moreover, the commutator identity $\partial_t(\nabla_L^{\top}f)=\nabla_L^{\top}\partial_tf+(\partial_X f)e_1$ implies
\begin{align*}
\partial_t\boldsymbol{\Omega}_\nu
=
\partial_t\boldsymbol{\Omega}+\nabla_L^{\top}\partial_tN_\nu
+(\partial_X N_\nu)e_1.
\end{align*}
Substituting the equations for $\boldsymbol{\Omega}$ and $N_\nu$ into this relation, we see that the term $-\nabla_L^{\top}D$ cancels out, leaving
\begin{align*}
\partial_t \boldsymbol{\Omega}_\nu-\nu\Delta_L\boldsymbol{\Omega}_\nu-\beta\partial_X \boldsymbol{J}
=
\mathcal{R}_{\boldsymbol{\Omega}_\nu},
\end{align*}
with the remainder
\begin{align*}
\mathcal{R}_{\boldsymbol{\Omega}_\nu}
=
\bigl(-\boldsymbol{\Omega}_\nu^2+2\partial_X N_\nu\bigr)e_1
-2\partial_X \partial_Y^L \boldsymbol{V}
+2\partial_X \nabla_LV^2
+2\nu \nabla_L^{\top} \partial_X V^2
-\nu^2 \nabla_L^{\top}  \Delta_L D
+\nu\beta \nabla_L^{\top} \Delta_L H^1.
\end{align*}
Meanwhile, substituting $\Delta_L \boldsymbol{V} = \boldsymbol{\Omega}_\nu - \nabla_L^{\top}N_\nu + \nabla_L D$ into the $\boldsymbol{J}$-equation gives
\begin{align*}
\partial_t\boldsymbol{J}-\nu \Delta_L\boldsymbol{J}-\beta\partial_X \boldsymbol{\Omega}_\nu
=
\mathcal{R}_{\boldsymbol{J}},
\end{align*}
where
\begin{align*}
\mathcal{R}_{\boldsymbol{J}}
=
-2\partial_X \partial_Y^L \Delta_L^{-1}\boldsymbol{J}
+\boldsymbol{J}^2 e_1
-\beta\partial_X\nabla_L^{\top} N_\nu
+\beta\partial_X\nabla_L D
-\beta(\Delta_LD) e_1.
\end{align*}

We now take the Fourier transform in $(X,Y,Z)$ with dual variables $(k,\eta,\ell)\in\mathbb{Z}\times\mathbb{R}\times\mathbb{Z}$. Restricting attention to the nonzero streamwise modes ($k\neq0$) and omitting the Fourier hats as in the previous sections, we set
\begin{align*}
{\boldsymbol{\zeta}}=(k,q,\ell)^{\top},\qquad
{\boldsymbol{\zeta}}_\bot=(-q,k,0)^{\top},\qquad
p=|{\boldsymbol{\zeta}}|^2=k^2+q^2+\ell^2,
\end{align*}
so that $\widehat{\nabla_L f}=\ii{\boldsymbol{\zeta}} f$, $\widehat{\nabla_L^{\top}f}=\ii {\boldsymbol{\zeta}}_\bot f$, and ${\boldsymbol{\zeta}}\cdot {\boldsymbol{\zeta}}_\bot=0$. In Fourier space, we have
\begin{align*}
\boldsymbol{\Omega}=-p\boldsymbol{V}-\ii{\boldsymbol{\zeta}} D,\qquad
\boldsymbol{J}=-p\boldsymbol{H},\qquad
\boldsymbol{\Omega}_\nu=\boldsymbol{\Omega}+\ii {\boldsymbol{\zeta}}_\bot N_\nu,
\end{align*}
from which the velocity and magnetic fields are reconstructed via
\begin{align*}
\boldsymbol{V}
=
-p^{-1}\boldsymbol{\Omega}-\ii p^{-1}{\boldsymbol{\zeta}} D
=
-p^{-1}\boldsymbol{\Omega}_\nu+\ii p^{-1}{\boldsymbol{\zeta}}_\bot N_\nu-\ii p^{-1}{\boldsymbol{\zeta}} D,
\qquad
\boldsymbol{H}
=
-p^{-1}\boldsymbol{J}.
\end{align*}

To balance the frequency weights in the energy estimates, we introduce the rescaled variables
\begin{align*}
U=p^{-1/2}D,
\qquad
\boldsymbol{G}=p^{-1}\boldsymbol{\Omega}_\nu,
\qquad
\boldsymbol{K}=p^{-1}\boldsymbol{J}=-\boldsymbol{H},
\end{align*}
so that $N_\nu=N-\nu p^{\frac12}U$ and
\begin{align*}
\partial_t D
=
p^{1/2}\left(\partial_t U+\frac{\partial_t p}{2p}U\right),
\qquad
\partial_t \boldsymbol{\Omega}_\nu
=
p\left(\partial_t \boldsymbol{G}+\frac{\partial_t p}{p}\boldsymbol{G}\right),
\qquad
\partial_t \boldsymbol{J}
=
p\left(\partial_t \boldsymbol{K}+\frac{\partial_t p}{p}\boldsymbol{K}\right).
\end{align*}

In terms of $(N,U,\boldsymbol{G},\boldsymbol{K})$, the system takes the form
\begin{align}\label{rewrite1}
\begin{cases}
\partial_t N=- \sqrt{p}\, U,\\[2mm]
\partial_t U=  \dfrac{\partial_t p}{2p} U +  \dfrac{2\ii k}{\sqrt{p}} G^2 + \frac{2k^2}{p^{3/2}}N -  \dfrac{2\nu k^2}{p}U + \sqrt{p}\, N - 2\nu pU - \beta \sqrt{p}\,K^1,\\[2mm]
\partial_t \boldsymbol{G} = -\dfrac{\partial_t p}{p}\boldsymbol{G} - \nu p\boldsymbol{G} + \ii k\beta \boldsymbol{K} + \boldsymbol{\mathcal{R}}_G,\\[2mm]
\partial_t \boldsymbol{K} = -\dfrac{\partial_t p}{p} \boldsymbol{K} - \nu p\boldsymbol{K} + \ii k\beta \boldsymbol{G} + \boldsymbol{\mathcal{R}}_K,
\end{cases}
\end{align}
where the remainder terms $\boldsymbol{\mathcal{R}}_G=p^{-1}\mathcal{R}_{\boldsymbol{\Omega}_\nu}$ and $\boldsymbol{\mathcal{R}}_K=p^{-1}\mathcal{R}_{\boldsymbol{J}}$ are given by
\begin{align*}
	\boldsymbol{\mathcal{R}}_G &=
	\left(-G^2+ \frac{2\ii k}{p} N_\nu\right)e_1
	+\frac{2kq}{p} \boldsymbol{V}
	-\frac{2k}{p} {\boldsymbol{\zeta}} V^2
	-\frac{2\nu k}{p} {\boldsymbol{\zeta}}_\bot V^2
	+ \ii \nu^2 {\boldsymbol{\zeta}}_\bot \sqrt{p}\, U
	+\ii\nu\beta {\boldsymbol{\zeta}}_\bot K^1,\\
	\boldsymbol{\mathcal{R}}_K &= -\frac{2kq}{p} \boldsymbol{K}
	+K^2 e_1
	+\frac{\beta k}{p} {\boldsymbol{\zeta}}_\bot N_\nu
	-\frac{\beta k}{p} {\boldsymbol{\zeta}} D
	+\beta D e_1.
\end{align*}
Finally, denoting by $\mathbb{P}_{{\boldsymbol{\zeta}}} = \mathrm{Id}_3-\frac{{\boldsymbol{\zeta}}\otimes{\boldsymbol{\zeta}}}{p}$ the orthogonal projection onto the plane ${\boldsymbol{\zeta}}^\perp$, we note that the last two terms in $\boldsymbol{\mathcal{R}}_K$ combine into
\begin{align*}
-\frac{\beta k}{p}\,{\boldsymbol{\zeta}} D+\beta D e_1
=
\beta\sqrt{p}\,\mathbb{P}_{\boldsymbol{\zeta}} e_1 U.
\end{align*}

\subsection{Hermitian decomposition for \texorpdfstring{$k\neq0$}{k nonzero}}\label{subsec:3d-hermitian}

To capture the anisotropic dissipation within the divergence-free subspace, we introduce the transverse frequency modulus and horizontal anisotropy ratio
\begin{align*}
|{\boldsymbol{\zeta}}_{yz}|=\sqrt{ q^2 + \ell^2},
\qquad
\sigma=\frac{|k|}{\sqrt{k^2+\ell^2}}\in(0,1].
\end{align*}
When $|{\boldsymbol{\zeta}}_{yz}|>0$, we define the time-dependent unit vectors
\begin{align*}
e_m
=
\frac{\mathbb{P}_{\boldsymbol{\zeta}} e_1}{|\mathbb{P}_{\boldsymbol{\zeta}} e_1|}
=
\frac{(|{\boldsymbol{\zeta}}_{yz}|^2,-kq,-k\ell)^{\top}}
{|{\boldsymbol{\zeta}}_{yz}| \sqrt{p} },
\qquad
e_b
=
\frac{(0,-\ell,q)^{\top}}{|{\boldsymbol{\zeta}}_{yz}|},
\qquad
e_{\boldsymbol{\zeta}}=\frac{{\boldsymbol{\zeta}}}{\sqrt p}.
\end{align*}
A direct calculation verifies that $\{e_m,e_b,e_{\boldsymbol{\zeta}}\}$ forms an orthonormal basis of $\R^3$:
\begin{align*}
e_m\cdot e_{\boldsymbol{\zeta}}=0,
\qquad
e_b\cdot e_{\boldsymbol{\zeta}}=0,
\qquad
e_m\cdot e_b=0,
\qquad
|e_m|=|e_b|=|e_{\boldsymbol{\zeta}}|=1,
\end{align*}
and that $\mathbb{P}_{\boldsymbol{\zeta}} e_1 = \frac{|{\boldsymbol{\zeta}}_{yz}|}{\sqrt{p}}\,e_m$. In the degenerate case $|{\boldsymbol{\zeta}}_{yz}|=0$ (so that $q=\ell=0$), we complete the basis by setting $e_{\boldsymbol{\zeta}} = \mathrm{sgn}(k)e_1$, $e_m=e_2$, and $e_b=e_3$.

Denote the divergence-free subspace at frequency ${\boldsymbol{\zeta}}$ by
\begin{align*}
{\boldsymbol{\zeta}}^{\perp}:= \{\boldsymbol{Z}\in\mathbb{C}^3 : {\boldsymbol{\zeta}} \cdot \boldsymbol{Z} = 0\}.
\end{align*}
Any $\boldsymbol{Z} \in {\boldsymbol{\zeta}}^\perp$ admits the orthogonal decomposition $\boldsymbol{Z}=Z_me_m+Z_b e_b$ with $Z_m=\boldsymbol{Z}\cdot e_m$ and $Z_b=\boldsymbol{Z}\cdot e_b$. For $|{\boldsymbol{\zeta}}_{yz}| >0$, we define the Hermitian matrix $S_\sigma$ and its associated weighted norm $|\cdot|_\sigma$ by
\begin{align*}
S_\sigma
=
\sigma^2 e_m\otimes e_m+e_b\otimes e_b,\qquad |\boldsymbol{Z}|^2_{\sigma}:=  \boldsymbol{Z}^{*}S_\sigma \boldsymbol{Z}.
\end{align*}
For $\boldsymbol{Z}\in{\boldsymbol{\zeta}}^\perp$, we have $|\boldsymbol{Z}|^2_{\sigma} = \sigma^2|Z_m|^2+|Z_b|^2$ and $|\boldsymbol{Z}|^2 = |Z_m|^2+|Z_b|^2$, which  yield the two-sided equivalence
\begin{align*}
\sigma^2|\boldsymbol{Z}|^2
\le
|\boldsymbol{Z}|^2_{\sigma}
\le
|\boldsymbol{Z}|^2.
\end{align*}
Moreover, on ${\boldsymbol{\zeta}}^\perp$, the orthogonal projection $\mathbb{P}_{{\boldsymbol{\zeta}}}=\mathrm{Id}_3-e_{\boldsymbol{\zeta}}\otimes e_{\boldsymbol{\zeta}}$ decomposes as
\begin{align*}
\mathbb{P}_{{\boldsymbol{\zeta}}}
=
e_m\otimes e_m+e_b\otimes e_b,
\end{align*}
so that $\mathbb{P}_{\boldsymbol{\zeta}} \boldsymbol{Z}=\boldsymbol{Z}$ for all $\boldsymbol{Z}\in{\boldsymbol{\zeta}}^\perp$.

\vskip .1in
To control the shear-induced coupling and error terms, we state the following four key lemmas, whose proofs are postponed to the Appendix.
\begin{lemma}\label{le_hermitian_bound}
Let $k\neq0$. For every $\boldsymbol{Z}\in{\boldsymbol{\zeta}}^\perp$, the time derivative of $S_\sigma$ satisfies
\begin{align*}
\left|
\boldsymbol{Z}^{*}(\partial_t S_\sigma)\boldsymbol{Z}
\right|
\le
\frac{|k|}{\sqrt p}\,|\boldsymbol{Z}|_\sigma^2 .
\end{align*}
\end{lemma} \begin{lemma}\label{le_lift_up}
For any $\boldsymbol{Z}\in{\boldsymbol{\zeta}}^\perp$, the lift-up term satisfies
\begin{align*}
\left|\operatorname{Re}\left(Z^2 e_1 \cdot S_\sigma \overline{\boldsymbol{Z}} \right)\right|
\le
\left|\frac{\partial_t p}{2p}\right|\,|\boldsymbol{Z}|_\sigma^2
+\frac{|k|}{2\sqrt p}\,|\boldsymbol{Z}|_\sigma^2.
\end{align*}
\end{lemma}
\begin{lemma}\label{le_involve_A}
For $|{\boldsymbol{\zeta}}_{yz}|>0$, the following relations hold:
\begin{align}
&\left|S_\sigma^{1/2} \mathbb{P}_{{\boldsymbol{\zeta}}} {\boldsymbol{\zeta}}_\bot\right|^2
=
\sigma^2\frac{q^2p}{|{\boldsymbol{\zeta}}_{yz}|^2}
+\frac{k^2\ell^2}{|{\boldsymbol{\zeta}}_{yz}|^2},\label{S1}\\
&\frac{|k|}{p\sigma} \left| S_\sigma^{1/2} \mathbb{P}_{{\boldsymbol{\zeta}}} {\boldsymbol{\zeta}}_\bot\right| \le\frac{ \sqrt{2}|k|}{\sqrt{p}}, \qquad \frac{1}{\sigma} \left| S_\sigma^{1/2} \mathbb{P}_{{\boldsymbol{\zeta}}} {\boldsymbol{\zeta}}_\bot\right| \le \sqrt{2p}.\label{S2}
\end{align}
\end{lemma}
\begin{lemma}\label{le_fact_Z2}
For any $\boldsymbol{Z}\in{\boldsymbol{\zeta}}^\perp$, there holds
\begin{align*}
\sigma \,|Z^2|
\le
\sqrt{2}\,|\boldsymbol{Z}|_\sigma.
\end{align*}
\end{lemma}

\begin{lemma}\label{le_derivation_loss}
For any $m\geq0$, the nonzero streamwise modes satisfy
\begin{align}\label{derivation_loss}
\| F_{\neq} \|^2_{H^m}
\lesssim
\sum_{k\neq 0,\ \ell \in \mathbb{Z}} \int_{\R}
\langle k,\eta,\ell\rangle^{2m+2}
\sigma^2
|\widehat{F}(k,\eta,\ell)|^2\dd \eta.
\end{align}
\end{lemma}
\begin{proof}
For $k\neq0$, the definition of $\sigma$ implies
\begin{align}\label{theta_property}
\sigma^{-1} = \frac{\sqrt{k^2 + \ell^2}}{|k|} \le \sqrt{1+\ell^2} \le \langle k,\eta,\ell \rangle.
\end{align}
Combining \eqref{theta_property} with Plancherel's identity
\begin{align*}
\| F_{\neq} \|^2_{H^m} \sim \sum_{k\neq 0,\ \ell \in \mathbb{Z}}
\int_{\R} \langle k,\eta,\ell\rangle^{2m}
|\widehat{F}(k,\eta,\ell)|^2 \dd \eta
\end{align*}
yields \eqref{derivation_loss}.
\end{proof}

\subsection{Basic energy estimate}\label{subsec:3d-basic-energy}

We define the $\sigma$-weighted diagonal energy $\mathcal{E}_\sigma(t)$ and its dissipative component $\mathcal{D}_\sigma(t)$ by
\begin{align*}
\mathcal{E}_\sigma(t):=\sigma^2|N|^2+\mathcal{D}_\sigma(t),
\qquad
\mathcal{D}_\sigma(t):=\sigma^2|U|^2+|(\boldsymbol{G},\boldsymbol{K})|_\sigma^2,
\end{align*}
where $|(\boldsymbol{G},\boldsymbol{K})|_\sigma^2:=|\boldsymbol{G}|_\sigma^2+|\boldsymbol{K}|_\sigma^2$.

As a first step toward closing the enhanced dissipation estimate, we establish the baseline time-evolution inequality for the weighted energy $\mathcal{E}_\sigma(t)$, which isolates the shear-induced amplification and dissipative error terms to be absorbed later by our time-dependent Fourier multipliers.

\begin{lemma}\label{lem:basic_energy}
For every nonzero streamwise mode $k\neq 0$ and all $t\ge 0$, the weighted energy $\mathcal{E}_\sigma(t)$ and dissipation $\mathcal{D}_\sigma(t)$ satisfy
\begin{align}\label{basic_energy}
\frac12\partial_t\mathcal{E}_\sigma(t)
+\frac{31}{32}\nu p\mathcal{D}_\sigma(t)
\le&
\left[
\frac{3+2\sqrt2}{2}\frac{|\partial_t p|}{p}
+\left(2+\frac{\sqrt2}{2}|\beta|\right)\frac{|k|}{\sqrt p}
+(4+\sqrt2\,\nu)\frac{k^2}{p}
\right]\mathcal{E}_\sigma(t)
\nn\\
&+\left[
\frac{32\nu|\partial_t p|}{p}
+\bigl(135+32\beta^2\bigr)\frac{\nu k^2}{p}
+32\beta^2\nu
+3\nu^2
+32\nu^3 p
\right]\mathcal{D}_\sigma(t).
\end{align}
\end{lemma}

\begin{proof}
Taking the real part of the inner product of the first equation in \eqref{rewrite1} with $\sigma^2\overline{N}$ gives
\begin{align}\label{N_energy}
\frac12\partial_t\bigl(\sigma^2|N|^2\bigr)
=
-\sigma^2\sqrt p\,\operatorname{Re}(U\overline N).
\end{align}
Similarly, taking the real part of the inner product of the second equation in \eqref{rewrite1} with $\sigma^2\overline{U}$ yields
\begin{align*}
\frac12\partial_t\bigl(\sigma^2|U|^2\bigr)
+2\nu p\sigma^2|U|^2
+2\nu\frac{k^2}{p}\sigma^2|U|^2
=&
\frac{\partial_t p}{2p}\sigma^2|U|^2
+
\sigma^2\operatorname{Re}\left(\frac{2\ii k}{\sqrt p}G^2\overline{U}\right)
+
\frac{2k^2}{p^{3/2}}\sigma^2\operatorname{Re}(N\overline U) \nonumber\\
&+
\sigma^2\sqrt p\,\operatorname{Re}(N\overline U)
-
\beta\sigma^2\sqrt p\,\operatorname{Re}(K^1\overline U).
\end{align*}
To bound the coupling term involving $G^2$, we apply Lemma~\ref{le_fact_Z2} to get
\begin{align*}
\sigma^2\left|\frac{2\ii k}{\sqrt p}G^2\overline U\right|
\le
\frac{2|k|}{\sqrt{p}}(\sigma|G^2|)(\sigma|U|)
\le
\frac{2\sqrt2|k|}{\sqrt{p}}|\boldsymbol{G}|_\sigma(\sigma|U|)
\le
 \frac{|k|}{\sqrt{p}}\bigl(2\sigma^2|U|^2+|\boldsymbol{G}|_\sigma^2\bigr).
\end{align*}
For the density-coupling term ${2k^2}{p^{-3/2}}\sigma^2\operatorname{Re}(N\overline U)$, we use Cauchy's inequality:
\begin{align*}
\frac{2k^2}{p^{3/2}}\sigma^2|N||U|
=
\frac{2k^2}{p^{3/2}}(\sigma|N|)(\sigma|U|)
\le
\frac{k^2}{p^{3/2}}\bigl(\sigma^2|N|^2+\sigma^2|U|^2\bigr).
\end{align*}
Substituting these two bounds into the $U$-energy identity yields
\begin{align}\label{U_energy}
\frac12\partial_t\bigl(\sigma^2|U|^2\bigr)
+2\nu p\sigma^2|U|^2
\le&
\left|\frac{\partial_t p}{2p}\right|\sigma^2|U|^2
+ \frac{|k|}{\sqrt{p}}\bigl(2\sigma^2|U|^2+|\boldsymbol{G}|_\sigma^2\bigr)
+\frac{k^2}{p^{3/2}}\bigl(\sigma^2|N|^2+\sigma^2|U|^2\bigr) \nonumber\\
&+
\sigma^2\sqrt p\,\operatorname{Re}(N\overline U)
-\beta\sigma^2\sqrt p\,\operatorname{Re}(K^1\overline U).
\end{align}

Next, we derive the weighted energy estimate for the modified rotational variable $\boldsymbol{G}$. By the product rule,
\begin{align}\label{G_energy_1}
\frac12\partial_t|\boldsymbol{G}|_\sigma^2
=
\operatorname{Re}\langle \partial_t \boldsymbol{G}, S_\sigma \boldsymbol{G}\rangle
+
\frac12 \boldsymbol{G}^{*}(\partial_t S_\sigma)\boldsymbol{G},
\end{align}
where $\langle X,Y\rangle:=Y^*X$ denotes the standard inner product on $\mathbb C^3$. From the third equation in \eqref{rewrite1}, we have
\begin{align}\label{G_energy_2}
\operatorname{Re}\langle \partial_t \boldsymbol{G}, S_\sigma \boldsymbol{G}\rangle
=&
-\frac{\partial_t p}{p}|\boldsymbol{G}|_\sigma^2
-\nu p|\boldsymbol{G}|_\sigma^2
+\operatorname{Re}\langle \ii k\beta \boldsymbol{K}, S_\sigma \boldsymbol{G}\rangle
+\sum_{j=0}^{5}\operatorname{Re}\langle \boldsymbol{\mathcal{R}}_{G,j}, S_\sigma \boldsymbol{G}\rangle,
\end{align}
where the remainder $\boldsymbol{R}_G$ is decomposed into $\boldsymbol{\mathcal{R}}_{G,0}+\dots+\boldsymbol{\mathcal{R}}_{G,5}$ with
\begin{align*}
\boldsymbol{\mathcal{R}}_{G,0}
&=
-G^2e_1+\frac{2kq}{p}\boldsymbol{V}-\frac{2k}{p}{\boldsymbol{\zeta}} V^2,
&
\boldsymbol{\mathcal{R}}_{G,1}
&=
\frac{2\ii k}{p}N_\nu e_1,\\
\boldsymbol{\mathcal{R}}_{G,2}
&=
\frac{2\nu k}{p}{\boldsymbol{\zeta}}_\bot G^2,
&
\boldsymbol{\mathcal{R}}_{G,3}
&=
-\frac{2\nu k}{p}{\boldsymbol{\zeta}}_\bot\left(\frac{\ii k}{p}N_\nu-\frac{\ii q}{p}D\right),\\
\boldsymbol{\mathcal{R}}_{G,4}
&=
\ii\nu^2 {\boldsymbol{\zeta}}_\bot\sqrt p\,U,
&
\boldsymbol{\mathcal{R}}_{G,5}
&=
\ii\nu\beta {\boldsymbol{\zeta}}_\bot K^1.
\end{align*}
We bound the six inner products $\operatorname{Re}\langle \boldsymbol{\mathcal{R}}_{G,j}, S_\sigma \boldsymbol{G}\rangle$ ($j=0,\dots,5$) one by one. Since ${\boldsymbol{\zeta}}\cdot \boldsymbol{G}=0$ and $\boldsymbol{V}=-\boldsymbol{G}+\ii p^{-1}{\boldsymbol{\zeta}}_\bot N_\nu-\ii p^{-1}{\boldsymbol{\zeta}} D$, the term $\langle \boldsymbol{\mathcal{R}}_{G,0}, S_\sigma \boldsymbol{G}\rangle$ reduces to
\begin{align*}
\operatorname{Re}\langle \boldsymbol{\mathcal{R}}_{G,0}, S_\sigma \boldsymbol{G}\rangle
=
-\operatorname{Re}\langle G^2e_1, S_\sigma \boldsymbol{G}\rangle
-\frac{2kq}{p}|\boldsymbol{G}|_\sigma^2
+\frac{2kq}{p}\operatorname{Re}\left\langle \ii p^{-1}{\boldsymbol{\zeta}}_\bot N_\nu, S_\sigma \boldsymbol{G}\right\rangle.
\end{align*}
Applying Lemma~\ref{le_lift_up} to the first term on the right-hand side gives
\begin{align*}
\bigl|\operatorname{Re}\langle G^2e_1, S_\sigma \boldsymbol{G}\rangle\bigr|
\le
\left|\frac{\partial_t p}{2p}\right|\,|\boldsymbol{G}|_\sigma^2
+\frac{|k|}{2\sqrt{p}}|\boldsymbol{G}|_\sigma^2.
\end{align*}
For the third term in $\operatorname{Re}\langle \boldsymbol{\mathcal{R}}_{G,0}, S_\sigma \boldsymbol{G}\rangle$, since $S_\sigma \boldsymbol{G}\in{\boldsymbol{\zeta}}^\perp$ and $N_\nu=N-\nu\sqrt{p}\,U$, Lemma~\ref{le_involve_A} yields
\begin{align*}
\left|\frac{2kq}{p}\operatorname{Re}\left\langle \ii p^{-1}{\boldsymbol{\zeta}}_\bot N_\nu, S_\sigma \boldsymbol{G}\right\rangle\right|
&\le
\frac{|\partial_t p|}{p}\frac{|N_\nu|}{p}
\left|S_\sigma^{1/2}\mathbb{P}_{\boldsymbol{\zeta}} {\boldsymbol{\zeta}}_\bot\right|\,|\boldsymbol{G}|_\sigma
\le
\frac{\sqrt2|k\partial_t p|}{p^{3/2}}\bigl(\sigma|N|+\nu\sqrt p\,\sigma|U|\bigr)|\boldsymbol{G}|_\sigma \nonumber\\
&\le
\sqrt2\,\frac{|\partial_t p|}{p}
\bigl(\sigma^2|N|^2+|\boldsymbol{G}|_\sigma^2\bigr)
+\frac1{64}\nu p\sigma^2|U|^2
+32\nu\frac{|\partial_t p|}{p}|\boldsymbol{G}|_\sigma^2.
\end{align*}
	Next, using \eqref{fact:3d-lift}, $|{\boldsymbol{\zeta}}_{yz}|\le\sqrt p$ and
	$|k|\ge1$, we bound the contribution of $\boldsymbol{\mathcal R}_{G,1}$ by
	\begin{align*}
	\bigl|\operatorname{Re}\langle\boldsymbol{\mathcal R}_{G,1},S_\sigma \boldsymbol{G}\rangle\bigr|
	&\le\frac{2|k|}{p}|N_\nu|\,\sigma
	\frac{|{\boldsymbol{\zeta}}_{yz}|}{\sqrt p}|\boldsymbol{G}|_\sigma\\
	&\le\frac{2|k|}{p}(\sigma|N|)|\boldsymbol{G}|_\sigma
	+\frac{2\nu|k|}{\sqrt p}(\sigma|U|)|\boldsymbol{G}|_\sigma\\
	&\le\frac{k^2}{p}
	\bigl(\sigma^2|N|^2+\sigma^2|U|^2+|\boldsymbol{G}|_\sigma^2\bigr)
	+\nu^2|\boldsymbol{G}|_\sigma^2.
	\end{align*}
	For $\boldsymbol{\mathcal R}_{G,2}$, Lemmas~\ref{le_involve_A} and
	\ref{le_fact_Z2} give
	\begin{align*}
	\bigl|\operatorname{Re}\langle\boldsymbol{\mathcal R}_{G,2},S_\sigma \boldsymbol{G}\rangle\bigr|
	&\le\frac{2\nu|k|}{p}|G^2|
	\left|S_\sigma^{1/2}\mathbb P_{\boldsymbol{\zeta}}{\boldsymbol{\zeta}}_\bot\right||\boldsymbol{G}|_\sigma\\
	&\le\frac{4\nu|k|}{\sqrt p}|\boldsymbol{G}|_\sigma^2
	\le\left(\frac{2k^2}{p}+2\nu^2\right)|\boldsymbol{G}|_\sigma^2.
	\end{align*}
Similarly, using Lemma~\ref{le_involve_A} and $|q|\le\sqrt{p}$, we estimate the contribution of $\boldsymbol{\mathcal{R}}_{G,3}$ by
\begin{align*}
\bigl|\operatorname{Re}\langle \boldsymbol{\mathcal{R}}_{G,3}, S_\sigma \boldsymbol{G}\rangle\bigr|
&\le
2\sqrt2\,\nu\left(\frac{k^2}{p^{3/2}}\sigma|N|
+\frac{\nu k^2}{p}\sigma|U|
+\frac{|k|}{\sqrt p}\sigma|U|\right)|\boldsymbol{G}|_\sigma \nonumber\\
&\le
\frac{\sqrt2\nu  k^2}{p^{3/2}}\bigl(\sigma^2|N|^2+|\boldsymbol{G}|_\sigma^2\bigr)
+\frac{\sqrt2\nu^2 k^2}{p}\bigl(\sigma^2|U|^2+|\boldsymbol{G}|_\sigma^2\bigr)
+\frac{\nu p}{64}\sigma^2|U|^2
+\frac{ 128\nu k^2}{p}|\boldsymbol{G}|_\sigma^2.
\end{align*}
For $\boldsymbol{\mathcal{R}}_{G,4}$ and $\boldsymbol{\mathcal{R}}_{G,5}$, applying Lemma~\ref{le_involve_A} together with $|K^1|\le|\boldsymbol{K}|\le\sigma^{-1}|\boldsymbol{K}|_\sigma$ gives
\begin{align*}
\bigl|\operatorname{Re}\langle \boldsymbol{\mathcal{R}}_{G,4}, S_\sigma \boldsymbol{G}\rangle\bigr|
&\le
\nu^2\sqrt p\,|U|\left|S_\sigma^{1/2}\mathbb{P}_{\boldsymbol{\zeta}} {\boldsymbol{\zeta}}_\bot\right||\boldsymbol{G}|_\sigma\nn\\
&\le
\sqrt2\,\nu^2 p(\sigma|U|)|\boldsymbol{G}|_\sigma
\le
\frac1{64}\nu p\sigma^2|U|^2
+32\nu^3 p|\boldsymbol{G}|_\sigma^2,
\end{align*}
and
\begin{align*}
\bigl|\operatorname{Re}\langle \boldsymbol{\mathcal{R}}_{G,5}, S_\sigma \boldsymbol{G}\rangle\bigr|
&\le
\nu|\beta||K^1|\left|S_\sigma^{1/2}\mathbb{P}_{\boldsymbol{\zeta}} {\boldsymbol{\zeta}}_\bot\right||\boldsymbol{G}|_\sigma
\le
\sqrt2\,\nu|\beta|\sqrt p\,|\boldsymbol{K}|_\sigma|\boldsymbol{G}|_\sigma
\le
\frac1{64}\nu p|\boldsymbol{K}|_\sigma^2
+32\beta^2\nu|\boldsymbol{G}|_\sigma^2.
\end{align*}
Substituting these six bounds into \eqref{G_energy_1}--\eqref{G_energy_2} and using Lemma~\ref{le_hermitian_bound}, we obtain the rotational energy inequality
\begin{align}\label{G_energy}
\frac12\partial_t|\boldsymbol{G}|_\sigma^2
+\nu p|\boldsymbol{G}|_\sigma^2
\le&
\operatorname{Re}\langle \ii k\beta \boldsymbol{K}, S_\sigma \boldsymbol{G}\rangle
+\frac{3+2\sqrt2}{2}\frac{|\partial_t p|}{p}|\boldsymbol{G}|_\sigma^2
+\frac{\sqrt2|\partial_t p|}{p}\sigma^2|N|^2
+\frac{|k|}{\sqrt p}|\boldsymbol{G}|_\sigma^2 \nonumber\\
&+
\frac{(3+\sqrt2\,\nu)k^2}{p}\bigl(\sigma^2|N|^2+\sigma^2|U|^2+|\boldsymbol{G}|_\sigma^2\bigr)
+\frac{32\nu|\partial_t p|}{p}|\boldsymbol{G}|_\sigma^2
+32\beta^2\nu|\boldsymbol{G}|_\sigma^2 \\
&+
\frac{(133+\sqrt2\,\nu)\nu k^2}{p}\bigl(\sigma^2|U|^2+|\boldsymbol{G}|_\sigma^2\bigr)
+\frac{3\nu p}{64}\sigma^2|U|^2
+\frac{\nu p}{64}|\boldsymbol{K}|_\sigma^2
\nonumber\\ &+32\nu^3 p|\boldsymbol{G}|_\sigma^2 +3\nu^2|\boldsymbol{G}|_\sigma^2.\nonumber
\end{align}

We now turn to the magnetic variable $\boldsymbol{K}$. Differentiating $|\boldsymbol{K}|_\sigma^2$ along the fourth equation in \eqref{rewrite1} gives
\begin{align}\label{K_energy_1}
\frac12\partial_t|\boldsymbol{K}|_\sigma^2
=
\operatorname{Re}\langle \partial_t \boldsymbol{K}, S_\sigma \boldsymbol{K}\rangle
+\frac12 \boldsymbol{K}^{*}(\partial_t S_\sigma)\boldsymbol{K},
\end{align}
with
\begin{align}\label{K_energy_2}
\operatorname{Re}\langle \partial_t \boldsymbol{K}, S_\sigma \boldsymbol{K}\rangle
=&
-\frac{\partial_t p}{p}|\boldsymbol{K}|_\sigma^2
-\nu p|\boldsymbol{K}|_\sigma^2
+\operatorname{Re}\langle \ii k\beta \boldsymbol{G}, S_\sigma \boldsymbol{K}\rangle
+\operatorname{Re}\langle K^2e_1, S_\sigma \boldsymbol{K}\rangle \nonumber\\
&-\frac{2kq}{p}|\boldsymbol{K}|_\sigma^2
+\operatorname{Re}\left\langle \beta\frac{k}{p}{\boldsymbol{\zeta}}_\bot N_\nu, S_\sigma \boldsymbol{K}\right\rangle
+\operatorname{Re}\left\langle \beta\sqrt p\,\mathbb{P}_{\boldsymbol{\zeta}} e_1 U, S_\sigma \boldsymbol{K}\right\rangle.
\end{align}
By Lemma~\ref{le_lift_up},
\begin{align*}
\bigl|\operatorname{Re}\langle K^2e_1, S_\sigma \boldsymbol{K}\rangle\bigr|
\le
\left|\frac{\partial_t p}{2p}\right|\,|\boldsymbol{K}|_\sigma^2
+\frac{|k|}{2\sqrt p}|\boldsymbol{K}|_\sigma^2.
\end{align*}
Using Lemma~\ref{le_involve_A} and $N_\nu=N-\nu\sqrt{p}\,U$, we bound the second-to-last term in \eqref{K_energy_2} by
\begin{align*}
\left|\operatorname{Re}\left\langle \beta\frac{k}{p}{\boldsymbol{\zeta}}_\bot N_\nu, S_\sigma \boldsymbol{K}\right\rangle\right|
&\le
|\beta|\frac{|k|}{p}|N_\nu|\left|S_\sigma^{\frac12}\mathbb{P}_{\boldsymbol{\zeta}} {\boldsymbol{\zeta}}_\bot\right||\boldsymbol{K}|_\sigma
\le
\frac{\sqrt2|k||\beta|}{\sqrt p}\bigl(\sigma|N|+\nu\sqrt p\,\sigma|U|\bigr)|\boldsymbol{K}|_\sigma \nonumber\\
&\le
\frac{|k||\beta|}{\sqrt {2p}}\bigl(\sigma^2|N|^2+|\boldsymbol{K}|_\sigma^2\bigr)
+\frac{\nu p}{64}\sigma^2|U|^2
+\frac{32\beta^2\nu k^2}{p}|\boldsymbol{K}|_\sigma^2.
\end{align*}
Moreover, since $e_1\cdot S_\sigma \boldsymbol{K} = \sigma^2 K^1$ by \eqref{fact:3d-lift} and $e_1\cdot e_b=0$, the last term in \eqref{K_energy_2} is given by
\begin{align*}
\operatorname{Re}\left\langle \beta\sqrt p\,\mathbb{P}_{\boldsymbol{\zeta}} e_1 U, S_\sigma \boldsymbol{K}\right\rangle
=
\beta\sigma^2\sqrt p\,\operatorname{Re}(U\overline{K^1}),
\end{align*}
which cancels the last term in \eqref{U_energy}. Combining \eqref{K_energy_1}--\eqref{K_energy_2} with Lemma~\ref{le_hermitian_bound} thus yields
\begin{align}\label{K_energy}
\frac12\partial_t|\boldsymbol{K}|_\sigma^2
+\nu p|\boldsymbol{K}|_\sigma^2
\le&
\operatorname{Re}\langle \ii k\beta \boldsymbol{G}, S_\sigma \boldsymbol{K}\rangle
+\beta\sigma^2\sqrt p\,\operatorname{Re}(U\overline{K^1})
+\frac12\frac{|\partial_t p|}{p}|\boldsymbol{K}|_\sigma^2
+\frac{|k|}{\sqrt p}|\boldsymbol{K}|_\sigma^2 \nonumber\\
&+
\frac{|k||\beta|}{\sqrt {2p}}\bigl(\sigma^2|N|^2+|\boldsymbol{K}|_\sigma^2\bigr)
+\frac{\nu p}{64}\sigma^2|U|^2
+\frac{32\beta^2\nu k^2}{p}|\boldsymbol{K}|_\sigma^2.
\end{align}

Summing \eqref{N_energy}, \eqref{U_energy}, \eqref{G_energy}, and \eqref{K_energy}, and noting the  cancellations
\begin{align*}
\operatorname{Re}\langle \ii k\beta \boldsymbol{K}, S_\sigma \boldsymbol{G}\rangle
+
\operatorname{Re}\langle \ii k\beta \boldsymbol{G}, S_\sigma \boldsymbol{K}\rangle
=0,\qquad
-\beta\sigma^2\sqrt p\,\operatorname{Re}(K^1\overline U)
+
\beta\sigma^2\sqrt p\,\operatorname{Re}(U\overline{K^1})
&=0,
\end{align*}
we arrive at \eqref{basic_energy}.  Consequently, we complete the proof  of Lemma \ref{lem:basic_energy}.
\end{proof}

\subsection{Modified energy and hypocoercivity}\label{subsec:3d-modified-energy}

To generate damping for the density perturbation $N$, we introduce the cross term
\begin{align*}
\mathcal{Q}_\sigma
:=
-2\nu^{1/3}\widetilde{\delta}_\beta\sigma^2 p^{-1/2}\operatorname{Re}(N\overline U),
\end{align*}
and define the modified energy functional
\begin{align*}
\mathcal{E}_{\mathrm{mod}}
:=
\mathcal{E}_\sigma+\mathcal{Q}_\sigma
=
\mathcal{E}_\sigma-2\nu^{1/3}\widetilde{\delta}_\beta\sigma^2 p^{-1/2}\operatorname{Re}(N\overline U),
\end{align*}
where, as in Theorem~\ref{dingli4},
\begin{align*}
\widetilde{\delta}_\beta
=\frac{1}{\max\{512,\,2048\beta^2\}}
=\begin{cases}
\displaystyle\min\left\{\frac{1}{512},\frac{1}{2048\beta^2}\right\},&\beta\neq0,\\[2mm]
1/512,&\beta=0.
\end{cases}
\end{align*}
Since $p\ge1$ for $k\neq0$ and $\nu\in(0,1]$, Cauchy's inequality implies
\begin{align*}
\bigl|\mathcal{Q}_\sigma\bigr|
\le
\nu^{1/3}\widetilde{\delta}_\beta\sigma^2\bigl(|N|^2+|U|^2\bigr)
\le
\widetilde{\delta}_\beta\mathcal{E}_\sigma,
\end{align*}
so $\mathcal{E}_{\mathrm{mod}}$ is  equivalent to $\mathcal{E}_\sigma$:
\begin{align}\label{H_E_equivalence}
(1-\widetilde{\delta}_\beta)\mathcal{E}_\sigma
\le
\mathcal{E}_{\mathrm{mod}}
\le
(1+\widetilde{\delta}_\beta)\mathcal{E}_\sigma.
\end{align}

While Lemma~\ref{lem:basic_energy} controls the dissipative components encoded in $\mathcal{D}_\sigma$, the density perturbation $N$ experiences no direct viscous damping. Combining the baseline energy inequality~\eqref{basic_energy} with the cross-term functional allows us to unlock the crucial $\nu^{1/3}$-scale damping for $\sigma^2|N|^2$, yielding the following modified energy inequality.

\begin{lemma}\label{gaokoe}
Under the parameter regime~\eqref{thm:3d-mu}, for every nonzero streamwise mode $k\neq 0$ and all $t\ge 0$, the modified energy functional $\mathcal{E}_{\mathrm{mod}}(t)$ satisfies
\begin{align}\label{H_energy}
&\frac12\partial_t\mathcal{E}_{\mathrm{mod}}
+\frac12\nu^{1/3}\widetilde{\delta}_\beta\sigma^2|N|^2
+\frac12\nu p\mathcal{D}_\sigma\nn\\
&\quad\le
\left[
\frac{3|\partial_t p|}{p}
+\frac{(2+|\beta|)|k|}{\sqrt p}
+\frac{6k^2}{p}
\right]\mathcal{E}_\sigma
\nn\\
&\qquad+\left[
\frac{\nu^{1/3}}{16}
+\frac{32\nu|\partial_t p|}{p}
+32\beta^2\nu
+\bigl(135+32\beta^2\bigr)\frac{\nu k^2}{p}
\right]\mathcal{D}_\sigma.
\end{align}
\end{lemma}
\begin{proof}
Differentiating $\mathcal{Q}_\sigma$ in time along the first two equations in \eqref{rewrite1} and noting that the $\partial_t p/(2p)$ terms from $\partial_t(p^{-1/2})$ and $\partial_t U$ cancel out, we find
\begin{align}\label{cross_energy_1}
\frac12\partial_t\mathcal{Q}_\sigma
=&
-\nu^{1/3}\widetilde{\delta}_\beta\sigma^2|N|^2
+\nu^{1/3}\widetilde{\delta}_\beta\sigma^2|U|^2
+2\nu^{\frac43}\widetilde{\delta}_\beta\sigma^2\sqrt p\,\operatorname{Re}(N\overline U)
+2\nu^{\frac43}\widetilde{\delta}_\beta\sigma^2\frac{k^2}{p^{3/2}}\operatorname{Re}(N\overline U) \nonumber\\
&
-2\nu^{1/3}\widetilde{\delta}_\beta\sigma^2\frac{k^2}{p}\operatorname{Re}\left(\frac{\ii}{k}G^2\overline N\right)
-2\nu^{1/3}\widetilde{\delta}_\beta\sigma^2\frac{k^2}{p^2}|N|^2
+\nu^{1/3}\widetilde{\delta}_\beta\beta\sigma^2\operatorname{Re}(K^1\overline N).
\end{align}
We estimate the cross terms on the right-hand side of \eqref{cross_energy_1} as follows. First, by Young's inequality,
\begin{align*}
2\nu^{\frac43}\widetilde{\delta}_\beta\sigma^2\sqrt p\,|N||U|
\le
\frac18\nu^{1/3}\widetilde{\delta}_\beta\sigma^2|N|^2
+8\nu^{\frac73}\widetilde{\delta}_\beta p\sigma^2|U|^2.
\end{align*}
Second, since $p\ge k^2\ge1$ and $\nu\in(0,1]$,
\begin{align*}
2\nu^{\frac43}\widetilde{\delta}_\beta\sigma^2\frac{k^2}{p^{3/2}}|N||U|
\le
2\nu^{1/3}\widetilde{\delta}_\beta\sigma^2|N||U|
\le
\frac18\nu^{1/3}\widetilde{\delta}_\beta\sigma^2|N|^2
+8\nu^{1/3}\widetilde{\delta}_\beta\sigma^2|U|^2.
\end{align*}
Third, using $|k|\ge1$ and Lemma~\ref{le_fact_Z2}, we have
\begin{align*}
2\nu^{1/3}\widetilde{\delta}_\beta\sigma^2\frac{k^2}{p}\left|\frac{\ii}{k}G^2\overline N\right|
\le
2\sqrt2\,\nu^{1/3}\widetilde{\delta}_\beta(\sigma|N|)|\boldsymbol{G}|_\sigma
\le
\frac18\nu^{1/3}\widetilde{\delta}_\beta\sigma^2|N|^2
+16\nu^{1/3}\widetilde{\delta}_\beta|\boldsymbol{G}|_\sigma^2.
\end{align*}
Fourth, by \eqref{fact:3d-lift} (or $|K^1|\le\sigma^{-1}|\boldsymbol{K}|_\sigma$) and Young's inequality,
\begin{align*}
\nu^{1/3}\widetilde{\delta}_\beta|\beta|\sigma^2|K^1||N|
\le
\nu^{1/3}\widetilde{\delta}_\beta|\beta|(\sigma|N|)|\boldsymbol{K}|_\sigma
\le
\frac18\nu^{1/3}\widetilde{\delta}_\beta\sigma^2|N|^2
+2\nu^{1/3}\widetilde{\delta}_\beta\beta^2|\boldsymbol{K}|_\sigma^2.
\end{align*}
Substituting these four bounds into \eqref{cross_energy_1} and dropping the nonpositive term $-2\nu^{1/3}\widetilde{\delta}_\beta\sigma^2 k^2 p^{-2}|N|^2\allowbreak\le0$, we obtain
\begin{align}\label{cross_energy}
\frac12\partial_t\mathcal{Q}_\sigma
\le&
-\frac12\nu^{1/3}\widetilde{\delta}_\beta\sigma^2|N|^2
+\nu^{1/3}\widetilde{\delta}_\beta(16+2\beta^2)\mathcal{D}_\sigma
+8\nu^{\frac73}\widetilde{\delta}_\beta p\mathcal{D}_\sigma.
\end{align}

Adding \eqref{basic_energy} and \eqref{cross_energy} yields the modified energy inequality
\begin{align*}
&\frac12\partial_t\mathcal{E}_{\mathrm{mod}}
+\frac12\nu^{1/3}\widetilde{\delta}_\beta\sigma^2|N|^2
+\frac{31}{32}\nu p\mathcal{D}_\sigma\nonumber\\
&\quad\le
\frac{3+2\sqrt2}{2}\frac{|\partial_t p|}{p}\mathcal{E}_\sigma
+ \left(2+\frac{\sqrt2}{2}|\beta|\right) \frac{|k|}{\sqrt p}\mathcal{E}_\sigma
+ \frac{(4+\sqrt2\nu)k^2}{p} \mathcal{E}_\sigma \nonumber\\
&\qquad+
\nu^{1/3}\widetilde{\delta}_\beta(16+2\beta^2)\mathcal{D}_\sigma
+\frac{32\nu|\partial_t p|}{p}\mathcal{D}_\sigma
+32\beta^2\nu\mathcal{D}_\sigma \nonumber\\
&\qquad+
\bigl(135+32\beta^2\bigr)\frac{\nu k^2}{p}\mathcal{D}_\sigma
+32\nu^3 p\mathcal{D}_\sigma +3\nu^2\mathcal D_\sigma
+8\nu^{\frac73}\widetilde{\delta}_\beta p\mathcal{D}_\sigma.
\end{align*}
The bounds $\widetilde{\delta}_\beta\le 1/512$ and $\beta^2\widetilde{\delta}_\beta\le 1/2048$, together with \eqref{thm:3d-mu}, yield
	\begin{align*}
	\widetilde{\delta}_\beta(16+2\beta^2)\le\frac1{32}+\frac1{1024}<\frac1{16},
	\qquad 32\nu^2+3\nu+8\widetilde{\delta}_\beta\nu^{\frac43}\le\frac1{64}.
	\end{align*}
	Thus the term $32\nu^3p\mathcal D_\sigma+3\nu^2\mathcal D_\sigma
	+8\widetilde{\delta}_\beta\nu^{7/3}p\mathcal D_\sigma$ is absorbed here, using
	$p\ge1$. The other error terms are retained for the multipliers below.
	Since $({3+2\sqrt2})/{2}<3$, $2+{\sqrt2|\beta|}/{2} \le2+|\beta|$, and
	$4+\sqrt2\nu\le6$, we obtain \eqref{H_energy}. Consequently, we complete the proof  of Lemma \ref{gaokoe}.
\end{proof}
\subsection{Time-dependent Fourier multipliers for \texorpdfstring{$k\neq0$}{k nonzero}}\label{subsec:3d-multipliers}

To absorb the growth terms on the right-hand side of \eqref{H_energy} and bridge the dissipation across the critical strip, we set
\begin{align*}
B_\beta:= \frac{1024(1+\beta^2)}{\widetilde{\delta}_\beta},
\qquad
\tau(t):=\frac{q(t)}{k}=\frac{\eta}{k}-t,
\end{align*}
and define four time-dependent multipliers $m_1,m_2,m_3,m_4$ by
\begin{align*}
m_1(t,k,\eta,\ell)
&:=
\exp\left(
-\int_0^t
\frac{2\nu^{1/3}}{1+\nu^{{2}/{3}}\tau(t')^2}\dd t'
\right),\\
m_2(t,k,\eta,\ell)
&:=
\exp\left(
-B_\beta\int_0^t\frac{k^2}{p(t')}\dd t'
\right),\\
m_3(t,k,\eta,\ell)
&:=
\exp\left(
-\frac{6+64\nu}{1-\widetilde{\delta}_\beta}
\int_0^t
\mathbf{1}_{\{|\tau(t')|\le B_\beta\nu^{-1/3}\}}
\left|\frac{\partial_t p(t')}{p(t')}\right|\dd t'
\right),\\
m_4(t,k,\eta,\ell)
&:=
\exp\left(
-\frac{4+2|\beta|}{1-\widetilde{\delta}_\beta}
\int_0^t
 \mathbf{1}_{\{|\tau(t')|\le B_\beta\nu^{-1/3}\}}
\frac{|k|}{\sqrt{p(t')}}\dd t'
\right).
\end{align*}
We define the total multiplier by
\begin{align*}
M(t,k,\eta,\ell):=m_1m_2m_3m_4,
\end{align*}
and denote the negative logarithmic derivatives of its factors by
\begin{align*}
\theta_1&:=-\frac{\partial_t m_1}{m_1}=\frac{2\nu^{1/3}}{1+\nu^{{2}/{3}}\tau^2},
&
\theta_2&:=-\frac{\partial_t m_2}{m_2}=B_\beta\frac{k^2}{p},\\
\theta_3&:=-\frac{\partial_t m_3}{m_3}=\frac{6+64\nu}{1-\widetilde{\delta}_\beta}\mathbf{1}_{\{|\tau|\le B_\beta\nu^{-1/3}\}}\frac{|\partial_t p|}{p},
&
\theta_4&:=-\frac{\partial_t m_4}{m_4}=\frac{4+2|\beta|}{1-\widetilde{\delta}_\beta} \mathbf{1}_{\{|\tau|\le B_\beta\nu^{-1/3}\}}\frac{|k|}{\sqrt p},
\end{align*}
so that
\begin{align*}
-\frac{\partial_t M}{M}
=
\theta_1+\theta_2+\theta_3+\theta_4.
\end{align*}

\begin{lemma}\label{le_M_bound}
	For all $k\neq0$, $\eta\in\R$, $\ell\in\mathbb Z$, $t\ge0$, and $\nu\in(0,1]$, the multipliers satisfy
	\begin{align}\label{M_bound_1}
	M(0,k,\eta,\ell)=1,
	\qquad
	0<M(t,k,\eta,\ell)\le 1,
	\end{align}
	and there exists a constant $C_\beta>0$, depending only on $\beta$, such that
	\begin{align}\label{M_bound_2}
	M(t,k,\eta,\ell)^{-1}
	\le
	C_\beta\nu^{-\widetilde{\Gamma}_\beta},
	\end{align}
	where $\widetilde{\Gamma}_\beta=\dfrac{32+4|\beta|}{3(1-\widetilde{\delta}_\beta)}$. Moreover,
		\begin{align}\label{eq:theta-lower-bound}
		\begin{split}
		(3+32\nu)\frac{|\partial_t p|}{p}
		&\le\frac{1-\widetilde{\delta}_\beta}{2}\theta_3
		+\min\left\{\frac{\widetilde{\delta}_\beta\nu^{1/3}}8,\frac{\nu p}8\right\},\\
		(2+|\beta|)\frac{|k|}{\sqrt p}
		&\le\frac{1-\widetilde{\delta}_\beta}{2}\theta_4
		+\min\left\{\frac{\widetilde{\delta}_\beta\nu^{1/3}}8,\frac{\nu p}8\right\},\\
		\frac{6k^2}{p}+(135+32\beta^2)\frac{\nu k^2}{p}
		&\le\frac{1-\widetilde{\delta}_\beta}{2}\theta_2.
		\end{split}
		\end{align}
\end{lemma}

\begin{proof}
	The property \eqref{M_bound_1} is immediate from the nonnegativity of the integrands. Using the change of variable $\tau={\eta}/{k}-t'$ ($\dd t'=-\dd\tau$), we bound $m_1^{-1}$ by
	\begin{align*}
	\int_0^t\frac{2\nu^{1/3}}{1+\nu^{{2}/{3}}\tau(t')^2}\dd t'
	\le
	\int_{-\infty}^{\infty}\frac{2\nu^{1/3}}{1+\nu^{{2}/{3}}\tau^2}\dd\tau
	=2\pi,
	\qquad
	m_1^{-1}\le e^{2\pi}.
	\end{align*}
	Similarly, since $p=k^2(1+\tau^2)+\ell^2\ge k^2(1+\tau^2)$,
	\begin{align*}
	B_\beta\int_0^t\frac{k^2}{p(t')}\dd t'
	\le
	B_\beta\int_{-\infty}^{\infty}\frac{\dd\tau}{1+\tau^2}
	=B_\beta\pi,
	\qquad
	m_2^{-1}\le e^{B_\beta\pi}.
	\end{align*}
	
	For $m_3^{-1}$, since $\frac{|\partial_t p|}{p}=\frac{2|kq|}{p}\le\frac{2|\tau|}{1+\tau^2}$, integrating over $|\tau|\le B_\beta\nu^{-1/3}$ yields
	\begin{align*}
	\int_0^t\mathbf{1}_{\{|\tau(t')|\le B_\beta\nu^{-1/3}\}}\left|\frac{\partial_t p(t')}{p(t')}\right|\dd t'
	\le&
	\int_{|\tau|\le B_\beta\nu^{-1/3}}\frac{2|\tau|}{1+\tau^2}\dd\tau\nn\\
	=&
	2\log\left(1+B_\beta^2\nu^{-2/3}\right)\nn\\
	\le&
	\frac43\log\frac1\nu+C_\beta.
	\end{align*}
	Since $\sup_{0<\nu\le1}\nu\log(1/\nu)<\infty$, it follows that
	\begin{align*}
	\log\bigl(m_3^{-1}\bigr)
	\le
	\frac{6+64\nu}{1-\widetilde{\delta}_\beta}\left(\frac43\log\frac1\nu+C_\beta\right)
	\le
	\frac{8}{1-\widetilde{\delta}_\beta}\log\frac1\nu+C_\beta.
	\end{align*}
	
		For $m_4^{-1}$, the cutoff in its definition and
		$p=k^2(1+\tau^2)+\ell^2$ give
		\begin{align*}
		\int_0^t\mathbf1_{\{|\tau(t')|\le B_\beta\nu^{-1/3}\}}
		\frac{|k|}{\sqrt{p(t')}}\dd t'
		&\le\int_{-B_\beta\nu^{-1/3}}^{B_\beta\nu^{-1/3}}
		\frac{\dd\tau}{\sqrt{1+\tau^2}}\\
		&=2\operatorname{arsinh}(B_\beta\nu^{-1/3})
		\le\frac23\log\frac1\nu+C_\beta.
		\end{align*}
		Consequently,
		\begin{align*}
		\log m_4^{-1}\le
		\frac{8+4|\beta|}{3(1-\widetilde{\delta}_\beta)}\log\frac1\nu+C_\beta.
		\end{align*}
		Adding this exponent to $\frac{8}{1-\widetilde{\delta}_\beta}$ from $m_3$ proves
		\eqref{M_bound_2} with
		$\widetilde{\Gamma}_\beta=\dfrac{32+4|\beta|}{3(1-\widetilde{\delta}_\beta)}$.
		
		To verify \eqref{eq:theta-lower-bound}, first suppose
		$|\tau|\le B_\beta\nu^{-1/3}$. The $\theta_3$ and $\theta_4$ terms
		then equal the corresponding left-hand sides. Outside this interval,
		\begin{align*}
		p\ge B_\beta^2\nu^{-2/3},\qquad
		\frac{|\partial_t p|}{p}\le\frac{2\nu^{1/3}}{B_\beta},
		\qquad\frac{|k|}{\sqrt p}\le\frac{\nu^{1/3}}{B_\beta}.
		\end{align*}
		Since $0<\nu\le1$ and $B_\beta=\frac{1024(1+\beta^2)}{\widetilde{\delta}_\beta}$,
		\begin{align*}
		\frac{2(3+32\nu)}{B_\beta}\le\frac{\widetilde{\delta}_\beta}{8},\qquad
		\frac{2+|\beta|}{B_\beta}\le\frac{\widetilde{\delta}_\beta}{8},\qquad
		\frac{\widetilde{\delta}_\beta\nu^{1/3}}8\le\frac{\nu p}8.
		\end{align*}
		This proves the first two inequalities, including their density bounds.
		The third follows from
		${(1-\widetilde{\delta}_\beta)B_\beta}/{2}\ge6+135+32\beta^2$.
\end{proof}

\subsection{Enhanced dissipation for nonzero streamwise modes}\label{subsec:3d-nonzero-final}

We now combine the modified energy $\mathcal{E}_{\mathrm{mod}}$ with the total multiplier $M$ by defining
\begin{align*}
\mathcal{E}_{\mathrm{mul}}(t)
:=
(M(t))^2\mathcal{E}_{\mathrm{mod}}(t).
\end{align*}
Differentiating $\mathcal{E}_{\mathrm{mul}}(t)$ in time and substituting \eqref{H_energy} yields
\begin{align}\label{F-energy-estimate}
&\frac12\partial_t\mathcal{E}_{\mathrm{mul}}(t)
+(\theta_1+\theta_2+\theta_3+\theta_4)M^2\mathcal{E}_{\mathrm{mod}}(t)
+M^2\left(\frac12\nu^{1/3}\widetilde{\delta}_\beta\sigma^2|N|^2+\frac12\nu p\mathcal{D}_\sigma\right)\nn\\
&\quad\le
M^2\Bigl[
(3+32\nu)\frac{|\partial_tp|}{p}\mathcal{E}_\sigma(t)
+(2+|\beta|)\frac{|k|}{\sqrt{p}}\mathcal{E}_\sigma(t) \nonumber\\
&\qquad
+\left(\frac{6k^2}{p}+(135+32\beta^2)\nu\frac{k^2}{p}\right)\mathcal{E}_\sigma(t)
+\frac1{16}\nu^{1/3}\mathcal{D}_\sigma(t)
+32\beta^2\nu\mathcal{D}_\sigma(t)
\Bigr].
\end{align}
	We use $\mathcal E_{\mathrm{mod}}\ge(1-\widetilde{\delta}_\beta)\mathcal E_\sigma$
	and \eqref{eq:theta-lower-bound}, keeping the density and dissipative
	parts separate. Indeed, for $A,B\ge0$,
	\begin{align*}
	\min\{A,B\}\mathcal E_\sigma
	\le A\sigma^2|N|^2+B\mathcal D_\sigma.
	\end{align*}
	The following table lists the  terms used to absorb the first three terms on the right-hand side of \eqref{F-energy-estimate}:
	\begin{center}
		
		\begin{tabular}{lccc}
			\hline
			Error & Multiplier & Density damping & Diffusion\\
			\hline
			Shear term & $\tfrac12\theta_3\mathcal E_{\mathrm{mod}}$
			& $\tfrac18\widetilde{\delta}_\beta\nu^{1/3}\sigma^2|N|^2$
			& $\tfrac18\nu p\mathcal D_\sigma$\\
			Magnetic/frame term & $\tfrac12\theta_4\mathcal E_{\mathrm{mod}}$
			& $\tfrac18\widetilde{\delta}_\beta\nu^{1/3}\sigma^2|N|^2$
			& $\tfrac18\nu p\mathcal D_\sigma$\\
			$k^2/p$ terms & $\tfrac12\theta_2\mathcal E_{\mathrm{mod}}$ & $0$ & $0$\\
			\hline
		\end{tabular}
	\end{center}
In the first two rows, density damping and diffusion are needed only when $|\tau|>B_\beta\nu^{-1/3}$. Applying these bounds in \eqref{F-energy-estimate} and dropping the remaining nonnegative terms involving
    $\theta_2,\theta_3,\theta_4$, we obtain
\begin{align}\label{F-energy-estimate-2}
\frac12\partial_t\mathcal{E}_{\mathrm{mul}}
+\theta_1 M^2\mathcal{E}_{\mathrm{mod}}
+M^2\left(\frac14\nu^{1/3}\widetilde{\delta}_\beta\sigma^2|N|^2+\frac14\nu p\mathcal{D}_\sigma\right)
\le
M^2\left(\frac1{16}\nu^{1/3}+32\beta^2\nu\right)\mathcal{D}_\sigma.
\end{align}
	The smallness assumption \eqref{thm:3d-mu} gives
	\begin{align*}
	32\beta^2\nu\le\frac1{32}\nu^{1/3},
	\qquad
	\frac1{16}\nu^{1/3}+32\beta^2\nu\le\frac3{32}\nu^{1/3}.
	\end{align*}
    Moreover, since $p=k^2(1+\tau^2)+\ell^2\ge\tau^2$,
    $$
    \theta_1+\nu p\ge
    \nu^{1/3}\left(\frac{2}{1+\nu^{2/3}\tau^2}+\nu^{2/3}\tau^2\right)
    \ge\nu^{1/3}.
    $$
    We have
	\begin{align*}
	\frac18\theta_1\mathcal E_{\mathrm{mod}}+
	\frac18\nu p\mathcal D_\sigma
	&\ge\frac{1-\widetilde{\delta}_\beta}{8}(\theta_1+\nu p)\mathcal D_\sigma\\
	&\ge\frac{511}{4096}\nu^{1/3}\mathcal D_\sigma
	\ge\frac3{32}\nu^{1/3}\mathcal D_\sigma.
	\end{align*}
	After this  absorption, the remaining terms are bounded below by
	\begin{align*}
	\frac78\theta_1\mathcal E_{\mathrm{mod}}
	+\frac18\nu p\mathcal D_\sigma
	+\frac14\widetilde{\delta}_\beta\nu^{1/3}\sigma^2|N|^2
	&\ge\frac{1-\widetilde{\delta}_\beta}{8}\nu^{1/3}\mathcal D_\sigma
	+\frac14\widetilde{\delta}_\beta\nu^{1/3}\sigma^2|N|^2\\
	&\ge\frac{\widetilde{\delta}_\beta}{4}\nu^{1/3}\mathcal E_\sigma
	\ge\frac{\widetilde{\delta}_\beta}{4(1+\widetilde{\delta}_\beta)}
	\nu^{1/3}\mathcal E_{\mathrm{mod}}.
	\end{align*}
	Hence, \eqref{F-energy-estimate-2} implies
\begin{align*}
\partial_t\mathcal{E}_{\mathrm{mul}}(t)
+\frac{\widetilde{\delta}_\beta}{2(1+\widetilde{\delta}_\beta)}\nu^{1/3}\mathcal{E}_{\mathrm{mul}}(t)
\le 0.
\end{align*}
Integrating this differential inequality in time and using $M(0)=1$, we deduce that for all $t\ge0$,
\begin{align*}
M(t)^2\mathcal{E}_{\mathrm{mod}}(t)
=
\mathcal{E}_{\mathrm{mul}}(t)
\le
\exp\left(-\frac{\widetilde{\delta}_\beta}{2(1+\widetilde{\delta}_\beta)}\nu^{1/3}t\right)\mathcal{E}_{\mathrm{mod}}(0).
\end{align*}
Invoking the equivalence \eqref{H_E_equivalence} and Lemma~\ref{le_M_bound} ($M(t)^{-1}\le C_\beta\nu^{-\widetilde{\Gamma}_\beta}$), we arrive at the modewise decay estimate
\begin{align}\label{pointwise_decay_3d}
\mathcal{E}_\sigma(t,k,\eta,\ell)
\le
C_\beta\nu^{-2\widetilde{\Gamma}_\beta}
\exp\left(-\frac{\widetilde{\delta}_\beta}{2(1+\widetilde{\delta}_\beta)}\nu^{1/3}t\right)
\mathcal{E}_\sigma(0,k,\eta,\ell).
\end{align}

We now  transfer \eqref{pointwise_decay_3d} to the physical perturbation variables $(N,\boldsymbol{V},\boldsymbol{H})_{\neq}$, restoring the Fourier hats for clarity. From the definition of $\mathcal{E}_\sigma$ and the norm equivalence $\sigma^2|Z|^2\le|Z|_\sigma^2\le|Z|^2$ on ${\boldsymbol{\zeta}}^\perp$, we have
\begin{align*}
\sigma^2\Bigl(
|\widehat{N}(t)|^2+|\widehat{U}(t)|^2+|\widehat{\boldsymbol{G}}(t)|^2+|\widehat{\boldsymbol{K}}(t)|^2
\Bigr)
\le
\mathcal{E}_\sigma(t).
\end{align*}
	The Helmholtz decomposition in shear coordinates gives the pointwise
	identities
	\begin{align*}
	\bigl|\widehat{\mathbb Q_L\boldsymbol{V}}(t)\bigr|=|\widehat U(t)|,
	\qquad |\widehat{\boldsymbol{H}}(t)|=|\widehat{\boldsymbol{K}}(t)|.
	\end{align*}
For the solenoidal velocity component $\mathbb{P}_L \boldsymbol{V}$, using $\widehat{\boldsymbol{\Omega}}=\widehat{\boldsymbol{\Omega}_\nu}-\ii{\boldsymbol{\zeta}}_\bot\widehat{N_\nu}$ and $|{\boldsymbol{\zeta}}_\bot|\le\sqrt{p}$, we find
\begin{align*}
\bigl|\widehat{\mathbb{P}_L \boldsymbol{V}}(t)\bigr|
=
p(t)^{-1}|\widehat{\boldsymbol{\Omega}}(t)|
&\le
p(t)^{-1}|\widehat{\boldsymbol{\Omega}_\nu}(t)|
+p(t)^{-\frac12}|\widehat{N_\nu}(t)|\\
&\le
|\widehat{\boldsymbol{G}}(t)|+|\widehat{N}(t)|+\nu|\widehat{U}(t)|\rev{.}
\end{align*}
	The coefficient of $\widehat U$ above is pointwise bounded because
	\begin{align*}
	\frac{|{\boldsymbol{\zeta}}_\bot|}{p}\,\nu\sqrt p\,|\widehat U|
	=\nu\frac{|{\boldsymbol{\zeta}}_\bot|}{\sqrt p}|\widehat U|
	\le\nu|\widehat U|.
	\end{align*}
	Using the orthogonality of the Helmholtz components, we therefore obtain
\begin{align}\label{PV_bound}
\sigma^2\Bigl(
|\widehat{N}(t)|^2
+\bigl|\widehat{\boldsymbol{V}}(t)\bigr|^2
+|\widehat{\boldsymbol{H}}(t)|^2
\Bigr)
\le 16 \mathcal{E}_\sigma(t).
\end{align}

Conversely, at the initial time $t=0$, we express $\widehat{\boldsymbol{G}}(0)$ as
\begin{align*}
\widehat{\boldsymbol{G}}(0)
&=p(0)^{-1}\widehat{\boldsymbol{\Omega}_\nu}(0)\\
&=p(0)^{-1}\widehat{\boldsymbol{\Omega}}(0)
+\ii p(0)^{-1}{\boldsymbol{\zeta}}_\bot(0)\widehat{N}(0)
-\ii\nu p(0)^{-1}{\boldsymbol{\zeta}}_\bot(0)\widehat{D}(0).
\end{align*}
Since $\widehat{\boldsymbol{\Omega}}(0)=-p(0)\widehat{\boldsymbol{V}}(0)-\ii{\boldsymbol{\zeta}}(0)\widehat{D}(0)$ is orthogonal to ${\boldsymbol{\zeta}}(0)$, we have $|p(0)^{-1}\widehat{\boldsymbol{\Omega}}(0)|\le|\widehat{\boldsymbol{V}}(0)|$ and $|\widehat{U}(0)|=p(0)^{-1/2}|\widehat{D}(0)|\le|\widehat{\boldsymbol{V}}(0)|$.

Together with $|{\boldsymbol{\zeta}}_\bot(0)|\le p(0)^{1/2}$, $\sigma\le1$, and $\nu\in(0,1]$, this gives
\begin{align}\label{E_sigma_0_upper}
\mathcal{E}_\sigma(0)
&\le
|\widehat{N}(0)|^2+|\widehat{U}(0)|^2+|\widehat{\boldsymbol{G}}(0)|^2+|\widehat{\boldsymbol{K}}(0)|^2 \nonumber\\
&\lesssim
|\widehat{N}(0)|^2+|\widehat{\boldsymbol{V}}(0)|^2+|\widehat{\boldsymbol{H}}(0)|^2.
\end{align}
Combining \eqref{pointwise_decay_3d}, \eqref{PV_bound}, and \eqref{E_sigma_0_upper}, multiplying by $\langle k,\eta,\ell\rangle^{2m+2}$, summing over $(k,\ell)\in(\mathbb{Z}\setminus\{0\})\times\mathbb{Z}$, and integrating over $\eta\in\R$ via Lemma~\ref{le_derivation_loss}, we obtain the enhanced dissipation estimate for the nonzero streamwise modes:
\begin{align}\label{3d_nonzero_final_bound}
\bigl\|(N,\boldsymbol{V},\boldsymbol{H})_{\neq}(t)\bigr\|_{H^m}
\le
C_\beta\nu^{-\widetilde{\Gamma}_\beta}
\exp\left(-\frac{\widetilde{\delta}_\beta}{4(1+\widetilde{\delta}_\beta)}\nu^{1/3}t\right)
\bigl\|(n_{\mathrm{in}},\boldsymbol{v}_{\mathrm{in}},\boldsymbol{b}_{\mathrm{in}})_{\neq}\bigr\|_{H^{m+1}}.
\end{align}

\subsection{The zero streamwise mode}\label{subsec:3d-zero}

We finally analyze the zero streamwise mode.
Since this mode is independent of the streamwise variable $x$, it does not
experience shear-induced phase mixing. Nevertheless, the transverse magnetic
field generates a forcing in the streamwise magnetic component through the
linear magnetic stretching mechanism. This contribution must be retained in
the zero-mode analysis.

\begin{lemma}\label{le_3d_zero}
	Let $m\geq 0$ and $t\geq 0$. The zero streamwise mode satisfies
	\begin{align}\label{3d_zero_est1_new}
	&\bigl\|\bigl(n_0,
	|\nabla_{yz}|^{-1}\operatorname{div}_{yz}(v_0^2,v_0^3),
	b_0^1\bigr)(t)\bigr\|_{H^m}
	\leq
	C_\beta\Bigl(
	\bigl\|(n_{\mathrm{in}},\boldsymbol{v}_{\mathrm{in}},\boldsymbol{b}_{\mathrm{in}})_0\bigr\|_{H^m}
	+
	t\bigl\|b_{\mathrm{in},0}^2\bigr\|_{H^m}
	\Bigr),
	\end{align}
	and
	\begin{align}\label{3d_zero_est2_new}
	\bigl\|(v_0^2,v_0^3,b_0^1,b_0^2,b_0^3)(t)\bigr\|_{H^m}
	\leq
	C_\beta\Bigl(
	\bigl\|(n_{\mathrm{in}},\boldsymbol{v}_{\mathrm{in}},\boldsymbol{b}_{\mathrm{in}})_0\bigr\|_{H^m}
	+
	t\bigl\|b_{\mathrm{in},0}^2\bigr\|_{H^m}
	\Bigr).
	\end{align}
	Moreover, the streamwise velocity component satisfies
	\begin{align}\label{3d_zero_est3_new}
	\|v_0^1(t)\|_{H^m}
	\leq&
	\|v_{\mathrm{in},0}^1\|_{H^m}
	+
	C_\beta t
	\bigl\|(n_{\mathrm{in}},\boldsymbol{v}_{\mathrm{in}},\boldsymbol{b}_{\mathrm{in}})_0\bigr\|_{H^m}
	+
	C_\beta t^2
	\bigl\|b_{\mathrm{in},0}^2\bigr\|_{H^m}.
	\end{align}
	In particular, if the additional structural condition
	\begin{align*}
	b_{\mathrm{in},0}^2=0
	\end{align*}
	is imposed, then the estimates
	\eqref{3d_zero_est1_new}--\eqref{3d_zero_est2_new} become uniform in time,
	while \eqref{3d_zero_est3_new} reduces to the usual linear lift-up bound.
\end{lemma}

\begin{proof}
	Setting $k=0$ in the linearized system \eqref{3dfull}, we obtain
	\begin{align}\label{3d_zero_sys_phys_new}
	\begin{cases}
	\partial_t n_0+\partial_yv_0^2+\partial_zv_0^3=0,\\[1mm]
	\partial_tv_0^1+v_0^2-\nu\Delta_{yz}v_0^1=0,\\[1mm]
	\partial_tv_0^2+\partial_yn_0+\beta\partial_yb_0^1
	-\nu\Delta_{yz}v_0^2
	-\nu\partial_y(\partial_yv_0^2+\partial_zv_0^3)=0,\\[1mm]
	\partial_tv_0^3+\partial_zn_0+\beta\partial_zb_0^1
	-\nu\Delta_{yz}v_0^3
	-\nu\partial_z(\partial_yv_0^2+\partial_zv_0^3)=0,\\[1mm]
	\partial_tb_0^1-b_0^2
	+\beta(\partial_yv_0^2+\partial_zv_0^3)
	-\nu\Delta_{yz}b_0^1=0,\\[1mm]
	\partial_tb_0^2-\nu\Delta_{yz}b_0^2=0,\\[1mm]
	\partial_tb_0^3-\nu\Delta_{yz}b_0^3=0.
	\end{cases}
	\end{align}
	The divergence-free constraint is
	\begin{equation}\label{3d_zero_div_constraint_new}
	\partial_yb_0^2+\partial_zb_0^3=0.
	\end{equation}
	
	The term $-b_0^2$ in the fifth equation of
	\eqref{3d_zero_sys_phys_new} is the magnetic stretching contribution
	generated by the Couette shear. It is absent in the two-dimensional
	zero-mode system because, in two dimensions, the divergence-free constraint
	forces the corresponding zero streamwise magnetic component to vanish.
	In three dimensions, however, \eqref{3d_zero_div_constraint_new} only
	imposes a two-dimensional solenoidal condition and does not imply
	$b_0^2=0$.
	
	The last two equations in \eqref{3d_zero_sys_phys_new} are decoupled heat
	equations. Consequently,
	\begin{align}\label{b23_zero_bound_new}
	\bigl\|(b_0^2,b_0^3)(t)\bigr\|_{H^m}
	\leq
	\bigl\|(b_{\mathrm{in},0}^2,b_{\mathrm{in},0}^3)\bigr\|_{H^m}.
	\end{align}
	
	We next set
	\begin{align*}
	d_0:=\partial_yv_0^2+\partial_zv_0^3
	=\operatorname{div}_{yz}(v_0^2,v_0^3).
	\end{align*}
	Taking $\partial_y$ of the third equation and $\partial_z$ of the fourth
	equation in \eqref{3d_zero_sys_phys_new}, and then adding the resulting
	identities, gives
	\begin{align}\label{ndb_zero_sys_new}
	\begin{cases}
	\partial_tn_0+d_0=0,\\[1mm]
	\partial_td_0+\Delta_{yz}n_0
	+\beta\Delta_{yz}b_0^1
	-2\nu\Delta_{yz}d_0=0,\\[1mm]
	\partial_tb_0^1-b_0^2+\beta d_0
	-\nu\Delta_{yz}b_0^1=0.
	\end{cases}
	\end{align}
	
	Let $(\eta,\ell)\in\mathbb R\times\mathbb Z$ denote the Fourier variables
	dual to $(y,z)$, and write
	\begin{align*}
	{\boldsymbol{\zeta}}_{yz}:=(\eta,\ell),
	\qquad
	|{\boldsymbol{\zeta}}_{yz}|=(\eta^2+\ell^2)^{1/2}.
	\end{align*}
	In what follows, we suppress the Fourier transform notation.
	For $|{\boldsymbol{\zeta}}_{yz}|>0$, introduce the rescaled compressible velocity
	\begin{align*}
	u_0:=|{\boldsymbol{\zeta}}_{yz}|^{-1}d_0.
	\end{align*}
	Then \eqref{ndb_zero_sys_new} takes the form
	\begin{align}\label{nub_zero_fourier_new}
	\begin{cases}
	\partial_t n_0=-|{\boldsymbol{\zeta}}_{yz}|u_0,\\[1mm]
	\partial_t u_0
	=|{\boldsymbol{\zeta}}_{yz}|n_0+\beta|{\boldsymbol{\zeta}}_{yz}|b_0^1
	-2\nu|{\boldsymbol{\zeta}}_{yz}|^2u_0,\\[1mm]
	\partial_t b_0^1
	=-\beta|{\boldsymbol{\zeta}}_{yz}|u_0-\nu|{\boldsymbol{\zeta}}_{yz}|^2b_0^1+b_0^2.
	\end{cases}
	\end{align}
	Thus, the magnetic stretching term $b_0^2$ acts as an external forcing
	on the coupled subsystem $(n_0,u_0,b_0^1)$.
	
	Define the modified energy
	\begin{align}\label{E0_3d_new}
	\mathcal E_{0,\eta,\ell}
	:=&
	|n_0|^2+|u_0|^2+|b_0^1|^2
	-
	\frac{\nu|{\boldsymbol{\zeta}}_{yz}|}
	{64(1+\beta^2)(1+\nu^2|{\boldsymbol{\zeta}}_{yz}|^2)}
	\operatorname{Re}(n_0\overline{u_0}).
	\end{align}
	Since
	\begin{align*}
	\frac{\nu|{\boldsymbol{\zeta}}_{yz}|}
	{1+\nu^2|{\boldsymbol{\zeta}}_{yz}|^2}
	\leq \frac12,
	\end{align*}
	we have the uniform equivalence
	\begin{align}\label{E0_3d_equiv_new}
	\frac34\bigl(|n_0|^2+|u_0|^2+|b_0^1|^2\bigr)
	\leq
	\mathcal E_{0,\eta,\ell}
	\leq
	\frac54\bigl(|n_0|^2+|u_0|^2+|b_0^1|^2\bigr).
	\end{align}
	
	Differentiating \eqref{E0_3d_new} along
	\eqref{nub_zero_fourier_new} and estimating the cross terms by
	Young's inequality, as in the proof of Lemma~\ref{le_2d_zero}, yields
	\begin{align}\label{E0_3d_diss_new}
	\frac12\partial_t\mathcal E_{0,\eta,\ell}
	+
	\frac{\nu|{\boldsymbol{\zeta}}_{yz}|^2}
	{256(1+\beta^2)(1+\nu^2|{\boldsymbol{\zeta}}_{yz}|^2)}
	|n_0|^2
	+\nu|{\boldsymbol{\zeta}}_{yz}|^2|u_0|^2
	+\frac12\nu|{\boldsymbol{\zeta}}_{yz}|^2|b_0^1|^2
	\leq&
	\operatorname{Re}(b_0^2\overline{b_0^1})\nn\\
	\leq&
	|b_0^2|\,|b_0^1|.
	\end{align}
	Here the forcing contributes only through the derivative of
	$|b_0^1|^2$, since the correction term in
	\eqref{E0_3d_new} involves only $n_0$ and $u_0$.
	Dropping the nonnegative dissipation terms and using
	\eqref{E0_3d_equiv_new}, we obtain
	\begin{align}\label{E0_3d_sqrt_new}
	\frac{\mathrm d}{\mathrm dt}
	\mathcal E_{0,\eta,\ell}^{1/2}
	\leq C_\beta |b_0^2|.
	\end{align}

	The heat equation for $b_0^2$ gives
	\begin{align*}
	b_0^2(t,\eta,\ell)
	=
	e^{-\nu|{\boldsymbol{\zeta}}_{yz}|^2t}
	b_{\mathrm{in},0}^2(\eta,\ell),
	\end{align*}
	and therefore
	\begin{align*}
	\int_0^t|b_0^2(s,\eta,\ell)|\,\mathrm ds
	\leq
	t|b_{\mathrm{in},0}^2(\eta,\ell)|.
	\end{align*}
	Integrating \eqref{E0_3d_sqrt_new} in time and invoking
	\eqref{E0_3d_equiv_new}, we conclude that
	\begin{align}\label{E0_3d_pointwise_new}
	\bigl|(n_0,u_0,b_0^1)(t,\eta,\ell)\bigr|
	\leq
	C_\beta\Bigl(
	\bigl|(n_0,u_0,b_0^1)(0,\eta,\ell)\bigr|
	+
	t|b_{\mathrm{in},0}^2(\eta,\ell)|
	\Bigr).
	\end{align}
	Moreover,
	\begin{align*}
	|u_0(0,\eta,\ell)|
	=
	|{\boldsymbol{\zeta}}_{yz}|^{-1}
	\bigl|
	\eta v_{\mathrm{in},0}^2(\eta,\ell)
	+\ell v_{\mathrm{in},0}^3(\eta,\ell)
	\bigr|
	\leq
	\bigl|
	(v_{\mathrm{in},0}^2,v_{\mathrm{in},0}^3)(\eta,\ell)
	\bigr|.
	\end{align*}
	Taking the weighted $L^2_\eta\ell^2_\ell$ norm of
	\eqref{E0_3d_pointwise_new}, with weight
	$\langle\eta,\ell\rangle^m$, and applying Plancherel's theorem
	and the triangle inequality yields \eqref{3d_zero_est1_new}.
	The excluded frequency $(\eta,\ell)=(0,0)$ has zero measure
	with respect to the Fourier measure on $\mathbb R\times\mathbb Z$
	and does not affect these estimates.
	
	To estimate the transverse velocity, define the streamwise vorticity
	\begin{align*}
	\omega_0^1:=\partial_yv_0^3-\partial_zv_0^2.
	\end{align*}
	Applying $\partial_y$ to the fourth equation of
	\eqref{3d_zero_sys_phys_new} and subtracting $\partial_z$ of
	the third equation, we obtain
	\begin{align*}
	\partial_t\omega_0^1-\nu\Delta_{yz}\omega_0^1=0.
	\end{align*}
	Consequently,
	\begin{align}\label{omega01_explicit_new}
	\omega_0^1(t,\eta,\ell)
	=
	e^{-\nu|{\boldsymbol{\zeta}}_{yz}|^2t}\omega_0^1(0,\eta,\ell),
	\qquad
	|\omega_0^1(t,\eta,\ell)|
	\leq
	|\omega_0^1(0,\eta,\ell)|.
	\end{align}
	
	For $|{\boldsymbol{\zeta}}_{yz}|>0$, the orthogonal Helmholtz decomposition
	in the $(y,z)$-plane gives
	\begin{align}\label{v23_reconstruction_new}
	|v_0^2|^2+|v_0^3|^2
	&=
	|{\boldsymbol{\zeta}}_{yz}|^{-2}
	\bigl(|d_0|^2+|\omega_0^1|^2\bigr)
	\nonumber\\
	&=
	|u_0|^2+|{\boldsymbol{\zeta}}_{yz}|^{-2}|\omega_0^1|^2.
	\end{align}
	Since
	\begin{align*}
	|{\boldsymbol{\zeta}}_{yz}|^{-1}|\omega_0^1(0,\eta,\ell)|
	\leq
	\bigl|
	(v_{\mathrm{in},0}^2,v_{\mathrm{in},0}^3)(\eta,\ell)
	\bigr|,
	\end{align*}
	combining \eqref{v23_reconstruction_new},
	\eqref{omega01_explicit_new}, and
	\eqref{E0_3d_pointwise_new} yields
	\begin{align}\label{v23_pointwise_3d_new}
	\bigl|(v_0^2,v_0^3)(t,\eta,\ell)\bigr|
	\leq
	C_\beta\Bigl(
	\bigl|
	(n_{\mathrm{in},0},
	v_{\mathrm{in},0}^2,
	v_{\mathrm{in},0}^3,
	b_{\mathrm{in},0}^1)(\eta,\ell)
	\bigr|
	+
	t|b_{\mathrm{in},0}^2(\eta,\ell)|
	\Bigr).
	\end{align}
	Taking the corresponding weighted Fourier norm, and using
	\eqref{E0_3d_pointwise_new} and \eqref{b23_zero_bound_new},
	proves \eqref{3d_zero_est2_new}.
	
	It remains to estimate the streamwise velocity.
	Duhamel's formula applied to the second equation of
	\eqref{3d_zero_sys_phys_new} gives
	\begin{align}\label{v01_duhamel_3d_new}
	v_0^1(t,\eta,\ell)
	=&
	e^{-\nu|{\boldsymbol{\zeta}}_{yz}|^2t}
	v_{\mathrm{in},0}^1(\eta,\ell)
	-
	\int_0^t
	e^{-\nu|{\boldsymbol{\zeta}}_{yz}|^2(t-s)}
	v_0^2(s,\eta,\ell)\,\mathrm ds.
	\end{align}
	Using \eqref{v23_pointwise_3d_new} and the bound
	$e^{-\nu|{\boldsymbol{\zeta}}_{yz}|^2(t-s)}\leq1$, we find
	\begin{align*}
	|v_0^1(t,\eta,\ell)|
	\leq&
	|v_{\mathrm{in},0}^1(\eta,\ell)|
	+
	C_\beta t
	\bigl|
	(n_{\mathrm{in}},\boldsymbol{v}_{\mathrm{in}},\boldsymbol{b}_{\mathrm{in}})_0
	(\eta,\ell)
	\bigr|+
	C_\beta t^2
	|b_{\mathrm{in},0}^2(\eta,\ell)|.
	\end{align*}
	Plancherel's theorem and the triangle inequality now yield
	\eqref{3d_zero_est3_new}.

	Finally, if $b_{\mathrm{in},0}^2=0$, the heat equation implies
	$b_0^2\equiv0$. The forcing in \eqref{nub_zero_fourier_new}
	then vanishes, and \eqref{E0_3d_diss_new} shows that
	$\mathcal E_{0,\eta,\ell}$ is nonincreasing.
	It follows that the bounds for $(n_0,u_0,b_0^1)$ and
	$(v_0^2,v_0^3)$ are uniform in time. In this case,
	\eqref{v01_duhamel_3d_new} also gives the linear lift-up estimate
	\begin{align*}
	\|v_0^1(t)\|_{H^m}
	\leq
	\|v_{\mathrm{in},0}^1\|_{H^m}
	+
	C_\beta t
	\bigl\|
	(n_{\mathrm{in}},\boldsymbol{v}_{\mathrm{in}},\boldsymbol{b}_{\mathrm{in}})_0
	\bigr\|_{H^m}.
	\end{align*}

    To prove \eqref{thm:3d-zero-refined}, still assuming $b_{\mathrm{in},0}^2=0$,
    fix $(\eta,\ell)$ with $\eta\neq0$ and write
    $\rho=|{\boldsymbol{\zeta}}_{yz}|$ and $a=\nu\rho^2$.
    By the definitions of $d_0$ and $\omega_0^1$ and the continuity equation,
    \[
    v_0^2=-\frac{\ii\eta}{\rho^2}d_0+\frac{\ii\ell}{\rho^2}\omega_0^1
         =\frac{\ii\eta}{\rho^2}\partial_t n_0
          +\frac{\ii\ell}{\rho^2}\omega_0^1.
    \]
    Substituting this identity into \eqref{v01_duhamel_3d_new}, using
    \eqref{omega01_explicit_new} and integrating by parts in time, we find
    \begin{align*}
    v_0^1(t)
    =e^{-at}v_{\mathrm{in},0}^1
       -\frac{\ii\ell}{\rho^2}\,t e^{-at}\omega_0^1(0) -\frac{\ii\eta}{\rho^2}
       \left(n_0(t)-e^{-at}n_0(0)
        -a\int_0^t e^{-a(t-s)}n_0(s)\dd s\right).
    \end{align*}
    Since $e^{-at}+a\int_0^t e^{-a(t-s)}\dd s=1$, the expression in parentheses
    is bounded in modulus by $2\sup_{0\le s\le t}|n_0(s)|$.
    By \eqref{E0_3d_pointwise_new} and the bound on $u_0(0)$,
    \[
    \sup_{0\le s\le t}|n_0(s)|
    \le C_\beta |(n_{\mathrm{in},0},v_{\mathrm{in},0}^2,
                         v_{\mathrm{in},0}^3,b_{\mathrm{in},0}^1)|.
    \]
    Using $|\eta|/\rho^2\le|\eta|^{-1}$ and
    $|\ell|\,|\omega_0^1(0)|/\rho^2\le
    |(v_{\mathrm{in},0}^2,v_{\mathrm{in},0}^3)|$, we obtain
    \begin{align*}
    |v_0^1(t)|
    \le |v_{\mathrm{in},0}^1|+t|(v_{\mathrm{in},0}^2,v_{\mathrm{in},0}^3)|  +C_\beta|\eta|^{-1}
       |(n_{\mathrm{in},0},v_{\mathrm{in},0}^2,v_{\mathrm{in},0}^3,b_{\mathrm{in},0}^1)|.
    \end{align*}
    Taking the $L^2_\eta\ell^2_\ell$ norm with weight
    $\langle\eta,\ell\rangle^m$ proves \eqref{thm:3d-zero-refined}
    under the stated negative derivative assumption.
	This completes the proof.
\end{proof}
	
Combining \eqref{3d_nonzero_final_bound} with Lemma~\ref{le_3d_zero} completes the proof of Theorem~\ref{dingli4}. \hfill $\square$

\section*{Appendix: The proof of Lemma \ref{le_hermitian_bound}--Lemma \ref{le_fact_Z2}}

\setcounter{theorem}{0}
\setcounter{equation}{0}
\renewcommand{\theremark}{A.\arabic{remark}}
\renewcommand{\theequation}{A.\arabic{equation}}
\renewcommand*{\theHequation}{A.\arabic{equation}}
\renewcommand{\thetheorem}{A.\arabic{theorem}}

In this section, we complete the proof of Lemma \ref{le_hermitian_bound}--Lemma \ref{le_fact_Z2}.

\noindent{\bf Proof of Lemma \ref{le_hermitian_bound}}
\begin{proof}
We consider the cases $|{\boldsymbol{\zeta}}_{yz}|>0$ and $|{\boldsymbol{\zeta}}_{yz}|=0$ separately.

\noindent\textbf{Case 1: $|{\boldsymbol{\zeta}}_{yz}|=(q^2+\ell^2)^{1/2}>0$.}
We define the frame rotation rate
\begin{align*}
c(t):= \partial_t e_m\cdot e_b
=
-\frac{k^2\ell}{|{\boldsymbol{\zeta}}_{yz}|^2\sqrt{p}}.
\end{align*}
Since $|e_m|=|e_b|=1$, differentiating $e_m$ and $e_b$ in time gives
\begin{align*}
\partial_t e_m
&=
c(t)e_b - \frac{k^2 q}{|{\boldsymbol{\zeta}}_{yz}| p}e_{\boldsymbol{\zeta}},\qquad
\partial_t e_b=
-c(t)e_m- \frac{k \ell}{|{\boldsymbol{\zeta}}_{yz}| \sqrt{p}}e_{\boldsymbol{\zeta}},
\end{align*}
so that
\begin{align*}
\mathbb P_{\boldsymbol{\zeta}}\partial_t e_m
&=c(t)e_b,\qquad
\mathbb P_{\boldsymbol{\zeta}}\partial_t e_b=-c(t)e_m.
\end{align*}
Since $\sigma=|k|(k^2+\ell^2)^{-1/2}$ is independent of $t$, the product rule gives
\begin{align*}
\partial_tS_\sigma
=
\sigma^2
\left(
\partial_te_m\otimes e_m
+
e_m\otimes\partial_te_m
\right)
+
\partial_te_b\otimes e_b
+
e_b\otimes\partial_te_b.
\end{align*}
For any $\boldsymbol{Z}=Z_me_m+Z_be_b\in{\boldsymbol{\zeta}}^\perp$, we have $\boldsymbol{Z}\cdot e_{\boldsymbol{\zeta}}=0$, so all terms involving $e_{\boldsymbol{\zeta}}$ vanish in the quadratic form $\boldsymbol{Z}^{*}(\partial_t S_\sigma)\boldsymbol{Z}$. Using $(e_b\otimes e_m)\boldsymbol{Z}=Z_m e_b$ and $(e_m\otimes e_b)\boldsymbol{Z}=Z_b e_m$, we find
\begin{align*}
\boldsymbol{Z}^{*}(\partial_t S_\sigma) \boldsymbol{Z}
&=
\bigl(\sigma^2-1\bigr)c(t)
\boldsymbol{Z}^{*}\bigl(Z_m e_b+Z_b e_m\bigr) \nonumber\\
&=
2\bigl(\sigma^2-1\bigr)c(t)
\operatorname{Re}\left(\overline{Z_m}Z_b\right).
\end{align*}
By Cauchy's inequality,
\begin{align*}
\left|\boldsymbol{Z}^{*}(\partial_t S_\sigma) \boldsymbol{Z}\right|
&\le
2(1-\sigma^2)|c(t)|\,|Z_m|\,|Z_b| \nonumber\\
&=
\frac{2(1-\sigma^2)}{\sigma}|c(t)|
\,|\sigma Z_m|\,|Z_b| \le
\frac{1-\sigma^2}{\sigma}|c(t)|
\,|\boldsymbol{Z}|_\sigma^2.
\end{align*}
Since $1-\sigma^2=\frac{\ell^2}{k^2+\ell^2}$, $\frac{|\ell|}{\sqrt{k^2+\ell^2}}\le1$, and $|\ell|\le|{\boldsymbol{\zeta}}_{yz}|$, we have
\begin{align*}
\frac{1-\sigma^2}{\sigma}|c(t)|
&=
\frac{\ell^2}{|k|\sqrt{k^2+\ell^2}}
\frac{k^2|\ell|}{|{\boldsymbol{\zeta}}_{yz}|^2\sqrt{p}}
\le
\frac{|k|}{\sqrt{p}},
\end{align*}
which yields the desired bound.

\vskip .1in
\noindent\textbf{Case 2: $|{\boldsymbol{\zeta}}_{yz}|=(q^2+\ell^2)^{1/2}=0$.}
In this case, $q=\ell=0$ and $\sigma=1$, so $S_\sigma=\mathbb P_{\boldsymbol{\zeta}}=\mathrm{Id}_3-e_{\boldsymbol{\zeta}}\otimes e_{\boldsymbol{\zeta}}$. Since $\boldsymbol{Z}\cdot e_{\boldsymbol{\zeta}}=0$ for $\boldsymbol{Z}\in{\boldsymbol{\zeta}}^\perp$, we have $\boldsymbol{Z}^*(\partial_t\mathbb P_{\boldsymbol{\zeta}})\boldsymbol{Z}=0$, completing the proof.
\end{proof}

\noindent{\bf Proof of Lemma \ref{le_lift_up}}
\begin{proof}
From the definitions of $e_m$ and $e_b$, we have
\begin{align*}
e_2\cdot e_m=-\frac{kq}{|{\boldsymbol{\zeta}}_{yz}|\sqrt{p}},
\qquad
e_2\cdot e_b=-\frac{\ell}{|{\boldsymbol{\zeta}}_{yz}|},
\qquad
e_1\cdot e_m=\frac{|{\boldsymbol{\zeta}}_{yz}|}{\sqrt{p}},
\qquad
e_1\cdot e_b=0.
\end{align*}
For $\boldsymbol{Z}=Z_m e_m+Z_b e_b\in{\boldsymbol{\zeta}}^\perp$, these relations give
\begin{align}\label{fact:3d-lift}
e_1\cdot S_\sigma \boldsymbol{Z}
&=
\sigma^2(e_1\cdot e_m)Z_m
=
\sigma^2\frac{|{\boldsymbol{\zeta}}_{yz}|}{\sqrt{p}}\,Z_m,
\end{align}
and
\begin{align*}
Z^2
=
-\frac{kq}{|{\boldsymbol{\zeta}}_{yz}|\sqrt{p}}\,Z_m
-\frac{\ell}{|{\boldsymbol{\zeta}}_{yz}|}\,Z_b.
\end{align*}
Consequently, using $\partial_t p=-2kq$, Cauchy's inequality, and $\sigma|\ell|\le|k|$, we obtain
\begin{align*}
\left|\operatorname{Re}\left(Z^2 e_1 \cdot S_\sigma \overline{\boldsymbol{Z}} \right)\right|
&\le
\frac{\sigma^2|kq|}{p}|Z_m|^2
+\sigma^2\frac{|\ell|}{\sqrt{p}}|Z_m|\,|Z_b| \nonumber\\
&\le \frac{\left|\partial_t p\right|}{2p}|\boldsymbol{Z}|_\sigma^2 + \frac{\sigma|\ell|}{2\sqrt{p}} \left( \sigma^2 |Z_m|^2 + |Z_b|^2\right)\\
&\le
\frac{\left|\partial_t p\right|}{2p}\,|\boldsymbol{Z}|_\sigma^2
+\frac{|k|}{2\sqrt p}\,|\boldsymbol{Z}|_\sigma^2,
\end{align*}
which completes the proof.
\end{proof}

\noindent{\bf Proof of Lemma \ref{le_involve_A}}
\begin{proof}
Since ${\boldsymbol{\zeta}}_\bot\cdot{\boldsymbol{\zeta}}=0$, we have ${\boldsymbol{\zeta}}_\bot\in{\boldsymbol{\zeta}}^\perp$ and $\mathbb{P}_{\boldsymbol{\zeta}} {\boldsymbol{\zeta}}_\bot={\boldsymbol{\zeta}}_\bot=({\boldsymbol{\zeta}}_\bot\cdot e_m)e_m+({\boldsymbol{\zeta}}_\bot\cdot e_b)e_b$. Since $S_\sigma^{\frac12} = \sigma e_m \otimes e_m + e_b \otimes e_b$, it follows that
\begin{align*}
S_\sigma^{\frac{1}{2}} \mathbb{P}_{\boldsymbol{\zeta}} {\boldsymbol{\zeta}}_\bot
=
\sigma ({\boldsymbol{\zeta}}_\bot\cdot e_m)e_m+({\boldsymbol{\zeta}}_\bot\cdot e_b)e_b
=
-\frac{q\sqrt{p}}{|{\boldsymbol{\zeta}}_{yz}|} \sigma e_m -\frac{k\ell}{|{\boldsymbol{\zeta}}_{yz}|} e_b,
\end{align*}
where we used ${\boldsymbol{\zeta}}_\bot\cdot e_m=-\frac{|{\boldsymbol{\zeta}}_{yz}| q}{\sqrt{p}} -\frac{k^2 q}{|{\boldsymbol{\zeta}}_{yz}| \sqrt{p}}=-\frac{q\sqrt{p}}{|{\boldsymbol{\zeta}}_{yz}|}$ and ${\boldsymbol{\zeta}}_\bot\cdot e_b=-\frac{k\ell}{|{\boldsymbol{\zeta}}_{yz}|}$. Taking the squared Euclidean norm gives \eqref{S1}.

From \eqref{S1}, $\sigma^2=k^2/(k^2+\ell^2)$, and $q^2,\ell^2\le|{\boldsymbol{\zeta}}_{yz}|^2$, we further estimate
\begin{align*}
\frac{k^2}{p^2 \sigma^2}
\left|S_\sigma^{\frac12} \mathbb{P}_{\boldsymbol{\zeta}} {\boldsymbol{\zeta}}_\bot\right|^2
&=
\frac{k^2q^2}{p|{\boldsymbol{\zeta}}_{yz}|^2}
+
\frac{k^4\ell^2}{p^2 |{\boldsymbol{\zeta}}_{yz}|^2 \sigma^2} \nonumber\\
&\le
\frac{k^2}{p}
+
\frac{k^2(k^2+\ell^2)}{p^2}
\le \frac{2k^2}{p},
\end{align*}
and the second bound in \eqref{S2} follows analogously upon dividing by $k^2/p$. This completes the proof of Lemma \ref{le_involve_A}.
\end{proof}

\noindent{\bf Proof of Lemma \ref{le_fact_Z2}}
\begin{proof}
For $\boldsymbol{Z} = Z_m e_m+Z_b e_b\in{\boldsymbol{\zeta}}^\perp$, multiplying its second component by $\sigma$ gives
\begin{align*}
\sigma Z^2
=
-\frac{kq}{|{\boldsymbol{\zeta}}_{yz}|\sqrt{p}} \left(\sigma Z_m\right) - \frac{\sigma\ell}{|{\boldsymbol{\zeta}}_{yz}|} Z_b.
\end{align*}
Since $|q|\le|{\boldsymbol{\zeta}}_{yz}|$, $|\ell|\le|{\boldsymbol{\zeta}}_{yz}|$, $|k|\le\sqrt{p}$, and $\sigma\le1$, both coefficients have modulus at most $1$:
\begin{align*}
\frac{|kq|}{|{\boldsymbol{\zeta}}_{yz}| \sqrt{p}}
\le
\frac{|k|}{\sqrt{p}}
\le 1,
\qquad
\frac{\sigma|\ell|}{|{\boldsymbol{\zeta}}_{yz}|}
\le 1.
\end{align*}
Hence the Cauchy--Schwarz inequality yields
\begin{align*}
\sigma |Z^2|
\le
\sigma |Z_m|+|Z_b|
\le
\sqrt{2}\,|\boldsymbol{Z}|_\sigma.
\end{align*}
Consequently, we complete the proof  of Lemma \ref{le_fact_Z2}.
\end{proof}

\bigskip
\vskip .2in
\section*{Acknowledgement}
\noindent J. Wu was partially supported by the National Science Foundation of the United States under Grants DMS-2104682 and DMS-2309748. X. Zhai was partially supported by the Guangdong Provincial Natural Science Foundation under Grant 2024A1515030115.

\vskip .2in
\noindent{\bf Data Availability Statement.} Data sharing is not applicable to this article as no data sets were generated or analyzed during the current study.

\vskip .2in
\noindent{\bf Conflict of Interest.} The authors declare that they have no conflict of interest. The authors also declare that this manuscript has not been previously published and will not be submitted elsewhere before a decision is reached.

\vskip .2in
\noindent{\bf Declaration of Generative AI and AI-assisted Technologies in the Manuscript Preparation Process.}
During the preparation of this work, the authors used Gemini 4-argon to polish the English language. After using this tool, the authors reviewed and edited the content as needed and take full responsibility for the final version of the manuscript.

\end{document}